\documentclass[a4paper,11pt]{article}
\usepackage{amsmath,amssymb,amsthm,MnSymbol}
\usepackage{paralist,enumitem,hyperref,url,bm,placeins,makecell}
\usepackage{color,graphicx,tikz,}
\usepackage[margin=30mm]{geometry}

\usepackage{caption,subcaption}
\usepackage{cite}
\usepackage{pgfplots}
\usepackage{algorithm}
\usepackage{algpseudocode}

\newcommand{\R}{\mathbb{R}}
\newcommand{\eps}{\varepsilon}
\theoremstyle{plain}
\newtheorem{thm}{Theorem}[section]
\newtheorem{prop}[thm]{Proposition}
\newtheorem{lem}[thm]{Lemma}

\newtheorem{remark}{Remark}[section]

\numberwithin{equation}{section}

\title{Modified Constant Scalar Auxiliary Variable (CSAV) Approaches for Gradient Flows: Stability and Error Analysis}
\author{Ho Hei Tam \footnotemark[1] \and Kei Fong Lam \footnotemark[1]}

\date{ }

\begin{document}

\maketitle

\renewcommand{\thefootnote}{\fnsymbol{footnote}}
\footnotetext[1]{Department of Mathematics, Hong Kong Baptist University, Kowloon Tong, Hong Kong \tt(\{24481998,akflam\}@hkbu.edu.hk)}

\begin{abstract}
The Scalar Auxiliary Variable (SAV) approach introduced by Shen, Xu and Yang (2018) is a widely used numerical framework for discretizing gradient flows due to its linearity, unconditional energy stability and computational efficiency. Building on the Constant Scalar Auxiliary Variable (CSAV) approach recently proposed by Zhang and Wang (2024), we develop two improved variants: Square-CSAV (S-CSAV) and Absolute-CSAV (A-CSAV). Both variants retain the advantages of the CSAV method and their unconditional energy stability provide useful a priori bounds for the discrete solutions. This enables us to rigorously establish optimal error estimates for first-order semi-discrete schemes applied to the Allen--Cahn and Cahn--Hilliard equations. We demonstrate the effectiveness of the two proposed schemes through extensive numerical simulations focusing on benchmark dynamics, the discrepancy between the modified and original energies, and the time evolution of the auxiliary variable.
\end{abstract}



\section{Introduction}\label{sec:intro}

Let $\Omega \subset \R^d$ be a bounded domain with Lipschitz boundary. A prototypical system we consider is of the form
\begin{equation}\label{sys}
\begin{alignedat}{2}
\phi_t & = -\mathcal{G}\mu && \quad \text{ in } \Omega, \\
\mu & = \mathcal{L}\phi + F'(\phi) && \quad \text{ in } \Omega,
\end{alignedat}
\end{equation}
where the operator $\mathcal{G}$ is symmetric and positive semi-definite, the operator $\mathcal{L}$ is linear, symmetric and positive semi-definite, and $F'$ is the derivative of a potential function $F$. Under suitable boundary conditions, the system \eqref{sys} exhibits a dissipative structure:
\begin{align}
\frac{d}{dt} \Big ( \int_\Omega \frac{1}{2} (\mathcal{L} \phi) \phi + F(\phi) \, dx \Big ) + \int_\Omega (\mathcal{G} \mu) \mu \, dx = 0.
\end{align}
Classical examples of such system include the Allen--Cahn equation \cite{AllenCahn}:
\[
\mathcal{G} = \mathbb{I}, \quad \mathcal{L} = - \eps \Delta, \quad F(\phi) = \frac{1}{4\eps}(\phi^2-1)^2
\]
where $\mathbb{I}$ is the identity operator, $0 < \eps \ll 1$ is a small parameter measuring interfacial thickness and $F$ is the classical quartic double-well potential with two equal minima at $-1$ and $1$. Taking instead
\[
\mathcal{G} = - \Delta, \quad \mathcal{L} = -\eps \Delta, \quad F(\phi) = \frac{1}{4\eps}(\phi^2 - 1)^2
\]
leads to the Cahn--Hilliard equation \cite{CahnHilliard}. On the other hand, choosing
\[
\mathbb{G} = \mathbb{I}, \quad \mathcal{L} = \lambda (\Delta + \omega^2 \mathbb{I})^2, \quad F(\phi) = \frac{1}{4} \phi^4 - \frac{g}{3} \phi^3 + \frac{r}{2} \phi^2
\]
for fixed constants $\lambda > 0$, $\omega \geq 0$, $g, r \in \R$ we obtain the Swift--Hohenberg equation \cite{SwiftHohenberg}, while 
\[
\mathbb{G} = - \Delta, \quad \mathcal{L} = \lambda (\Delta + \omega^2 \mathbb{I})^2, \quad F(\phi) = \frac{1}{4} \phi^4 - \frac{g}{3} \phi^3 + \frac{r}{2} \phi^2
\]
provides the Phase-field crystal model \cite{ElderPFC}.

To provide accurate and efficient numerical simulations of gradient flows such as \eqref{sys}, various numerical approaches have been proposed and developed in recent years. The main issue lies in the treatment of the nonlinear term $F'$ in \eqref{sys}, which commonly exhibits a splitting into a monotone and non-monotone component. Taking the former implicitly and the latter explicitly yields the commonly-used convex-concave splitting approach \cite{ElliottStuart,Eyre} that provides unconditionally energy stable schemes, but requires solving a nonlinear system at each time iteration (e.g.~with Newton's method). One may consider taking the nonlinear term $F'$ explicitly with additional linear stabilization terms, leading to the stabilized linearly implicit approach \cite{ShenYang,ZhuChenShenTikare}. But the stabilization constant involved would scale with $\frac{1}{\eps^2}$ (for Allen--Cahn and Cahn--Hilliard simulations) and introduces artificial numerical dissipation. 

Keeping in line with an unconditionally stable, linear-in-time scheme, \cite{Guillen} introduced auxiliary variables and Lagrange multipliers that are multiplied with the nonlinearity $F'$ in \eqref{sys}. Taking the auxiliary variables implicitly allows for an explicit treatment of $F'$. Together with additional equations for the auxiliary variables, a linear-in-time unconditionally stable scheme can be developed. Building on this idea, the invariant energy quadratization (IEQ) approach \cite{ChengIEQ,YangIEQ,YangJuIEQ} chooses the auxiliary variable $u = \sqrt{F(\phi)}$, Lagrange multiplier $\frac{u}{\sqrt{F(\phi)}}$, and imposes an additional equation $u_t = \frac{F'(\phi) \phi_t}{2\sqrt{F(\phi)}}$ to \eqref{sys}. In turn, the potential $F$ is assumed to be strictly positive and at each time step a coupled linear system with variable coefficients is to be solved. Moreover, the unconditional energy stability is with respect to a modified energy involving the primary and auxiliary variables.

The scalar auxiliary variable (SAV) approach \cite{ShenXuYang,ShenXuYangReview} improves on the computational efficiency by using a scalar auxiliary variable $u = \sqrt{\int_\Omega F(\phi) \, dx+ C_0}$ for a positive constant $C_0$ and Lagrange multiplier $\frac{u}{\sqrt{\int_\Omega F(\phi) \, dx + C_0}}$, with an ordinary differential equation for $u$. Compared to the IEQ approach, the SAV approach only assumes the free energy $\int_\Omega F(\phi) \, dx$ is bounded from below, and to advance one time step only two linear systems with constant coefficients are to be solved. Like the IEQ approach, unconditional energy stability for SAV schemes are with respect to a modified energy involving the primary and auxiliary variables, although there have been recent contributions in \cite{ChengLiuShen,HuangShenBDFk,JiangRSAV,ZhangShenRGSAV} to enforce the dissipation of the original system energy and to improve the consistency between the original and modified system. Since its introduction, many variants and improvements of the SAV approach have been proposed. We mention the Multiple SAV (MSAV) approach \cite{ChengShenMSAV} to handle multiple nonlinearities, the generalized SAV approach \cite{ChengLiuShen} that considers an auxiliary variable $u = G(\int_\Omega F(\phi) \, dx )$ where $G$ can be any invertible function, the general SAV approach that supports high-order adaptive time-stepping with Runge--Kutta methods \cite{AkrivisLiLiRKSAV} or BDFk methods \cite{HuangShenBDFk,HuangShenYang}, the weighted SAV (W-SAV) approach \cite{HuangWeightedSAV} that introduces a tunable weight parameter to balance robustness and energy fidelity, the relaxed SAV (RSAV) approach \cite{JiangRSAV,ZhangShenRGSAV} that adds an algebraic relaxation step to dynamically pull the modified energy close to the original energy, the exponential SAV (E-SAV) approach \cite{LiuLiESAV} that removes the bounded-from-below assumption and guarantees positivity of the auxiliary variable, the stabilized positivity-preserving SAV (PS-SAV) \cite{LiuZhangLiPositiveSAV} that adds linear stabilization to handle highly stiff nonlinearities and guarantees positivity of the auxiliary variable, and incorporation of exponential integrators \cite{JuLiQiao} to treat diffusion-induced stiffness and preservation of the maximum bound principle for the Allen--Cahn equation.

In this work we focus on a new variant proposed in \cite{ZhangWangCSAV} termed the Constant SAV (CSAV) method. The CSAV approach effectively resolves the inconsistency between the original and modified system by incorporating a small stabilization parameter $\alpha$ that aims to slow down the change of the constant scalar auxiliary variable. The bounded-from-below restrictions for the free energy is not required, and at each time step only one linear system with constant coefficients need to be solved, and so the computational cost of the CSAV method is essentially half that of the original SAV method. Despite these computational advantages, a rigorous derivation of optimal error estimates for the CSAV method is incomplete. The main contribution of this work is to propose two variants of the CSAV method and derive optimal error estimates for the corresponding first-order-in-time schemes.

The remainder of this paper is organized as follows. In Section~\ref{sec:review} we review the CSAV approach proposed in \cite{ZhangWangCSAV}. Then, we propose two variants of the CSAV method in Section~\ref{sec:proposed} termed Square-CSAV (S-CSAV) and Absolute-CSAV (A-CSAV), displaying first-order and second-order in time numerical schemes, as well as their unconditional energy stability. We derive optimal error estimates in time for the first-order S-CSAV and A-CSAV schemes in Section~\ref{sec:errana} for the Allen--Cahn and Cahn--Hilliard equations. Section~\ref{sec:num} presents specific benchmark tests and numerical convergence to support the accuracy of the proposed CSAV schemes.

\section{Review of the CSAV approach}\label{sec:review}
We first introduce the original scalar auxiliary variable (OSAV) approach for \eqref{sys} under periodic or homogeneous Neumann boundary conditions. Introducing a shifted potential:
\[
\hat{F}(\phi) = F(\phi) - \frac{s}{2} \phi^2
\]
where the fixed constant $s$ play a role as a stabilizing constant, the system \eqref{sys} can be expressed as
\begin{equation}\label{sys:2}
\begin{alignedat}{2}
\phi_t & = -\mathcal{G}\mu, \\
\mu & = \mathcal{L}\phi + s \phi + \hat{F}'(\phi).
\end{alignedat}
\end{equation}
Under the assumption that the functional
\begin{align}\label{defn:E0}
E_0(\phi) := \int_\Omega \hat{F}(\phi) \, dx
\end{align}
is bounded from below by a constant $-C_0$, i.e., $E_0(\phi) + C_0 > 0$ for all $\phi$, we introduce a scalar auxiliary variable $q(t)$ and a functional $Q$ by
\[
q(t) = Q(\phi(t)) :=  \sqrt{ E_0(\phi(t)) + C_0 } = \Big ( \int_\Omega F(\phi(t)) - \frac{s}{2} (\phi(t))^2 \, dx + C_0 \Big )^{\frac{1}{2}}.
\]
Then, \eqref{sys:2} can be expressed as
\begin{equation}\label{sys:3}
\begin{alignedat}{2}
\phi_t & = -\mathcal{G}\mu, \\
\mu & = \mathcal{L}\phi + s \phi +  \frac{q}{Q(\phi)}F'(\phi), \\
\frac{dq}{dt} & = \frac{1}{2Q(\phi)} \int_\Omega \hat{F}'(\phi) \phi_t \, dx.
\end{alignedat}
\end{equation}
A first order scheme for \eqref{sys:3} that is linear in time can be obtained as
\begin{equation}\label{sys:3:SAV}
\begin{alignedat}{2}
\frac{\phi^{n+1} - \phi^n}{\tau} & = -\mathcal{G}\mu^{n+1}, \\
\mu^{n+1} & = \mathcal{L}\phi^{n+1} + s \phi^{n+1} + \frac{q^{n+1}}{Q(\phi^n)} F'(\phi^n), \\
q^{n+1} - q^n & = \frac{1}{2 Q(\phi^n)} \int_\Omega \hat{F}'(\phi^n) (\phi^{n+1} - \phi^n) \, dx,
\end{alignedat}
\end{equation}
with $\tau$ as the time step. The above scheme \eqref{sys:3:SAV} is unconditionally stable with respect to a modified energy:
\begin{equation}\label{SAV:BDF1:stab}
\begin{aligned}
& \int_\Omega \frac{1}{2} (\mathcal{L}\phi^{n+1}) \phi^{n+1} + \frac{s}{2} |\phi^{n+1}|^2 \, dx + \frac{1}{2} |q^{n+1}|^2 + \tau \int_\Omega (\mathcal{G} \mu^{n+1}) \mu^{n+1} \, dx \\
& \quad \leq \int_\Omega \frac{1}{2} (\mathcal{L}\phi^{n}) \phi^{n} + \frac{s}{2} |\phi^{n}|^2 \, dx + \frac{1}{2} |q^{n}|^2
\end{aligned}
\end{equation}
for all $n \in \mathbb{N}$. The advancement of one time step in \eqref{sys:3:SAV} requires only solving two linear systems, see e.g.~\cite{ShenXuYang}, making this OSAV approach, as well as later variants, a computationally attractive method for solving gradient flow systems.

\subsection{CSAV reformulation}
In \cite{ZhangWangCSAV}, the authors proposed a new variant named Constant Scalar Auxiliary Variable (CSAV) approach based on a different formulation of the ordinary differential equation for the scalar auxiliary variable. The motivation comes from the fact that at the discrete level, it cannot be guaranteed that the ratio $\frac{q^n}{Q(\phi^n)}$ is equal to $1$ for all $n \in \mathbb{N}$ even if it is satisfied initially at $n = 0$. Several approaches have been suggested to elevate this discrepancy at this discrete level, such as the Relaxed SAV (RSAV) approach \cite{JiangRSAV,LamWangRSAV} and the realxed Generalized SAV (R-GSAV) approach \cite{ZhangShenRGSAV}.  The CSAV approach introduces another auxiliary variable
\[
u(t) := \frac{q(t)}{Q(\phi(t))}
\]
and by taking the derivative of $q(t) = u(t) Q(\phi(t))$ with respect to $t$ yields
\begin{align*}
\frac{du}{dt} Q(\phi(t)) + u(t) \frac{1}{2 Q(\phi(t))} \int_\Omega \hat{F}'(\phi(t)) \phi_t(t) \, dx = \frac{dq}{dt} = \frac{1}{2Q(\phi(t))} \frac{d}{dt} E_0(\phi(t)),
\end{align*}
where the second equality comes from the relation $q(t) = Q(\phi(t))$. Dividing across by $Q(\phi(t))$ we arrive at
\begin{align*}
\frac{du}{dt} = \frac{1}{2 Q(\phi(t))^2} \Big ( \frac{d}{dt} E_0(\phi(t)) - u(t) \int_\Omega \hat{F}'(\phi(t)) \phi_t(t) \,dx \Big ).
\end{align*}
As we have the relation $u(t) \equiv 1$ and $\frac{d}{dt} E_0(\phi(t)) = u(t) \int_\Omega \hat{F}'(\phi(t)) \phi_t(t) \, dx$ holding at the continuous level, we may multiple the right-hand side by any function $\beta(t)$ and the equation still holds. Choosing $\beta(t) = - 2 \alpha Q(\phi(t))^2$ for a fixed positive constant $\alpha$ then leads to the ordinary differential equation for the new auxiliary variable:
\begin{align}\label{u:ODE}
    \frac{du}{dt} = \alpha \Big ( - \frac{d}{dt} E_0(\phi) + u \int_\Omega \hat{F}'(\phi) \phi_t \, dx \Big ),
\end{align}
furnished with the initial condition
\[
u(t = 0) = 1.
\]
Hence, the CSAV reformulation of the system \eqref{sys:2} reads as
\begin{equation}\label{sys:CSAV}
\begin{alignedat}{2}
\phi_t & = -\mathcal{G}\mu, \\
\mu & = \mathcal{L}\phi + s \phi + u\hat{F}'(\phi), \\
\frac{du}{dt} & = \alpha \Big ( - \frac{d}{dt} E_0(\phi) + u\int_\Omega \hat{F}'(\phi) \phi_t \, dx \Big ),
\end{alignedat}
\end{equation}
where $E_0(\phi) = \int_\Omega \hat{F}(\phi) \, dx = \int_\Omega F(\phi) - \frac{s}{2} \phi^2 \, dx$. The parameter $\alpha$ can be regarded as a stabilizing parameter, where sufficiently small values of $\alpha$ serve to significantly slow down the deviation of $u(t)$ from the ideal value of $1$ during the discrete evolution. Unlike the OSAV formulation, the nonlinear free energy functional $E_0(\phi) = \int_\Omega \hat{F}(\phi) \, dx$ need not be bounded from below since there are no expressions in \eqref{sys:CSAV} that involve dividing by $E_0(\phi)$.

\subsection{Time discretization}
For a fixed time interval $[0,T]$, we introduce an equidistant partition $[0,T] = \bigcup_{i=1}^{N_\tau} [t_{i-1}, t_{i}]$ with $t_i = i \tau$ for $i = 1, \dots, N_\tau$ and time step $\tau := \frac{T}{N_\tau}$. The solutions $\phi(t_n)$ and $\mu(t_n)$ at time instance $t_n$ are approximated by $\phi^n$ and $\mu^n$. Then, a first-order scheme based on the Backward Euler method (BDF1) for the CSAV reformation \eqref{sys:CSAV} reads as
\begin{equation}\label{sys:CSAV:BDF1}
\begin{alignedat}{2}
\frac{\phi^{n+1} - \phi^n}{\tau} & = -\mathcal{G}\mu^{n+1}, \\
\mu^{n+1} & = \mathcal{L}\phi^{n+1} + s \phi^{n+1} + u^n \hat{F}'(\phi^n), \\
u^{n+1} - u^n & = \alpha \Big ( - E_0(\phi^{n+1}) + E_0(\phi^n) + u^n \int_\Omega \hat{F}'(\phi^n) (\phi^{n+1} - \phi^n) \, dx \Big ).
\end{alignedat}
\end{equation}
The scheme \eqref{sys:CSAV:BDF1} is unconditionally stable and satisfies the following
\begin{equation}\label{CSAV:BDF1:stab}
\begin{aligned}
& \int_\Omega \frac{1}{2} (\mathcal{L} \phi^{n+1}) \phi^{n+1} + F(\phi^{n+1}) \, dx + \frac{u^{n+1}}{\alpha} + \tau \int_\Omega (\mathcal{G} \mu^{n+1}) \mu^{n+1} \, dx \\
& \quad \leq  \int_\Omega \frac{1}{2} (\mathcal{L} \phi^{n}) \phi^{n+1} + F(\phi^{n}) \, dx + \frac{u^{n}}{\alpha}.
\end{aligned}
\end{equation}
Compared to the dissipative structure of the OSAV scheme \eqref{SAV:BDF1:stab}, the original potential function $F(\phi) = \frac{s}{2} \phi^2 + \hat{F}(\phi)$ appears in \eqref{CSAV:BDF1:stab}, but appended with a different contribution stemming from the scalar auxiliary variable $u$. We refer to Table~\ref{tab:SAV} for a summary of the auxiliary variable and first-order-in-time discretizations of various SAV-based methods. Second-order-in-time, unconditionally energy stable Crank--Nicolson and BDF2 variants of \eqref{sys:CSAV:BDF1} can be found in \cite{ZhangWangCSAV}.

\begin{table}[h!]
    \centering
    \begin{tabular}{|| c | c | c ||}
    \hline
    Scheme & Auxiliary variable & Discretization \\
    \hline
    \makecell[c]{OSAV  \\ \cite{ShenXuYang} } & $q(t) = \sqrt{E_0(\phi)+C_0}$ & $\begin{cases}
 \mu^{n+1} = \mathcal{L}\phi^{n+1} + s\phi^{n+1} + \frac{q^{n+1}\hat{F}'(\phi^n)}{\sqrt{E_0(\phi^n)+C_0}}, \\
        q^{n+1} - q^n = \frac{(\hat{F}'(\phi^n),\phi^{n+1}-\phi^n)}{2\sqrt{E_0(\phi^n)+C_0}}.
    \end{cases}$ \\
    \hline
    \makecell[c]{RSAV  \\ \cite{JiangRSAV}} & $q(t) = \sqrt{E_0(\phi)+C_0}$ & $\begin{cases}
        \mu^{n+1} = \mathcal{L}\phi^{n+1} + s\phi^{n+1} + \frac{\widehat{q}^{n+1}\hat{F}'(\phi^n)}{\sqrt{E_0(\phi^n)+C_0}}, \\
        \widehat{q}^{n+1} - q^n = \frac{(\hat{F}'(\phi^n),\phi^{n+1}-\phi^n)}{2\sqrt{E_0(\phi^n)+C_0}}, \\
        q^{n+1} = \xi \widehat{q}^{n+1} + (1-\xi)E_0(\phi^{n+1}).
    \end{cases}$\\
    \hline
     \makecell[c]{W-SAV \\ \cite{HuangWeightedSAV}} & $q(t) = \sqrt{E_0(\phi) + C_0}$ & $\begin{cases}        \mu^{n+1} = \mathcal{L}\phi^{n+1} + s\phi^{n+1} + \frac{q^{n+1}\hat{F}'(\phi^n)}{\sqrt{E_0(\phi^n)+C_0}}, \\
       2\lambda q^{n+1}(q^{n+1} - q^n) \\
       \quad + (1-\lambda) (E_0(\phi^{n+1}) - E_0(\phi^n)) \\
       = \frac{q^{n+1}(\hat{F}'(\phi^n), \phi^{n+1} - \phi^n)}{\sqrt{E_0(\phi^n) + C_0}}
    \end{cases}$ \\
    \hline
    \makecell[c]{G-SAV  \\ \cite{ChengLiuShen} } & $q(t) = G(E_0(\phi)+C_0)$ & $\begin{cases}
 \mu^{n+1} = \mathcal{L}\phi^{n+1} + s\phi^{n+1} + \frac{q^{n}\hat{F}'(\phi^n)}{G(E_0(\phi^n)+C_0)}, \\
        G^{-1}(q^{n+1}) - G^{-1}(q^n) = \frac{q^n(\hat{F}'(\phi^n),\phi^{n+1}-\phi^n)}{G(E_0(\phi^n)+C_0)}.
    \end{cases}$ \\
    \hline
    \makecell[c]{ESAV \\ \cite{LiuLiESAV}} & $q(t) = \exp(E_0(\phi))$ & $\begin{cases}
      \mu^{n+1} = \mathcal{L}\phi^{n+1} + s\phi^{n+1} + \frac{q^n\hat{F}'(\phi^n)}{\exp(E_0(\phi^n))}, \\
        \ln(q^{n+1}) - \ln(q^n) = \frac{q^n(\hat{F}'(\phi^n),\phi^{n+1}-\phi^n)}{\exp(E_0(\phi^n))}.
    \end{cases}$ \\
    \hline
    \makecell[c]{RESAV \\ \cite{ZhangLiRESAV}} & $q(t) = \exp(E_0(\phi))$ & $\begin{cases}        \mu^{n+1} = \mathcal{L}\phi^{n+1} + s\phi^{n+1} + \frac{q^n\hat{F}'(\phi^n)}{\exp(E_0(\phi^n))}, \\
    \ln(\widehat{q}^{n+1}) - \ln(q^n) = \frac{q^n(\hat{F}'(\phi^n),\phi^{n+1}-\phi^n)}{\exp(E_0(\phi^n))}, \\
    q^{n+1} = \xi \widehat{q}^{n+1} + (1-\xi)\exp(E_0(\phi^{n+1})).
    \end{cases}$ \\
    \hline
         \makecell[c]{GSAV \\ \cite{HuangShenBDFk}} & $q(t) = E_0(\phi) + C_0$ & $\begin{cases}  \bar{\phi}^{n+1} - \phi^n = - \tau \mathcal{G} \mu^{n+1}, \\
         \mu^{n+1} = \mathcal{L} \bar{\phi}^{n+1}+ s\bar{\phi}^{n+1} + \hat{F}'(\phi^n), \\
       q^{n+1} - q^n = -\tau \xi^{n+1} K(\bar{\phi}^{n+1}), \\  \xi^{n+1} = \frac{q^{n+1}}{E(\bar{\phi}^{n+1}) + C_0}, \\
       \phi^{n+1} = (1 - (1-\xi^{n+1})^2) \bar{\phi}^{n+1}.
    \end{cases}$ \\
    \hline    
    \makecell[c]{CSAV \\ \cite{ZhangWangCSAV}} & $\begin{cases}
        q(t) = \sqrt{E_0(\phi)+C_0}, \\
        u(t) = \frac{q(t)}{\sqrt{E_0(\phi)+C_0}}.
    \end{cases}$ & $\begin{cases}
        \mu^{n+1} = \mathcal{L}\phi^{n+1} + s\phi^{n+1} + u^n\hat{F}'(\phi^n),\\
        u^{n+1} = u^n + \alpha(u^n(\hat{F}'(\phi^n),\phi^{n+1}-\phi^n) ) \\
        \qquad \quad - \alpha(E_0(\phi^{n+1})-E_0(\phi^n)).
    \end{cases}$ \\
    \hline
    \end{tabular}
    \caption{A summary of various first-order-in-time scalar auxiliary variable approaches proposed for the gradient flow system \eqref{sys}. We use $(\cdot,\cdot)$ to denote the $L^2(\Omega)$-inner product. The parameter $\xi \in [0,1]$ in the RSAV and RESAV methods and the weight $\lambda$ in the W-SAV method are computed through solving a one-dimensional optimization problem. In the GSAV method of \cite{HuangShenBDFk}, it is assumed system \eqref{sys} fulfills a dissipation law $\frac{d}{dt} (E_0(\phi) + \int_\Omega \frac{1}{2}(\mathcal{L} \phi) \phi \, dx ) = -K(\phi)$ with dissipation functional $K$.}
    \label{tab:SAV}
\end{table}

\section{Proposed variants of the CSAV approach}\label{sec:proposed}
The primary advantage of the CSAV approach compared to the OSAV approach lies in the implementation. Due to the implicit treatment of the auxiliary variable $q$ in \eqref{sys:3:SAV}, the advancement of a single time step in the OSAV scheme \eqref{sys:3:SAV} requires first computing the quantity $\int_\Omega \hat{F}'(\phi^n) \phi^{n+1} \, dx$, leading to a total computational cost of solving two linear systems for the update to $(\phi^{n+1}, \mu^{n+1})$. On the other hand, the CSAV scheme is explicit in the update of the auxiliary variable $u$, and so the update to $(\phi^{n+1}, \mu^{n+1})$ only requires solving one linear system, essentially half of the computational cost of OSAV.

Although the original system energy $\int_\Omega \frac{1}{2} (\mathcal{L} \phi) \phi + F(\phi) \, dx $ appears in \eqref{CSAV:BDF1:stab}, augmented by a constant $\frac{u}{\alpha}$, from an analytical point of view this hinders the subsequent convergence and error analysis. This is due to the fact that at the discrete level, there is no guarantee that $u^n$, $n = 1, 2, \dots$, is non-negative. This is unlike \eqref{SAV:BDF1:stab} where uniform bounds in appropriate Lebesgue/Sobolev norms can be established for the discrete solutions as the $|q^{n+1}|^2$ term is non-negative and hence can be neglected. Particularly, the convergence and error analysis performed in \cite[Appendix]{ZhangWangCSAV} for the first-order CSAV scheme \eqref{sys:CSAV:BDF1} applied to the Allen--Cahn equation assumes uniform $H^2(\Omega)$-bounds for the discrete solutions. In the following we propose two variants of the CSAV approach that elevates this issue and opens up a rigorous error analysis.

\subsection{Square-CSAV}
We focus on the quantity $u^2$, which after taking the time derivative leads to the ordinary differential equation
\begin{align*}
\frac{d}{dt} (u^2) = 2 u \frac{du}{dt} = 2 \frac{du}{dt} = \frac{1}{ Q(\phi(t))^2} \Big (\frac{d}{dt} E_0(\phi(t)) - u \int_\Omega \hat{F}'(\phi(t)) \phi_t(t) \, dx \Big )
\end{align*}
where we used the relation $u(t) \equiv 1$ holding at the continuous level. Multiplying the right-hand side by the function $\beta(t) = - \alpha Q(\phi(t))^2$ for a fixed positive constant $\alpha$ yields an analogous equation to \eqref{u:ODE}:
\begin{align}\label{u2:ODE}
\frac{d}{dt} u^2 = \alpha \Big ( - \frac{d}{dt} E_0(\phi) + u \int_\Omega \hat{F}'(\phi) \phi_t \, dx \Big ).
\end{align}
The square-CSAV (S-CSAV) reformulation of the system \eqref{sys} reads as
\begin{equation}\label{sys:SquareCSAV}
\begin{alignedat}{2}
\phi_t & = -\mathcal{G}\mu, \\
\mu & = \mathcal{L}\phi + s \phi + u\hat{F}'(\phi), \\
\frac{d}{dt} u^2 & = \alpha \Big ( - \frac{d}{dt} E_0(\phi) + u\int_\Omega \hat{F}'(\phi) \phi_t \, dx \Big ),
\end{alignedat}
\end{equation}
with an associated modified energy functional
\begin{align}\label{Energy:SCSAV}
E_{\mathrm{S}} (\phi, u) = \int_\Omega \frac{1}{2}(\mathcal{L} \phi) \phi + F(\phi) \, dx + \frac{u^2}{\alpha}.
\end{align}

\subsubsection{First-order BDF1 scheme}
Based on the S-CSAV reformulation \eqref{sys:SquareCSAV}, a first-order-in-time scheme based on the Backward Euler method reads as
\begin{equation}\label{sys:SquareCSAV:BDF1}
\begin{alignedat}{2}
\frac{\phi^{n+1} - \phi^n}{\tau} & = -\mathcal{G}\mu^{n+1}, \\
\mu^{n+1} & = \mathcal{L}\phi^{n+1} + s \phi^{n+1} + u^n \hat{F}'(\phi^n), \\
|u^{n+1}|^2 - |u^n|^2 & = \alpha \Big ( - E_0(\phi^{n+1}) + E_0(\phi^n) + u^n \int_\Omega \hat{F}'(\phi^n) (\phi^{n+1} - \phi^n) \, dx \Big ).
\end{alignedat}
\end{equation}
Let $\mathbb{I}$ denote the identity operator, then from the first two equations of \eqref{sys:SquareCSAV:BDF1}, we can solve for $\phi^{n+1}$ with the linear system
\begin{align}\label{BDF1:phi}
\Big ( \frac{1}{\tau} \mathbb{I} + \mathcal{G}(\mathcal{L} + s \mathbb{I}) \Big ) \phi^{n+1} = \frac{1}{\tau} \phi^n - u^n \mathcal{G} \hat{F}'(\phi^{n}).
\end{align}
Then, the quantity $|u^{n+1}|^2$ is computed explicitly by the third equation of \eqref{sys:SquareCSAV:BDF1}, and we take $u^{n+1}$ as the positive square root of $|u^{n+1}|^2$ for the next iterate. In practice, we pick the constant $\alpha$ sufficiently small to ensure that $|u^{n+1}|^2$ computed from the third equation of \eqref{sys:SquareCSAV:BDF1} is positive.

\begin{lem}\label{lem:SCSAV:BDF1:stab}
For all $n \geq 0$, given $\phi^{n}$ and $u^n$, the S-CSAV-BDF1 scheme \eqref{sys:SquareCSAV:BDF1} is unconditionally energy stable:
\[
E_{\mathrm{S}}(\phi^{n+1}, u^{n+1}) + \tau \int_\Omega (\mathcal{G} \mu^{n+1}) \mu^{n+1} \, dx \leq  E_{\mathrm{S}}(\phi^n, u^n),
\]
where $E_{\mathrm{S}}$ is defined in \eqref{Energy:SCSAV}.
\end{lem}

\begin{proof}
We begin by testing the first two equations of \eqref{sys:SquareCSAV:BDF1} by $\tau \mu^{n+1}$ and $\phi^{n+1} - \phi^n$, respectively, and using the identity $2(a-b)a = a^2 - b^2 + (a-b)^2$ leads to 
\begin{align*}
& \int_\Omega \frac{1}{2} \Big ((\mathcal{L} \phi^{n+1}) \phi^{n+1} - (\mathcal{L} \phi^n) \phi^n + (\mathcal{L}(\phi^{n+1} - \phi^n))(\phi^{n+1} - \phi^n) \Big ) \, dx \\
& \quad + \int_\Omega \frac{s}{2} \Big ( |\phi^{n+1}|^2 - |\phi^n|^2 + |\phi^{n+1} - \phi^n|^2 \Big ) \, dx + u^n \int_\Omega \hat{F}'(\phi^n) (\phi^{n+1} - \phi^n) \, dx \\
& \quad + \tau \int_\Omega (\mathcal{G} \mu^{n+1}) \mu^{n+1} \, dx = 0.
\end{align*}
Using the third equation of \eqref{sys:SquareCSAV:BDF1} to rewrite the penultimate term on the left-hand side:
\[
u^n \int_\Omega \hat{F}'(\phi^n)(\phi^{n+1} - \phi^n) \, dx = \frac{|u^{n+1}|^2}{\alpha} - \frac{|u^n|^2}{\alpha} + E_0(\phi^{n+1}) - E_0(\phi^n),
\]
recalling that $E_0(\phi) + \int_\Omega \frac{s}{2} \phi^2\, dx = \int_\Omega F(\phi) \, dx$ and neglecting the non-negative terms $|\phi^{n+1} - \phi^n|^2$ and $(\mathcal{L}(\phi^{n+1} - \phi^n))(\phi^{n+1} - \phi^n)$ yields the desired unconditional energy stability with respect to $E_{\mathrm{S}}$.
\end{proof}

\subsubsection{Second-order BDF2 scheme}
Let $\bar{\phi}^n := 2 \phi^n - \phi^{n-1}$ and $\bar{u}^n := 2u^n - u^{n-1}$. A second-order-in-time scheme based on the BDF2 method reads as
\begin{align}\label{sys:SquareCSAV:BDF2}
\notag \frac{3\phi^{n+1} - 4\phi^n + \phi^{n-1}}{2\tau} & = -\mathcal{G}\mu^{n+1}, \\
\mu^{n+1} & = \mathcal{L}\phi^{n+1} + s \phi^{n+1} + \bar{u}^n \hat{F}'(\bar{\phi}^n), \\
\notag 3|u^{n+1}|^2 - 4|u^n|^2 + |u^{n-1}|^2 & = \alpha \Big ( - 3E_0(\phi^{n+1}) + 4E_0(\phi^n) - E_0(\phi^{n-1}) \\
\notag & \quad + \bar{u}^n \int_\Omega \hat{F}'(\bar{\phi}^n) (3\phi^{n+1} - 4\phi^n + \phi^{n-1}) \, dx \Big ).
\end{align}
Computing $\phi^1$ by either the BDF1 scheme \eqref{sys:SquareCSAV:BDF1} or by a Runge--Kutta method, for $n \geq 1$ we solve for $\phi^{n+1}$ with the linear system
\begin{align}\label{BDF2:phi}
\Big (\frac{3}{2\tau} \mathbb{I} + \mathcal{G}(\mathcal{L} + s \mathbb{I}) \Big ) \phi^{n+1} = \frac{4 \phi^n - \phi^{n-1}}{2\tau} - \bar{u}^n \mathcal{G} \hat{F}'(\bar{\phi}^n).
\end{align}
Then, the quantity $|u^{n+1}|^2$ is computed explicitly by the third equation of \eqref{sys:SquareCSAV:BDF2}, and we take $u^{n+1}$ as the positive square root of $|u^{n+1}|^2$ for the next iterate. We define the discrete modified energy functional
\begin{equation}\label{Energy:SCSAV:BDF2}
\begin{aligned}
    E_{\mathrm{S}2}(\phi_1, \phi_2, u_1, u_2) & = E_{\mathrm{S}}(\phi_1, u_1) + \frac{1}{2} \int_\Omega (\mathcal{L}(2 \phi_1- \phi_2)) (2 \phi_1 - \phi_2) \, dx \\
    & \quad + \frac{s}{2} \| 2 \phi_1 - \phi_2 \|_{L^2(\Omega)}^2  + 2 E_0(\phi_1) - E_0(\phi_2) + \frac{1}{\alpha}(2 |u_1|^2 - |u_2|^2).
\end{aligned}
\end{equation}

\begin{lem}\label{lem:SCSAV:BDF2:stab}
For all $n \geq 1$, given $\phi^{n}$, $\phi^{n-1}$, $u^{n}$ and $u^{n-1}$, the S-CSAV-BDF2 scheme \eqref{sys:SquareCSAV:BDF2} is unconditionally energy stable:
\[
E_{\mathrm{S}2}(\phi^{n+1}, \phi^{n}, u^{n+1}, u^n) + 2\tau \int_\Omega (\mathcal{G} \mu^{n+1}) \mu^{n+1} \, dx \leq  E_{\mathrm{S}2}(\phi^n, \phi^{n-1}, u^n, u^{n-1}).
\]
\end{lem}

\begin{proof}
We begin by testing the first two equations of \eqref{sys:SquareCSAV:BDF2} by $2\tau \mu^{n+1}$ and $3\phi^{n+1} - 4 \phi^n + \phi^{n-1}$, respectively, and using the identity
\[
2(3a - 4b + c)a = a^2 + (2a - b)^2 - b^2 - (2b-c)^2 + (a-2b+c)^2
\]
leads to 
\begin{align*}
& \frac{1}{2} \int_\Omega (\mathcal{L} \phi^{n+1}) \phi^{n+1} - (\mathcal{L} \phi^n) \phi^n + s |\phi^{n+1}|^2 - s |\phi^n|^2 \, dx \\
& \quad + \frac{1}{2} \int_\Omega (\mathcal{L}(2 \phi^{n+1} - \phi^n))(2 \phi^{n+1} - \phi^n)   - (\mathcal{L}(2 \phi^{n} - \phi^{n-1}))(2 \phi^{n} - \phi^{n-1}) \, dx \\
& \quad + \frac{s}{2} \int_\Omega |2 \phi^{n+1} - \phi^n|^2 - |2 \phi^{n} - \phi^{n-1}|^2 \, dx \\
& \quad + (2 u^n - u^{n-1}) \int_\Omega \hat{F}'(2 \phi^n - \phi^{n-1})(3\phi^{n+1} - 4 \phi^n + \phi^{n-1}) \, dx \\
& \quad + 2\tau \int_\Omega (\mathcal{G} \mu^{n+1}) \mu^{n+1} \, dx \leq 0,
\end{align*}
where we have neglected non-negative terms involving $\phi^{n+1} - 2 \phi^n + \phi^{n-1}$. Using the third equation of \eqref{sys:SquareCSAV:BDF2} to rewrite the penultimate term on the left-hand side:
\begin{align*}
& (2 u^n - u^{n-1}) \int_\Omega \hat{F}'(2 \phi^n - \phi^{n-1})(3\phi^{n+1} - 4 \phi^n + \phi^{n-1}) \, dx \\
& \quad = \frac{1}{\alpha} \Big ( 3|u^{n+1}|^2 - 4 |u^n|^2 + |u^{n-1}|^2 \Big ) + (3 E_0(\phi^{n+1}) - 4 E_0(\phi^n) + E_0(\phi^{n-1})) \\
& \quad = \frac{1}{\alpha} \Big ( |u^{n+1}|^2 - |u^{n}|^2 + (2 |u^{n+1}|^2 - |u^n|^2) - (2|u^n|^2 - |u^{n-1}|^2) \Big ) \\
& \qquad + (E_0(\phi^{n+1}) -  E_0(\phi^n) + (2 E_0(\phi^{n+1}) - E_0(\phi^n)) - (2 E_0(\phi^n)- E_0(\phi^{n-1}))) 
\end{align*}
yields the desired unconditional energy stability with respect to $E_{\mathrm{S}2}$.
\end{proof}

\subsubsection{Second-order Crank--Nicolson scheme}
Let $\phi^{n+\frac{1}{2}} := \frac{1}{2}(\phi^{n+1} + \phi^n)$, $\widetilde{\phi}^{n+\frac{1}{2}} := \frac{1}{2} (3 \phi^n - \phi^{n-1})$ and $\widetilde{u}^{n+\frac{1}{2}} := \frac{1}{2}(3 u^{n} - u^{n-1})$. A second-order-in-time scheme based on the Crank--Nicolson method reads as
\begin{align}\label{sys:SquareCSAV:CN}
\notag \frac{\phi^{n+1} - \phi^n}{\tau} & = -\mathcal{G}\mu^{n+\frac{1}{2}}, \\
\mu^{n+\frac{1}{2}} & = \mathcal{L}\phi^{n+\frac{1}{2}} + s \phi^{n+\frac{1}{2}}  + \widetilde{u}^{n+\frac{1}{2}} \hat{F}'(\widetilde{\phi}^{n+\frac{1}{2}}), \\
\notag |u^{n+1}|^2 - |u^n|^2 & = \alpha \Big ( - E_0(\phi^{n+1}) + E_0(\phi^n) + \widetilde{u}^{n+\frac{1}{2}} \int_\Omega \hat{F}' (\widetilde{\phi}^{n+\frac{1}{2}}) (\phi^{n+1} - \phi^n) \, dx \Big )
\end{align}
From the first two equations of \eqref{sys:SquareCSAV:CN} we can solve for $\phi^{n+1}$ with the linear system
\[
\Big ( \frac{1}{\tau} \mathbb{I} + \frac{1}{2} \mathcal{G}(\mathcal{L} + s \mathbb{I}) \Big ) \phi^{n+1} = \frac{1}{\tau} \phi^n - \mathcal{G}\Big ( \frac{1}{2}(\mathcal{L} + s \mathbb{I}) \phi^n + \widetilde{u}^{n+\frac{1}{2}} \hat{F}'(\widetilde{\phi}^{n+\frac{1}{2}}) \Big ).
\]
Then, the quantity $|u^{n+1}|^2$ is computed explicitly by the third equation of \eqref{sys:SquareCSAV:CN}, and we take $u^{n+1}$ as the positive square root of $|u^{n+1}|^2$ for the next iterate.

\begin{lem}\label{lem:SCSAV:CN:stab}
For all $n \geq 1$, given $\phi^n$, $\phi^{n-1}$, $u^n$ and $u^{n-1}$, the S-CSAV-CN scheme \eqref{sys:SquareCSAV:CN} is unconditionally energy stable:
\[
E_{\mathrm{S}}(\phi^{n+1}, u^{n+1}) + \tau \int_\Omega (\mathcal{G} \mu^{n+\frac{1}{2}}) \mu^{n+\frac{1}{2}} \, dx \leq E_{\mathrm{S}}(\phi^n, u^n).
\]
\end{lem}

\begin{proof}
We begin by testing the first two equations of \eqref{sys:SquareCSAV:CN} by $\tau \mu^{n+\frac{1}{2}}$ and $\phi^{n+1} - \phi^n$, respectively, leading to 
\begin{align*}
& \frac{1}{2} \int_\Omega (\mathcal{L} \phi^{n+1}) \phi^{n+1} - (\mathcal{L} \phi^n) \phi^n + s |\phi^{n+1}|^2 - s |\phi^n|^2 \, dx \\
& \quad + \widetilde{u}^{n+\frac{1}{2}} \int_\Omega \hat{F}' (\widetilde{\phi}^{n+\frac{1}{2}}) (\phi^{n+1} - \phi^n) \, dx  +  \tau \int_\Omega (\mathcal{G} \mu^{n+\frac{1}{2}}) \mu^{n+\frac{1}{2}} \, dx = 0.
\end{align*}
Using the third equation of \eqref{sys:SquareCSAV:CN} to rewrite the penultimate term on the left-hand side:
\begin{align*}
 \widetilde{u}^{n+\frac{1}{2}} \int_\Omega \hat{F}' (\widetilde{\phi}^{n+\frac{1}{2}}) (\phi^{n+1} - \phi^n) \, dx = \frac{1}{\alpha} \Big ( |u^{n+1}|^2 - |u^n|^2 \Big ) + E_0(\phi^{n+1}) - E_0(\phi^n)   
\end{align*}
yields the desired unconditional energy stability with respect to $E_{\mathrm{S}}$.
\end{proof}

\subsection{Absolute-CSAV}
The next variant focuses on the deviation of the auxiliary variable $u$ from its ideal value $1$. For fixed $0 < \eta < 1$, we consider
\begin{align*}
& \frac{d}{dt} \sqrt{(u-\eta)^2} = \frac{(u-\eta)}{\sqrt{(u-\eta)^2}} \frac{du}{dt} \\
& \quad = \frac{(u-\eta)}{\sqrt{(u-\eta)^2}} \frac{1}{2 Q(\phi(t))^2} \Big (\frac{d}{dt} E_0(\phi(t)) - u \int_\Omega \hat{F}'(\phi(t)) \phi_t(t) \, dx \Big ).
\end{align*}
Multiplying the right-hand side by the function $\beta(t) = -2 \alpha Q(\phi(t))^2 \mathrm{sgn}(u-\eta)$ for a fixed positive constant $\alpha$ yields
\[
\frac{d}{dt} \sqrt{(u-\eta)^2} = \alpha \Big ( - \frac{d}{dt} E_0(\phi) + u \int_\Omega \hat{F}'(\phi) \phi_t \, dx \Big ).
\]
Formally taking the limit $\eta \to 1$ leads to 
\[
\frac{d}{dt} |u-1| = \alpha \Big ( - \frac{d}{dt} E_0(\phi) + u \int_\Omega \hat{F}'(\phi) \phi_t \, dx \Big )
\]
furnished with the initial condition $u(t = 0) = 1$. This motivates the following absolute-CSAV (A-CSAV) reformation of the system \eqref{sys}:
\begin{equation}\label{sys:AbsCSAV}
\begin{alignedat}{2}
\phi_t & = -\mathcal{G}\mu, \\
\mu & = \mathcal{L}\phi + s \phi + u\hat{F}'(\phi), \\
\frac{d}{dt} |u-1| & = \alpha \Big ( - \frac{d}{dt} E_0(\phi) + u\int_\Omega \hat{F}'(\phi) \phi_t \, dx \Big ),
\end{alignedat}
\end{equation}
with an associated modified energy functional
\begin{align}\label{Energy:ACSAV}
E_{\mathrm{A}} (\phi, u) = \int_\Omega \frac{1}{2}(\mathcal{L} \phi) \phi + F(\phi) \, dx + \frac{|u-1|}{\alpha}.
\end{align}

\subsubsection{First-order BDF1 scheme}
Based on the A-CSAV reformulation \eqref{sys:AbsCSAV}, a first-order-in-time scheme based on the Backward Euler method reads as
\begin{equation}\label{sys:AbsCSAV:BDF1}
\begin{alignedat}{2}
\frac{\phi^{n+1} - \phi^n}{\tau} & = -\mathcal{G}\mu^{n+1}, \\
\mu^{n+1} & = \mathcal{L}\phi^{n+1} + s \phi^{n+1} + u^n \hat{F}'(\phi^n), \\
|u^{n+1}-1| - |u^n-1| & = \alpha \Big ( - E_0(\phi^{n+1}) + E_0(\phi^n) + u^n \int_\Omega \hat{F}'(\phi^n) (\phi^{n+1} - \phi^n) \, dx \Big ).
\end{alignedat}
\end{equation}
Similar to the S-CSAV-BDF1 scheme \eqref{sys:SquareCSAV:BDF1}, we can solve for $\phi^{n+1}$ with the linear system \eqref{BDF1:phi}. Then, the quantity $r^{n+1} := |u^{n+1}- 1|$ is computed explicitly by the third equation of \eqref{sys:AbsCSAV:BDF1}. For the next iterate we set
\[
u^{n+1} = 1 + r^{n+1}.
\]
In the case where $r^{n+1} < 1$, there are two possible candidates for $u^{n+1}$ and we pick the one with the larger value as $u^{n+1}$. As with the S-CSAV schemes, in practice, we pick the constant $\alpha$ sufficiently small to ensure that $r^{n+1} := |u^{n+1}-1|$ computed from the third equation of \eqref{sys:AbsCSAV:BDF1} is positive.

\begin{lem}\label{lem:ACSAV:BDF1:stab}
For all $n \geq 0$, given $\phi^{n}$ and $u^n$, the A-CSAV-BDF1 scheme \eqref{sys:AbsCSAV:BDF1} is unconditionally energy stable:
\[
E_{\mathrm{A}}(\phi^{n+1}, u^{n+1}) + \tau \int_\Omega (\mathcal{G} \mu^{n+1}) \mu^{n+1} \, dx \leq  E_{\mathrm{A}}(\phi^n, u^n),
\]
where $E_{\mathrm{A}}$ is defined in \eqref{Energy:ACSAV}.
\end{lem}

\begin{proof}
We begin by testing the first two equations of \eqref{sys:AbsCSAV:BDF1} by $\tau \mu^{n+1}$ and $\phi^{n+1} - \phi^n$, respectively, and using the identity $2(a-b)a = a^2 - b^2 + (a-b)^2$ leads to 
\begin{align*}
& \int_\Omega \frac{1}{2} \Big ((\mathcal{L} \phi^{n+1}) \phi^{n+1} - (\mathcal{L} \phi^n) \phi^n + (\mathcal{L}(\phi^{n+1} - \phi^n))(\phi^{n+1} - \phi^n) \Big ) \, dx \\
& \quad + \int_\Omega \frac{s}{2} \Big ( |\phi^{n+1}|^2 - |\phi^n|^2 + |\phi^{n+1} - \phi^n|^2 \Big ) \, dx + u^n \int_\Omega \hat{F}'(\phi^n) (\phi^{n+1} - \phi^n) \, dx \\
& \quad + \tau \int_\Omega (\mathcal{G} \mu^{n+1}) \mu^{n+1} \, dx = 0.
\end{align*}
Using the third equation of \eqref{sys:AbsCSAV:BDF1} to rewrite the penultimate term on the left-hand side:
\[
u^n \int_\Omega \hat{F}'(\phi^n)(\phi^{n+1} - \phi^n) \, dx = \frac{|u^{n+1}-1|}{\alpha} - \frac{|u^n-1|}{\alpha} + E_0(\phi^{n+1}) - E_0(\phi^n),
\]
recalling that $E_0(\phi) + \int_\Omega \frac{s}{2} \phi^2\, dx = \int_\Omega F(\phi) \, dx$ and neglecting the non-negative terms $s|\phi^{n+1} - \phi^n|^2$ and $(\mathcal{L}(\phi^{n+1} - \phi^n)) \phi^{n+1} - \phi^n)$ yields the desired unconditional energy stability with respect to $E_{\mathrm{A}}$.
\end{proof}

\subsubsection{Second-order BDF2 scheme}
Let $\bar{\phi}^n := 2 \phi^n - \phi^{n-1}$ and $\bar{u}^n := 2u^n - u^{n-1}$. A second-order-in-time scheme based on the BDF2 method reads as
\begin{align}\label{sys:AbsCSAV:BDF2}
\notag \frac{3\phi^{n+1} - 4\phi^n + \phi^{n-1}}{2\tau} & = -\mathcal{G}\mu^{n+1}, \\
\mu^{n+1} & = \mathcal{L}\phi^{n+1} + s \phi^{n+1} + \bar{u}^n \hat{F}'(\bar{\phi}^n), \\
\notag 3|u^{n+1}-1| - 4|u^n-1| + |u^{n-1}-1| & = \alpha \Big ( - 3E_0(\phi^{n+1}) + 4E_0(\phi^n) - E_0(\phi^{n-1}) \\
\notag & \quad + \bar{u}^n \int_\Omega \hat{F}'(\bar{\phi}^n) (3\phi^{n+1} - 4\phi^n + \phi^{n-1}) \, dx \Big ).
\end{align}
The procedure to obtain $\phi^{n+1}$ is the same as the S-CSAV-BDF2 scheme \eqref{sys:SquareCSAV:BDF2}, and the update to $u^{n+1}$ follows from the A-CSAV-BDF1 scheme \eqref{sys:AbsCSAV:BDF1}. We define the discrete modified energy functional
\begin{equation}\label{Energy:ACSAV:BDF2}
\begin{aligned}
    E_{\mathrm{A}2}(\phi_1, \phi_2, u_1, u_2) & = E_{\mathrm{A}}(\phi_1, u_1) + \frac{1}{2} \int_\Omega (\mathcal{L}(2 \phi_1- \phi_2)) (2 \phi_1 - \phi_2) \, dx \\
    & \quad+ \frac{s}{2} \| 2 \phi_1 - \phi_2 \|_{L^2(\Omega)}^2   + 2 E_0(\phi_1) - E_0(\phi_2) \\
    & \quad + \frac{1}{\alpha}(2 |u_1-1| - |u_2-1|).
\end{aligned}
\end{equation}

\begin{lem}\label{lem:ACSAV:BDF2:stab}
For all $n \geq 1$, given $\phi^{n}$, $\phi^{n-1}$, $u^{n}$ and $u^{n-1}$, the A-CSAV-BDF2 scheme \eqref{sys:SquareCSAV:BDF2} is unconditionally energy stable:
\[
E_{\mathrm{A}2}(\phi^{n+1}, \phi^{n}, u^{n+1}, u^n) + 2\tau \int_\Omega (\mathcal{G} \mu^{n+1}) \mu^{n+1} \, dx \leq  E_{\mathrm{A}2}(\phi^n, \phi^{n-1}, u^n, u^{n-1}).
\]
\end{lem}
The proof is analogous to Lemma \ref{lem:SCSAV:BDF2:stab} and thus we omit the details.

\subsubsection{Second-order Crank--Nicolson scheme}
Let $\phi^{n+\frac{1}{2}} := \frac{1}{2}(\phi^{n+1} + \phi^n)$, $\widetilde{\phi}^{n+\frac{1}{2}} := \frac{1}{2} (3 \phi^n - \phi^{n-1})$ and $\widetilde{u}^{n+\frac{1}{2}} := \frac{1}{2}(3 u^{n} - u^{n-1})$. A second-order-in-time scheme based on the Crank--Nicolson method reads as
\begin{align}\label{sys:AbsCSAV:CN}
\notag \frac{\phi^{n+1} - \phi^n}{\tau} & = -\mathcal{G}\mu^{n+\frac{1}{2}}, \\
\mu^{n+\frac{1}{2}} & = \mathcal{L}\phi^{n+\frac{1}{2}} + s \phi^{n+\frac{1}{2}}  + \widetilde{u}^{n+\frac{1}{2}} \hat{F}'(\widetilde{\phi}^{n+\frac{1}{2}}), \\
\notag |u^{n+1}-1| - |u^n-1| & = \alpha \Big ( - E_0(\phi^{n+1}) + E_0(\phi^n) + \widetilde{u}^{n+\frac{1}{2}} \int_\Omega \hat{F}' (\widetilde{\phi}^{n+\frac{1}{2}}) (\phi^{n+1} - \phi^n) \, dx \Big ).
\end{align}
The procedure to obtain $\phi^{n+1}$ is the same as the S-CSAV-CN scheme \eqref{sys:SquareCSAV:CN}, and the update to $u^{n+1}$ follows from the A-CSAV-BDF1 scheme \eqref{sys:AbsCSAV:BDF1}. 

\begin{lem}\label{lem:ACSAV:CN:stab}
For all $n \geq 1$, given $\phi^n$, $\phi^{n-1}$, $u^n$ and $u^{n-1}$, the A-CSAV-CN scheme \eqref{sys:AbsCSAV:CN} is unconditionally energy stable:
\[
E_{\mathrm{A}}(\phi^{n+1}, u^{n+1}) + \tau \int_\Omega (\mathcal{G} \mu^{n+\frac{1}{2}}) \mu^{n+\frac{1}{2}} \, dx \leq E_{\mathrm{A}}(\phi^n, u^n).
\]
\end{lem}
The proof is analogous to Lemma \ref{lem:SCSAV:CN:stab} and thus we omit the details.

\subsection{Multiple SAV for gradient flows with multiple nonlinearities}
Our proposed variants can also adopt the multiple SAV idea to tackle gradient flows that involve multiple nonlinearities. We consider a modification of \eqref{sys:2} to 
\begin{equation}\label{MSAV:sys:2}
\begin{alignedat}{2}
\phi_t & = -\mathcal{G}\mu, \\
\mu & = \mathcal{L}\phi + s_1 \phi + \hat{F}_1'(\phi) + s_2 \phi + \hat{F}_2'(\phi),
\end{alignedat}
\end{equation}
involving two nonlinearities $F_1(\phi) = \hat{F}_1(\phi) + \frac{s_1}{2} \phi^2$ and $F_2(\phi) = \hat{F}_2(\phi) + \frac{s_2}{2} \phi^2$. Setting
\[
E_1(\phi) = \int_\Omega \hat{F}_1(\phi) \, dx, \quad E_2(\phi) = \int_\Omega \hat{F}_2(\phi) \, dx
\]
then a first-order BDF1 S-CSAV scheme for \eqref{MSAV:sys:2} reads as
\begin{equation}\label{sys:MSAV:SquareCSAV:BDF1}
\begin{alignedat}{2}
\frac{\phi^{n+1} - \phi^n}{\tau} & = -\mathcal{G}\mu^{n+1}, \\
\mu^{n+1} & = \mathcal{L}\phi^{n+1} + (s_1 + s_2) \phi^{n+1} + u_1^n \hat{F}_1'(\phi^n) + u_2^n \hat{F}_2'(\phi^n), \\
|u_1^{n+1}|^2 - |u_1^n|^2 & = \alpha_1 \Big ( - E_1(\phi^{n+1}) + E_1(\phi^n) + u^n \int_\Omega \hat{F}_1'(\phi^n) (\phi^{n+1} - \phi^n) \, dx \Big ), \\
|u_2^{n+1}|^2 - |u_2^n|^2 & = \alpha_2 \Big ( - E_2(\phi^{n+1}) + E_2(\phi^n) + u^n \int_\Omega \hat{F}_2'(\phi^n) (\phi^{n+1} - \phi^n) \, dx \Big ),
\end{alignedat}
\end{equation}
while a first-order BDF1 A-CSAV scheme for \eqref{MSAV:sys:2} reads as
\begin{equation}\label{sys:MSAV:AbsCSAV:BDF1}
\begin{alignedat}{2}
\frac{\phi^{n+1} - \phi^n}{\tau} & = -\mathcal{G}\mu^{n+1}, \\
\mu^{n+1} & = \mathcal{L}\phi^{n+1} + (s_1 + s_2) \phi^{n+1} + u_1^n \hat{F}_1'(\phi^n) + u_2^n \hat{F}_2'(\phi^n), \\
|u_1^{n+1}-1| - |u_1^n-1| & = \alpha_1 \Big ( - E_1(\phi^{n+1}) + E_1(\phi^n) + u^n \int_\Omega \hat{F}_1'(\phi^n) (\phi^{n+1} - \phi^n) \, dx \Big ), \\
|u_2^{n+1}-1| - |u_2^n-1| & = \alpha_2 \Big ( - E_2(\phi^{n+1}) + E_2(\phi^n) + u^n \int_\Omega \hat{F}_2'(\phi^n) (\phi^{n+1} - \phi^n) \, dx \Big ).
\end{alignedat}
\end{equation}
Second-order BDF2 and Crank--Nicholson schemes based on the S-CSAV and A-CSAV approaches for \eqref{MSAV:sys:2} can also be derived in a similar fashion.

\section{Error estimates in time for BDF1 schemes}\label{sec:errana}
In this section we perform an error analysis for the semi-discrete BDF1 schemes \eqref{sys:SquareCSAV:BDF1} and \eqref{sys:AbsCSAV:BDF1} with specific consideration for the Allen--Cahn equation $\mathcal{G} = \mathbb{I}$ and the Cahn--Hilliard equation $\mathcal{G} = - \Delta$, i.e., 
\begin{equation}\label{error:ana:sys}
\begin{alignedat}{2}
\phi_t & = -\mathcal{G}\mu && \quad \text{ in } \Omega, \\
\mu & = - \Delta \phi + F'(\phi) && \quad \text{ in } \Omega,
\end{alignedat}
\end{equation}
furnished with periodic or homogeneous Neumann boundary conditions. We omit the interfacial parameter $\eps$ in our analysis and refer to \cite{Ma} for the error analysis with polynomial dependence on $\eps^{-1}$ of the OSAV scheme for the Cahn--Hilliard equation. The potential function $F$ is assumed to satisfy
\begin{align}\label{ass:F}
F \in C^3(\R), \quad F''(s) \geq - C, \quad s F'(s) \geq b|s|^{p} - c \quad \forall s \in \R,
\end{align}
for constants $C,b,c, p > 0$, which allows us to recall the following analytical results from \cite{ShenXuSAVError}.

\begin{prop}[Proposition 2.1 of \cite{ShenXuSAVError}]
Let $\phi_0 \in L^2(\Omega)$ and suppose \eqref{ass:F} holds. Then, there exists a unique solution $\phi$ to the Allen--Cahn equation such that 
\[
\phi \in L^2(0,T;H^1(\Omega)) \cap L^p(0,T;L^p(\Omega)) \cap C^0([0,+\infty); L^2(\Omega))
\]
for all $T > 0$. If $\phi_0 \in H^1(\Omega)$, we further have
\[
\phi \in C^0([0,T];H^1(\Omega)) \cap L^2(0,T;H^2(\Omega))
\]
for all $T > 0$. If $\phi_0 \in H^2(\Omega)$ and $|F''(s)| \leq C(|s|^r + 1), \, r > 0 \text{ if } d = 1, 2; \, r\in (0,4) \text{ if } d = 3$ holds, then we further have
\[
\phi \in C^0([0,T];H^2(\Omega)) \cap L^2(0,T;H^3(\Omega))
\]
for all $T > 0$.
\end{prop}

\begin{prop}[Proposition 2.2 of \cite{ShenXuSAVError}]\label{prop:ShenXuProp2.2}
Let $\phi_0 \in L^2(\Omega)$ and suppose \eqref{ass:F} holds. Then, there exists a unique solution $\phi$ to the Cahn--Hilliard equation such that 
\[
\phi \in L^2(0,T;H^2(\Omega)) \cap L^p(0,T;L^p(\Omega)) \cap C^0([0,+\infty); L^2(\Omega))
\]
for all $T > 0$. If $\phi_0 \in H^2(\Omega)$ and $F$ further satisfies
\begin{align}
\label{F'':ass} |F''(s)| \leq C(|s|^r + 1), \, r > 0 \text{ if } d = 1, 2; \, r\in (0,4) \text{ if } d = 3, \\
\label{F''':ass} |F'''(s)| \leq C(|s|^{\tilde{r}} + 1), \, \tilde{r} > 0 \text{ if } d = 1, 2; \, \tilde{r} \in (0,3) \text{ if } d = 3, 
\end{align}
for all $s \in \R$, then we have
\[
\phi \in C^0([0,T];H^2(\Omega)) \cap L^2(0,T;H^4(\Omega))
\]
for all $T > 0$.
\end{prop}

\begin{prop}[Lemma 2.3 of \cite{ShenXuSAVError}]\label{prop:ShenXuLem2.3}
Assume $\| \phi \|_{H^1(\Omega)} \leq M$. Under \eqref{F'':ass}, for any $\phi \in H^3(\Omega)$ there exists $\sigma \in [0,1)$ and a constant $C(M) > 0$ such that 
\begin{align}\label{nablaF':est}
    \| \nabla F'(\phi) \|_{L^2(\Omega)}^2 \leq C(M) \big ( 1 + \| \nabla \Delta \phi \|_{L^2(\Omega)}^{2 \sigma} \big ).
\end{align}
Under \eqref{F'':ass} and \eqref{F''':ass}, for any $\phi \in H^4(\Omega)$, there exist $\sigma \in [0,1)$ and a constant $C(M) > 0$ such that 
\begin{align}\label{DeltaF':est}
\| \Delta F'(\phi) \|_{L^2(\Omega)}^2 \leq C(M) \big ( 1 + \| \Delta^2 \phi \|_{L^2(\Omega)}^{2 \sigma} \big ).
\end{align}
\end{prop}

Let $\{t_n\}_{n=0}^{N}$ be a uniform partition of $[0,T]$ with time step size $\tau$, where $N = \frac{T}{\tau}$ is a positive integer. We state the main result for the S-CSAV-BDF1 scheme \eqref{sys:SquareCSAV:BDF1}.

\begin{thm}\label{thm:SCSAV:err}
Let $\Phi$ denote the unique solution to the gradient flow system \eqref{error:ana:sys} furnished with initial condition $\Phi(t=0) = \phi_0$ on the time interval $[0,T]$, and let $u(t)$ denote the solution to the ODE \eqref{u:ODE} furnished with the initial condition $u(t=0) = 1$. Suppose
\begin{align*}
(\mathcal{G} = \mathbb{I}) \quad & \begin{cases}
\phi_0 \in H^3(\Omega), \\
\Phi \in L^\infty(0,T;W^{1,\infty}(\Omega)), \\
\Phi_t \in L^\infty(0,T;L^2(\Omega)), \\
\Phi_{tt} \in L^2(0,T;L^2(\Omega)),
\end{cases} \\
(\mathcal{G} = - \Delta)  \quad & \begin{cases}
\phi_0 \in H^4(\Omega), \\
\Phi \in L^\infty(0,T;W^{1,\infty}(\Omega)), \\
\Phi_t \in L^\infty(0,T;L^2(\Omega)) \cap L^2(0,T;H^1(\Omega)), \\
\Phi_{tt} \in L^2(0,T;H^1(\Omega)^*),
\end{cases}
\end{align*}
holds. Then, there exist $\tau_0 \in (0,1)$ depending on $\alpha$, and $C>0$, both independent of $\tau$, such that for all $\tau \in (0,\tau_0)$,
\begin{equation}\label{err:est:SCSAV}
\begin{aligned}
& \max_{k = 1, \dots, N} \Big ( s \|\phi(t_k) - \phi^k \|_{L^2(\Omega)}^2 + \| \nabla (\phi(t_k) - \phi^k) \|_{L^2(\Omega)}^2 + \frac{1}{\alpha} |1 - |u^k|^2| \Big ) \\
& \quad \leq C \tau^2 \times \begin{cases}
\int_0^T \| \Phi_t(s) \|_{L^2(\Omega)}^2 + \| \Phi_{tt}(s) \|_{L^2(\Omega)}^2 \, ds & \text{ if } \mathcal{G} = \mathbb{I}, \\
\int_0^T \| \Phi_t(s) \|_{H^1(\Omega)}^2 + \| \Phi_{tt}(s) \|_{H^1(\Omega)^*}^2 \, ds & \text{ if } \mathcal{G} = - \Delta.
\end{cases}
\end{aligned} 
\end{equation}
\end{thm}

The analogous result for the A-CSAV-BDF1 scheme \eqref{sys:AbsCSAV:BDF1} is formulated with $|1-u^k|$ replacing $|1 - |u^k|^2|$ in \eqref{err:est:SCSAV}:
\begin{thm}\label{thm:ACSAV:err}
Under the assumptions of Theorem \ref{thm:SCSAV:err}, there exist $\tau_0 \in (0,1)$ depending on $\alpha$, and $C>0$, both independent of $\tau$, such that for all $\tau \in (0,\tau_0)$,
\begin{equation}\label{err:est:ACSAV}
\begin{aligned}
& \max_{k = 1, \dots, N} \Big ( s \|\phi(t_k) - \phi^k \|_{L^2(\Omega)}^2 + \| \nabla (\phi(t_k) - \phi^k) \|_{L^2(\Omega)}^2 + \frac{1}{\alpha} |1 - u^k| \Big ) \\
& \quad \leq C \tau^2 \times \begin{cases}
\int_0^T \| \Phi_t(s) \|_{L^2(\Omega)}^2 + \| \Phi_{tt}(s) \|_{L^2(\Omega)}^2 \, ds & \text{ if } \mathcal{G} = \mathbb{I}, \\
\int_0^T \| \Phi_t(s) \|_{H^1(\Omega)}^2 + \| \Phi_{tt}(s) \|_{H^1(\Omega)^*}^2 \, ds & \text{ if } \mathcal{G} = - \Delta.
\end{cases}
\end{aligned} 
\end{equation}
\end{thm}

\begin{remark}
For a comparison, we state here (in our present notation) the main result in \cite[Appendix, Theorem 5]{ZhangWangCSAV} for the CSAV-BDF1 scheme \eqref{sys:CSAV:BDF1}: Suppose $\phi_0 \in H^2(\Omega)$, $\phi^n \in H^2(\Omega)$, $\Phi_t \in L^\infty(0,T;L^2(\Omega))$ and $\Phi_{tt} \in L^2(0,T;L^2(\Omega))$. Then, it holds that 
\begin{enumerate}
    \item[(i)] $\lim_{\alpha \to 0} |u^n - 1| =0$.
    \item[(ii)] $\lim_{\tau \to 0} \frac{1}{\alpha} |u^n - 1| = 0$.
    \item[(iii)] For all $n \leq \frac{T}{\tau}$, there exists $\alpha_0>0$ such that for all $\alpha \leq \alpha_0$ it holds that 
    \begin{align*}
    & \frac{1}{2} \| \nabla (\phi(t_n) - \phi^n) \|_{L^2(\Omega)}^2 + \frac{s}{2} \| \phi(t_n) - \phi^n) \|_{L^2(\Omega)}^2 \\
    & \quad \leq C \exp \Big ( \frac{C t_n}{1-C\tau} \Big ) \Big ( \tau^2 \int_0^T \| \Phi_{tt}(s) \|_{L^2(\Omega)}^2 + \| \Phi_t(s) \|_{L^2(\Omega)}^2 \, ds + \tau \alpha \Big ),
    \end{align*}
    with a constant $C>0$ dependent on  $\phi_0$, $\| \Phi \|_{L^\infty(0,T;W^{1,\infty}(\Omega))}$, $\| \Phi_{t} \|_{L^\infty(0,T;L^2(\Omega))}$, $T$ and $|\Omega|$.
\end{enumerate}
\end{remark}

Since the proof of Theorem \ref{thm:ACSAV:err} is almost identical to the proof of Theorem \ref{thm:SCSAV:err}, we present the details for the latter and highlight the differences at certain parts of the proof. We divide the proof into two parts: (i) establishing uniform $H^2(\Omega)$-boundedness for the discrete solutions; (ii) derivation of the error estimates. We first show the arguments for the Cahn--Hilliard equation, and detail the modifications for the Allen--Cahn equation afterwards.

\subsection{Uniform $H^2$-estimates}

\begin{lem}\label{lem:CH:H2:unif}
Let $\mathcal{G} = - \Delta$, and suppose \eqref{F'':ass}-\eqref{F''':ass} hold, with $\phi_0 \in H^4(\Omega)$. Then for all $k = 1, \dots, N$, there exists a positive constant $M$ independent of $\tau$ such that 
\begin{align}\label{CH:H1:est}
\| \phi^k \|_{H^1(\Omega)}^2 + |u^k|^2 \leq M,
\end{align}
and
\begin{equation}\label{CH:H2:est}
\begin{aligned}
& \| \Delta \phi^k \|_{L^2(\Omega)}^2 + \tau \Big ( \| \Delta^2 \phi^k \|_{L^2(\Omega)}^2 +  s \sum_{n=0}^{k-1} \| \nabla \Delta \phi^{n+1} \|_{L^2(\Omega)}^2 \Big ) \\
& \quad \leq C(M, T) + \| \Delta \phi_0 \|_{L^2(\Omega)}^2 + \tau \| \Delta^2 \phi_0 \|_{L^2(\Omega)}^2.
\end{aligned}
\end{equation}
\end{lem}

\begin{proof}
The growth assumption \eqref{ass:F} provides a quadratic lower bound: there exist positive constants $c_0$ and $C_0$ such that
\[
F(s) \geq c_0 |s|^2 - C_0 \quad \forall s \in \R.
\]
From Lemma \ref{lem:SCSAV:BDF1:stab}, the unconditional stability of the S-CSAV-BDF1 scheme \eqref{sys:SquareCSAV:BDF1} combined with the above quadratic lower bound easily yields the uniform $H^1$-estimate \eqref{CH:H1:est}. 

Observe from the first and second equations of \eqref{sys:SquareCSAV:BDF1} and elliptic regularity theory, it holds that $\phi^{n+1} \in H^4(\Omega)$ for any $n$. Testing the first equation of \eqref{sys:SquareCSAV:BDF1} by $\Delta^2 \phi^{n+1}$ and substituting the second equation of \eqref{sys:SquareCSAV:BDF1} leads to 
\begin{equation}\label{CH:H2:est:1}
\begin{aligned}
& \frac{1}{2} \Big (\| \Delta \phi^{n+1} \|_{L^2(\Omega)}^2 - \| \Delta \phi^n \|_{L^2(\Omega)}^2 + \| \Delta (\phi^{n+1} - \phi^n) \|_{L^2(\Omega)}^2 \Big ) \\
& \qquad + \tau \| \Delta^2 \phi^{n+1} \|_{L^2(\Omega)}^2 + \tau s \| \nabla \Delta \phi^{n+1} \|_{L^2(\Omega)}^2 \\
& \quad = \tau u^n \int_\Omega \Delta \hat{F}'(\phi^n) \Delta^2 \phi^{n+1} \, dx.
\end{aligned}
\end{equation}
For the right-hand side, by means of Young's inequality, the uniform estimate \eqref{CH:H1:est} for $|u^n|^2$, and \eqref{DeltaF':est} from Proposition \ref{prop:ShenXuLem2.3}, we find that 
\begin{align*}
\tau u^n \int_\Omega \Delta \hat{F}'(\phi^n) \Delta^2 \phi^{n+1} \, dx & \leq \tau C(M) \| \Delta \hat{F}'(\phi^n) \|_{L^2(\Omega)}^2 + \frac{\tau}{2} \| \Delta^2 \phi^{n+1} \|_{L^2(\Omega)}^2 \\
& \leq \tau C(M)\Big ( 1 + \| \Delta^2 \phi^n \|_{L^2(\Omega)}^{2\sigma} \Big ) + \frac{\tau}{2} \| \Delta^2 \phi^{n+1} \|_{L^2(\Omega)}^2 \\
& \leq C(M)\tau  + \frac{\tau}{2} \| \Delta^2 \phi^n \|_{L^2(\Omega)}^2 + \frac{\tau}{2} \| \Delta^2 \phi^{n+1} \|_{L^2(\Omega)}^2.
\end{align*}
Substituting into \eqref{CH:H2:est:1} then provides
\begin{align*}
& \frac{1}{2} \Big (\| \Delta \phi^{n+1} \|_{L^2(\Omega)}^2 - \| \Delta \phi^n \|_{L^2(\Omega)}^2 + \| \Delta (\phi^{n+1} - \phi^n) \|_{L^2(\Omega)}^2 \Big ) \\
& \qquad + \frac{\tau}{2} \Big ( \| \Delta^2 \phi^{n+1} \|_{L^2(\Omega)}^2 - \| \Delta^2 \phi^n \|_{L^2(\Omega)}^2 \Big ) + \tau s \| \nabla \Delta \phi^{n+1} \|_{L^2(\Omega)}^2 \leq C(M)\tau,
\end{align*}
so that upon taking the summation from $n = 0$ to $k-1$, we derive \eqref{CH:H2:est}.
\end{proof}

The analogous assertion for the Allen--Cahn equation is formulated as follows.

\begin{lem}
\label{lem:AC:H2:unif}
Let $\mathcal{G} = \mathbb{I}$, and suppose \eqref{F'':ass} hold, with $\phi_0 \in H^3(\Omega)$. Then for all $k = 1, \dots, N$, there exists a positive constant $M$ independent of $\tau$ such that 
\begin{align}\label{AC:H1:est}
\| \phi^k \|_{H^1(\Omega)}^2 + |u^k|^2 \leq M,
\end{align}
and
\begin{equation}\label{AC:H2:est}
\begin{aligned}
& \| \Delta \phi^k \|_{L^2(\Omega)}^2 + \tau \Big ( \| \nabla \Delta \phi^k \|_{L^2(\Omega)}^2 +  s \sum_{n=0}^{k-1} \| \Delta \phi^{n+1} \|_{L^2(\Omega)}^2 \Big ) \\
& \quad \leq C(M, T) + \| \Delta \phi_0 \|_{L^2(\Omega)}^2 + \tau \| \nabla \Delta \phi_0 \|_{L^2(\Omega)}^2.
\end{aligned}
\end{equation}
\end{lem}

\begin{proof}
The uniform $H^1$-estimate \eqref{AC:H1:est} is established in the same way as \eqref{CH:H1:est}. Focusing on the $H^2$-estimate, we first express the first and second equations of \eqref{sys:SquareCSAV:BDF1} as
\begin{align}\label{AC:SCAV:express}
\frac{1}{\tau} (\phi^{n+1} - \phi^n) = \Delta \phi^{n+1} - s \phi^{n+1} - u^n \hat{F}'(\phi^n) \quad \text{ in } \Omega.
\end{align}
Taking the spatial gradient of \eqref{AC:SCAV:express} and testing with $- \nabla \Delta \phi^{n+1}$ yields after some integration by parts
\begin{equation}\label{AC:H2:est:1}
\begin{aligned}
& \frac{1}{2} \Big (\| \Delta \phi^{n+1} \|_{L^2(\Omega)}^2 - \| \Delta \phi^n \|_{L^2(\Omega)}^2 + \| \Delta(\phi^{n+1} - \phi^n) \|_{L^2(\Omega)}^2 \Big ) \\
& \qquad + \tau \| \nabla \Delta \phi^{n+1} \|_{L^2(\Omega)}^2 + \tau s \| \Delta \phi^{n+1} \|_{L^2(\Omega)}^2 \\
& \quad = \tau u^n \int_\Omega \nabla \hat{F}'(\phi^n) \cdot \nabla \Delta \phi^{n+1} \, dx.
\end{aligned}
\end{equation}
For the right-hand side, by means of Young's inequality, the uniform estimate \eqref{CH:H1:est} for $|u^n|^2$, and \eqref{nablaF':est} from Proposition \ref{prop:ShenXuLem2.3}, we find that
\begin{align*}
\tau u^n \int_\Omega \nabla \hat{F}'(\phi^n) \cdot \nabla \Delta \phi^{n+1} \, dx & \leq \tau C(M) \| \nabla \hat{F}'(\phi^n) \|_{L^2(\Omega)}^2 + \frac{\tau}{2} \| \nabla \Delta \phi^{n+1} \|_{L^2(\Omega)}^2 \\
& \leq \tau C(M) \Big ( 1 + \| \nabla \Delta \phi^{n} \|_{L^2(\Omega)}^{2\sigma} \Big ) + \frac{\tau}{2} \| \nabla \Delta \phi^{n+1} \|_{L^2(\Omega)}^2 \\
& \leq C(M) \tau + \frac{\tau}{2} \| \nabla \Delta \phi^{n} \|_{L^2(\Omega)}^2 + \frac{\tau}{2} \| \nabla \Delta \phi^{n+1} \|_{L^2(\Omega)}^2.
\end{align*}
Substituting into \eqref{AC:H2:est:1} then provides
\begin{align*}
& \frac{1}{2} \Big (\| \Delta \phi^{n+1} \|_{L^2(\Omega)}^2 - \| \Delta \phi^n \|_{L^2(\Omega)}^2 + \| \Delta (\phi^{n+1} - \phi^n) \|_{L^2(\Omega)}^2 \Big ) \\
& \qquad + \frac{\tau}{2} \Big ( \| \nabla \Delta \phi^{n+1} \|_{L^2(\Omega)}^2 - \| \nabla \Delta \phi^n \|_{L^2(\Omega)}^2 \Big ) + \tau s \| \Delta \phi^{n+1} \|_{L^2(\Omega)}^2 \leq C(M)\tau,
\end{align*}
so that upon taking the summation from $n = 0$ to $k-1$, we derive \eqref{AC:H2:est}.
\end{proof}

\subsection{Error estimates for the Cahn--Hilliard equation}

We introduce the notation $\Phi^n := \Phi(t_n)$, $\Xi^n := - \Delta \Phi(t_n) + F'(\Phi(t_n))$ for the exact solutions at time instance $t_n$, and define the errors
\[
e_\phi^n := \phi^n- \Phi^n, \quad e_\mu^n := \mu^n - \Xi^n, \quad e_u^n := \begin{cases}
    |1 - |u^n|^2| & \text{ for S-CSAV}, \\
    |1-u^n| & \text{ for A-CSAV}.
\end{cases}
\]
For $\tau < 1$, by Proposition \ref{prop:ShenXuProp2.2} and Lemma \ref{lem:CH:H2:unif} we can find a positive constant $C$ independent of $\tau$ and $n = 1, \dots, N$ such that 
\[
\| \Phi^n \|_{H^2(\Omega)}^2 + \| \phi^n \|_{H^2(\Omega)}^2 \leq C.
\]
By the Sobolev embedding $H^2(\Omega) \subset L^\infty(\Omega)$, it holds that
\begin{equation}\label{F''F''':bdd}
\begin{aligned}
\| \hat{F}'(\Phi^n) \|_{L^\infty(\Omega)} + \| \hat{F}''(\Phi^n) \|_{L^\infty(\Omega)} + \| \hat{F}'''(\Phi^n) \|_{L^\infty(\Omega)} & \leq C, \\
\| \hat{F}'(\phi^n) \|_{L^\infty(\Omega)} + \| \hat{F}''(\phi^n) \|_{L^\infty(\Omega)} + \| \hat{F}'''(\phi^n) \|_{L^\infty(\Omega)} & \leq C
\end{aligned}
\end{equation}
for all $n = 1, \dots, N$. Recalling the functional $E_0$ from \eqref{defn:E0}, we see that 
\begin{align*}
    \frac{d^2}{dt^2} E_0(\Phi) = \int_\Omega \hat{F}''(\Phi) (\Phi_{t})^2 + \hat{F}'(\Phi) \Phi_{tt} \, dx,
\end{align*}
and so by H\"older's inequality and the duality pairing in $H^1(\Omega)$:
\begin{equation}\label{E0'':sqr}
\begin{aligned}
\left | \frac{d^2}{dt^2} E_0(\Phi) \right |^2 & \leq \Big (\| \hat{F}''(\Phi) \|_{L^\infty(\Omega)} \| \Phi_t \|_{L^2(\Omega)}^2 + \| \hat{F}'(\Phi) \|_{H^1(\Omega)} \| \Phi_{tt} \|_{H^1(\Omega)^*} \Big )^2 \\
& \leq \Big ( C\| \Phi_t \|_{L^2(\Omega)}^2 + C \big (1 + \| \nabla \Phi \|_{L^2(\Omega)} \big ) \| \Phi_{tt} \|_{H^1(\Omega)^*} \Big )^2 \\
& \leq C \Big (\| \Phi_t \|_{L^2(\Omega)}^2 + \| \Phi_{tt} \|_{H^1(\Omega)^*}^2 \Big ),
\end{aligned}
\end{equation}
where we used the regularity $\Phi \in L^\infty(0,T;W^{1,\infty}(\Omega))$ and $\Phi_t \in L^\infty(0,T;L^2(\Omega))$.

Subtracting \eqref{error:ana:sys} evaluated at $t^{n+1}$ from \eqref{sys:SquareCSAV:BDF1}, the errors $e_\phi^n$ and $e_\mu^n$ satisfy 
\begin{subequations}
\begin{alignat}{2}
\label{CH:err:1} e_\phi^{n+1} - e_\phi^n & = \tau \Delta e_\mu^{n+1} + T_1^n, \\
\label{CH:err:2} e_\mu^{n+1} & = - \Delta e_\phi^{n+1} + s e_\phi^{n+1} + \big (u^n \hat{F}'(\phi^n) - \hat{F}'(\Phi^{n+1}) \big )
\end{alignat}    
\end{subequations}
where by Taylor's theorem with integral remainder we identify 
\begin{align}\label{defn:T1n}
T_1^n := -\Phi^{n+1} + \Phi^n + \tau \Phi_t(t_{n+1}) = - \int_{t_n}^{t_{n+1}} \Phi_{tt}(s) (t_n - s) \, ds.
\end{align}
Testing \eqref{CH:err:1} with $e_\mu^{n+1}$ and \eqref{CH:err:2} with $e_\phi^{n+1} - e_\phi^n$, respectively provides after summing
\begin{align}\label{CH:err:main}
\notag & \frac{1}{2} \Big ( \| \nabla e_\phi^{n+1} \|_{L^2(\Omega)}^2 - \| \nabla e_\phi^n \|_{L^2(\Omega)}^2 + \| \nabla (e_\phi^{n+1} - e_\phi^n) \|_{L^2(\Omega)}^2 \Big ) \\
\notag & \qquad +  \frac{s}{2} \Big ( \| e_\phi^{n+1} \|_{L^2(\Omega)}^2 - \|  e_\phi^n \|_{L^2(\Omega)}^2 + \| e_\phi^{n+1} - e_\phi^n \|_{L^2(\Omega)}^2 \Big ) + \tau \| \nabla e_\mu^{n+1} \|_{L^2(\Omega)}^2 \\
\notag & \quad = \int_\Omega T_1^n e_\mu^{n+1} \, dx - \int_\Omega (u^n \hat{F}'(\phi^n) - \hat{F}'(\phi^{n+1})) (e_\phi^{n+1} - e_\phi^n) \, dx \\
\notag & \quad = \int_\Omega T_1^n e_\mu^{n+1} \, dx + \int_\Omega (1-u^n) \hat{F}'(\phi^n)(e_\phi^{n+1} - e_\phi^n) \, dx \\
\notag & \qquad - \int_\Omega (\hat{F}'(\phi^n) - \hat{F}'(\Phi^n))(e_\phi^{n+1} - e_\phi^n) \, dx + \int_\Omega (\hat{F}'(\Phi^{n+1}) - \hat{F}'(\Phi^n))(e_\phi^{n+1} - e_\phi^n) \, dx \\
& \quad =: I_1 + I_2 + I_3 + I_4.
\end{align}
For $I_1$, we recall the mass conservation property of the Cahn--Hilliard equation:
\[
\int_\Omega \Phi^{n+1} \,dx - \int_\Omega \Phi^n \, dx = \int_{t_n}^{t_{n+1}} \int_\Omega \Phi_t(s) \, dx \, ds = \int_{t_n}^{t_{n+1}} \int_{\Omega} \Delta \Xi(s) \, dx \, ds = 0
\]
under periodic or homogeneous Neumann conditions, and so the mean value of $T_1^n$ is zero:
\[
(T_1^n)_\Omega := \frac{1}{|\Omega|}\int_\Omega T_1^n \, dx = \frac{1}{|\Omega|} \Big (\int_\Omega -(\Phi^{n+1} - \Phi^n - \tau \Phi_t(t_{n+1})) \, dx \Big ) = 0.
\]
Then, making use of the duality pairing in $H^1(\Omega)$, the Poincar\'e inequality and Young's inequality, we have
\begin{equation}\label{err:I1}
\begin{aligned}
I_1 = \int_\Omega T_1^n e_\mu^{n+1} \, dx & = \int_\Omega (T_1^n - (T_1^n)_\Omega) e_\mu^{n+1} \, dx = \int_\Omega T_1^n (e_\mu^{n+1} - (e_\mu^{n+1})_\Omega) \, dx \\
& = - \int_{t_n}^{t_{n+1}} (t_n - s) \int_\Omega \Phi_{tt}(s)(e_\mu^{n+1} - (e_\mu^{n+1})_\Omega) \, dx \, ds \\
& \leq C \int_{t_n}^{t_{n+1}} (s-t_n) \|\Phi_{tt}(s) \|_{H^1(\Omega)^*} \|  e_\mu^{n+1} - (e_\mu^{n+1})_\Omega \|_{H^1(\Omega)} \, ds\\
& \leq \frac{\tau}{6} \| \nabla e_\mu^{n+1} \|_{L^2(\Omega)}^2 + \frac{C}{\tau} \Big ( \int_{t_n}^{t_{n+1}} (s-t_n) \| \Phi_{tt}(s) \|_{H^1(\Omega)^*} \, ds \Big )^2 \\
& \leq \frac{\tau}{6} \| \nabla e_\mu^{n+1} \|_{L^2(\Omega)}^2 + C \tau^2 \int_{t_n}^{t_{n+1}} \| \Phi_{tt}(s) \|_{H^1(\Omega)^*}^2 \, ds.
\end{aligned}
\end{equation}
From the fundamental theorem of calculus and the uniform bounds in \eqref{F''F''':bdd}, we see that
\begin{align*}
\| \hat{F}'(\phi^n) - \hat{F}'(\Phi^n) \|_{L^2(\Omega)} & \leq \| e_\phi^n \|_{L^2(\Omega)} \int_0^1 \| \hat{F}''(s\phi^n + (1-s) \Phi^n) \|_{L^\infty(\Omega)} \, ds \leq C \| e_\phi^n \|_{L^2(\Omega)}, \\
\|\hat{F}''(\phi^n) - \hat{F}''(\Phi^n)\|_{L^2(\Omega)} & \leq  \|e_\phi^n\|_{L^2(\Omega)} \int_{0}^{1} \|\hat{F}'''(s\phi^n + (1-s) \Phi^n)\|_{L^\infty(\Omega)} \, ds \leq C \| e_\phi^n \|_{L^2(\Omega)}.
\end{align*}
Moreover, by the relations $\nabla \hat{F}'(\phi^n) - \nabla \hat{F}'(\Phi^n) = \hat{F}''(\phi^n) \nabla e_\phi^n + (\hat{F}''(\phi^n) - \hat{F}''(\Phi^n)) \nabla \Phi^n$ and \eqref{defn:T1n}, whilst recalling that $(e_\phi^n)_\Omega = (\phi^n)_\Omega - (\Phi^n)_\Omega = 0$ and the Poincar\'e inequality,
\begin{align*}
& \int_\Omega T_1^n (\hat{F}'(\phi^n) - \hat{F}'(\Phi^n)) \, dx  = - \int_{t_n}^{t_{n+1}} (t_n - s) \int_\Omega \Phi_{tt}(s) (\hat{F}'(\phi^n) - \hat{F}'(\Phi^n)) \, dx  \, ds \\
& \quad \leq C \int_{t_n}^{t_{n+1}} (s - t_n) \| \Phi_{tt}(s) \|_{H^1(\Omega)^*} \| \hat{F}'(\phi^n) - \hat{F}'(\Phi^n)) \|_{H^1(\Omega)} \, ds \\
& \quad \leq C \int_{t_n}^{t_{n+1}} (s - t_n) \| \Phi_{tt}(s) \|_{H^1(\Omega)^*} ((1 + \| \nabla \Phi^n \|_{L^\infty(\Omega)}) \| e_\phi^n \|_{L^2(\Omega)} + \| \nabla e_\phi^n \|_{L^2(\Omega)}) \, ds \\
& \quad \leq C \int_{t_n}^{t_{n+1}} (s - t_n) \| \Phi_{tt}(s) \|_{H^1(\Omega)^*} \| \nabla e_\phi^n \|_{L^2(\Omega)} \, ds.
\end{align*}
Hence, for $I_3$ we make use of the error equation \eqref{CH:err:1} to find
\begin{align}\label{err:I3}
\notag 
I_3 & = \int_\Omega (\hat{F}'(\phi^n) - \hat{F}'(\Phi^n)) (\tau \Delta e_\mu^{n+1} + T_1^n) \, dx \\
\notag & = \int_\Omega -\tau  \nabla e_\mu^{n+1} \cdot (\hat{F}''(\phi^n) \nabla e_\phi^n + (\hat{F}''(\phi^n) - \hat{F}''(\Phi^n)) \nabla \Phi^n) + T_1^n (\hat{F}'(\phi^n) - \hat{F}'(\Phi^n)) \, dx \\
\notag & \leq C \tau \| \nabla e_\mu^{n+1} \|_{L^2(\Omega)} \| \nabla e_\phi^n \|_{L^2(\Omega)} + C \int_{t_n}^{t_{n+1}} (s - t_n) \| \Phi_{tt}(s) \|_{H^1(\Omega)^*} \| \nabla e_\phi^n \|_{L^2(\Omega)} \, ds \\
\notag & \leq \frac{\tau}{6} \| \nabla e_\mu^{n+1} \|_{L^2(\Omega)}^2 + C \tau \| \nabla e_\phi^n \|_{L^2(\Omega)}^2 + \frac{C}{\tau} \Big ( \int_{t_n}^{t_{n+1}} (s - t_n) \| \Phi_{tt}(s) \|_{H^1(\Omega)^*} \, ds \Big )^2 \\
& \leq \frac{\tau}{6} \| \nabla e_\mu^{n+1} \|_{L^2(\Omega)}^2 + C \tau \| \nabla e_\phi^n \|_{L^2(\Omega)}^2 + C \tau^2 \int_{t_n}^{t_{n+1}} \| \Phi_{tt}(s) \|_{H^1(\Omega)^*}^2 \, ds.
\end{align}
Invoking the fundamental theorem of calculus
\begin{align*}
\hat{F}''(\Phi^{n+1}) - \hat{F}''(\Phi^n) = \int_{t_n}^{t_{n+1}} (\hat{F}''(\Phi))_t(s) \, ds= \int_{t_n}^{t_{n+1}} \hat{F}'''(\Phi(s)) \Phi_t(s) \, ds,
\end{align*}
for $I_4$ we proceed in a similar way:
\begin{align}\label{err:I4}
\notag I_4 & = \int_\Omega (\hat{F}'(\Phi^{n+1}) - \hat{F}'(\Phi^n))( \tau \Delta e_\mu^{n+1} + T_1^n) \, dx \\
\notag& = \int_\Omega - \tau \nabla e_\mu^{n+1} \cdot (\hat{F}''(\Phi^{n+1}) (\Phi^{n+1} - \Phi^n) + (\hat{F}''(\Phi^{n+1}) - \hat{F}''(\Phi^n)) \nabla \Phi^n) \, dx \\
\notag& \quad + \int_\Omega T_1^n (\hat{F}'(\Phi^{n+1}) - \hat{F}'(\Phi^n)) \, dx \\
\notag& \leq C \tau \| \nabla e_\mu^{n+1} \|_{L^2(\Omega)} \int_{t_n}^{t_{n+1}} \| \Phi_t(s) \|_{L^2(\Omega)} \, ds \\
\notag& \quad + C \int_{t_n}^{t_{n+1}} (s-t_n) \| \Phi_{tt}(s) \|_{H^1(\Omega)^*} \, ds \int_{t_n}^{t_{n+1}} \| \Phi_{t}(r) \|_{H^1(\Omega)} \, dr \\
\notag& \leq \frac{\tau}{6} \| \nabla e_\mu^{n+1} \|_{L^2(\Omega)}^2 + C \tau^2 \int_{t_n}^{t_{n+1}} \| \Phi_{t}(s) \|_{L^2(\Omega)}^2 \, ds \\
\notag & \quad + \frac{C}{\tau} \Big (\int_{t_n}^{t_{n+1}} (s-t_n) \| \Phi_{tt}(s) \|_{H^1(\Omega)^*}^2 \, ds \Big )^2 + C \tau \Big ( \int_{t_n}^{t_{n+1}} \| \Phi_t(s) \|_{H^1(\Omega)} \, ds \Big )^2 \\
& \leq \frac{\tau}{6} \| \nabla e_\mu^{n+1} \|_{L^2(\Omega)}^2 + C \tau^2 \int_{t_n}^{t_{n+1}} \| \Phi_t(s) \|_{H^1(\Omega)}^2 + \| \Phi_{tt}(s) \|_{H^1(\Omega)^*}^2 \, ds.
\end{align} 
For $I_2$, recalling for S-CSAV the error $e_u^n = |1 - |u^n|^2|$, we find that 
\begin{align*}
I_2 & = \int_\Omega (1-u^n) \hat{F}'(\phi^n) (\tau \Delta e_\mu^{n+1} + T_1^n) \, dx \\
& = \int_\Omega - \tau (1-u^n) \nabla \hat{F}'(\phi^n) \cdot \nabla e_\mu^{n+1} \, dx + T_1^n (1-u^n) \hat{F}'(\phi^n) \, dx \\
& \leq C |1-u^n| \tau \| \nabla e_\mu^{n+1} \|_{L^2(\Omega)} \| \nabla \phi^n \|_{L^2(\Omega)} - (1-u^n) \int_\Omega \nabla \hat{F}'(\phi^n) \cdot \nabla ((-\Delta)^{-1} T_1^n),
\end{align*}
on account of the fact that $(T_1^n)_\Omega = 0$ and thus $g := (-\Delta)^{-1} T_1^n$ is well-defined and satisfies
\begin{align*}
\begin{cases}
- \Delta g = T_1^n \text{ in } \Omega, \\
\int_\Omega g \, dx = 0
\end{cases}
\end{align*}
with periodic or homogeneous Neumann boundary conditions. There exists a positive constant $C$ depending only on $\Omega$ such that 
\[
\| g \|_{H^1(\Omega)} \leq C \| T_1^n \|_{H^1(\Omega)^*},
\]
and so 
\begin{align*}
\int_\Omega \nabla \hat{F}'(\phi^n) \cdot \nabla ((-\Delta)^{-1} T_1^n) \, dx & \leq C \| \nabla \phi^n \|_{L^2(\Omega)} \| T_1^n \|_{H^1(\Omega)^*} \\
& \leq  C \| \nabla \phi^n \|_{L^2(\Omega)}  \int_{t_n}^{t_{n+1}} (s-t_n) \| \Phi_{tt}(s) \|_{H^1(\Omega)^*} \, ds.
\end{align*}
As $(u^n)_{n = 1,\dots, N}$ are positive, we see that $|1+u^n| \geq 1$ and
\[
|1-u^n||1+u^n| = |1-|u^n|^2|.
\]
\begin{remark}
For the A-CSAV scheme, we have $e_u^n = |1-u^n|$ and thus it is not necessary to use the above relation.
\end{remark}
Hence, invoking the uniform estimates \eqref{CH:H1:est} from Lemma \ref{lem:CH:H2:unif}, we find that
\begin{align}\label{err:I2}
\notag I_2 & \leq C \tau e_u^n \| \nabla e_\mu^{n+1} \|_{L^2(\Omega)} + C e_u^n \int_{t_{n}}^{t_{n+1}} (s-t_n) \| \Phi_{tt}(s) \|_{H^1(\Omega)^*} \, ds \\
& \leq \frac{\tau}{6} \| \nabla e_\mu^{n+1} \|_{L^2(\Omega)}^2 + C \tau |e_u^n|^2 + C \tau^2 \int_{t_n}^{t_{n+1}} \| \Phi_{tt}(s) \|_{H^1(\Omega)^*}^2 \, ds.
\end{align}
Upon substituting \eqref{err:I1}, \eqref{err:I3}, \eqref{err:I4} and \eqref{err:I2} into \eqref{CH:err:main}, we arrive at
\begin{align}\label{CH:err:main:2}
\notag & \frac{1}{2} \Big ( \| \nabla e_\phi^{n+1} \|_{L^2(\Omega)}^2 - \| \nabla e_\phi^n \|_{L^2(\Omega)}^2 + \| \nabla (e_\phi^{n+1} - e_\phi^n) \|_{L^2(\Omega)}^2 \Big ) \\
\notag & \qquad + \frac{s}{2} \Big ( \| e_\phi^{n+1} \|_{L^2(\Omega)}^2 - \|  e_\phi^n \|_{L^2(\Omega)}^2 + \| e_\phi^{n+1} - e_\phi^n \|_{L^2(\Omega)}^2 \Big ) + \frac{\tau}{3} \| \nabla e_\mu^{n+1} \|_{L^2(\Omega)}^2 \\
& \quad \leq C \tau^2 \int_{t_{n}}^{t_{n+1}} \| \Phi_{tt}(s) \|_{H^1(\Omega)^*}^2 + \| \Phi_t(s) \|_{H^1(\Omega)}^2 \, ds + C \tau \Big ( \| \nabla e_\phi^n \|_{L^2(\Omega)}^2 + |e_u^n|^2 \Big ).
\end{align}
To close this estimate we compute for the quantity $e_u^{n+1} - e_u^n$. For the S-CSAV scheme we have
\begin{align*}
e_u^{n+1} - e_u^n & = |1-|u^{n+1}|^2| - |1-|u^n|^2| \leq ||u^{n+1}|^2 - |u^n|^2| \\
& = \alpha \left | u^n \int_\Omega \hat{F}'(\phi^n)(\phi^{n+1} - \phi^n) \, dx - E_0(\phi^{n+1}) + E_0(\phi^n) \right |.
\end{align*}
For the A-CSAV scheme we have
\[
e_u^{n+1} - e_u^n = |1-u^{n+1}| - |1-u^n| = \alpha \Big ( u^n \int_\Omega \hat{F}'(\phi^n)(\phi^{n+1} - \phi^n) \, dx - E_0(\phi^{n+1}) + E_0(\phi^n) \Big )
\]
directly from \eqref{sys:AbsCSAV:BDF1}. Utilizing the relation
\begin{align*}
\tau \frac{dE_0}{dt}(\Phi^{n+1}) = \tau \int_\Omega \hat{F}'(\Phi^{n+1}) \Phi_t(t_{n+1}) \, dx,
\end{align*}
we see that 
\begin{align*}
&  e_u^{n+1} - e_u^n \leq  \alpha \left | u^n \int_\Omega \hat{F}'(\phi^n)(\phi^{n+1} - \phi^n) \, dx - E_0(\phi^{n+1}) + E_0(\phi^n) \right |.\\
& \leq  \alpha |E_0(\phi^{n+1}) - E_0(\Phi^{n+1}) - E_0(\phi^n) + E_0(\Phi^n)| + \alpha \left | E_0(\Phi^{n+1}) - E_0(\Phi^n) - \tau \frac{dE_0(\Phi^{n+1})}{dt} \right | \\
& \quad + \alpha \left | \int_\Omega u^n \hat{F}'(\phi^n) (e_\phi^{n+1} - e_\phi^n) \, dx \right | + \alpha \left | \int_\Omega (u^n-1) \hat{F}'(\phi^n) (\Phi^{n+1} - \Phi^n) \, dx \right | \\
& \quad + \alpha \left | \int_\Omega (\hat{F}'(\phi^n) - \hat{F}'(\Phi^n))(\Phi^{n+1} - \Phi^n) \, dx \right | + \alpha \left | \int_\Omega \hat{F}'(\Phi^n) (\Phi^{n+1} - \Phi^n - \tau \Phi_{t}(t_{n+1})) \, dx \right | \\
& \quad + \alpha \left | \int_\Omega (\hat{F}'(\Phi^n) - \hat{F}'(\Phi^{n+1})) \tau \Phi_t(t_{n+1})) \, dx \right | \\
& =: \alpha \big (J_1 + J_2 + J_3 + J_4 + J_5 + J_6 + J_7\big ).
\end{align*}
We multiple the above inequality with $e_u^{n+1}$ and estimate the resulting right-hand side. Firstly, from the relation
\begin{align*}
E_0(a) - E_0(b)  = \int_\Omega \int_0^1 \hat{F}'(r a + (1-r)b) (a-b) \, dr \, dx,
\end{align*}
it holds that for $U_r^k := r\phi^k + (1-r) \Phi^k$,
\begin{align*}
& E_0(\phi^{n+1}) - E_0(\Phi^{n+1}) - E_0(\phi^n) + E_0(\Phi^n) \\
& \quad = \int_\Omega (e_\phi^{n+1} - e_\phi^n) \Big (\int_0^1 \hat{F}'(U_r^{n+1}) \, dr \Big ) \, dx + \int_\Omega e_\phi^n \Big (\int_0^1 \hat{F}'(U_r^{n+1}) - \hat{F}'(U_r^n) \, dr \Big ) dx \\
& \quad = \int_\Omega (e_\phi^{n+1} - e_\phi^n) \Big ( \int_0^1 \hat{F}'(U_r^{n+1}) \, dr \Big ) dx \\
& \qquad + \int_\Omega e_\phi^n \int_0^1 \Big (r (e_\phi^{n+1} - e_\phi^n) + (\Phi^{n+1} - \Phi^n) \Big )\int_0^1 \hat{F}''(qU_r^{n+1} + (1-q) U_r^n) \, dq \, dr \, dx \\
& \quad = \int_\Omega e_\phi^n \int_{t_n}^{t_{n+1}} \Phi_t(t) \, dt \int_0^1 \int_0^1 \hat{F}''(qU_r^{n+1} + (1-q) U_r^n) \, dq \, dr \, dx \\
& \qquad + \int_\Omega (e_\phi^{n+1} - e_\phi^n) \Big ( \int_0^1 \hat{F}'(U_r^{n+1})  + r e_\phi^n \int_0^1 \hat{F}''(q U_r^{n+1} + (1-q) U_r^n) \, dq \, dr \Big ) \, dx,
\end{align*}
where we have used the relation $U_r^{n+1} - U_r^n = r (e_\phi^{n+1} - e_\phi^n) + \Phi^{n+1} - \Phi^n$.
Invoking the error equation \eqref{CH:err:1} we have the relation
\begin{align*}
& E_0(\phi^{n+1}) - E_0(\Phi^{n+1}) - E_0(\phi^n) + E_0(\Phi^n) \\
& \quad =  \int_\Omega e_\phi^n \int_{t_n}^{t_{n+1}} \Phi_t(t) \, dt \int_0^1 \int_0^1 \hat{F}''(qU_r^{n+1} + (1-q) U_r^n) \, dq \, dr \, dx \\
& \qquad + \int_\Omega - \tau \nabla e_\mu^{n+1} \cdot \nabla \Big ( \int_0^1 \hat{F}'(U_r^{n+1})  + r e_\phi^n \int_0^1 \hat{F}''(q U_r^{n+1} + (1-q) U_r^n) \, dq \, dr \Big ) \, dx \\
& \qquad  + \int_\Omega \nabla ((-\Delta)^{-1} T_1^n) \cdot \nabla \Big ( \int_0^1 \hat{F}'(U_r^{n+1})  + r e_\phi^n \int_0^1 \hat{F}''(q U_r^{n+1} + (1-q) U_r^n) \, dq \, dr \Big ) \, dx.
\end{align*}
Using the uniform bounds \eqref{CH:H1:est}, \eqref{CH:H2:est} and \eqref{F''F''':bdd}, as well as the regularity $\Phi_t \in L^\infty(0,T;L^2(\Omega))$ we obtain
\begin{align*}
J_1 & \leq C  \|e_\phi^n \|_{L^2(\Omega)} \int_{t_n}^{t_{n+1}} \| \Phi_t (t) \|_{L^2(\Omega)} \, dt \\
& \quad + C \Big (\tau \| \nabla e_\mu^{n+1} \|_{L^2(\Omega)} + \| T_1^n \|_{H^1(\Omega)^*} \Big ) \\
& \qquad \times (1 + \| \phi^n - \Phi^n \|_{L^\infty(\Omega)})\Big ( \| \nabla (\phi^{n+1} - \Phi^{n+1}) \|_{L^2(\Omega)} + \| \nabla (\phi^n - \Phi^n) \|_{L^2(\Omega)} \Big ) \\
& \leq C \tau \| e_\phi^n\|_{L^2(\Omega)} + C \Big (\tau \| \nabla e_\mu^{n+1} \|_{L^2(\Omega)} + \int_{t_n}^{t_{n+1}} (s-t_n) \| \Phi_{tt}(s) \|_{H^1(\Omega)^*} \, ds \Big ),
\end{align*}
and so 
\begin{align*}
J_1 e_u^{n+1} & \leq \frac{\tau}{12} \| \nabla e_\mu^{n+1} \|_{L^2(\Omega)}^2 + C \tau \Big ( |e_u^{n+1}|^2 + \| e_\phi^{n} \|_{L^2(\Omega)}^2\Big ) + C \tau^2 \int_{t_n}^{t_{n+1}} \| \Phi_{tt}(s) \|_{H^1(\Omega)^*}^2 \, ds.
\end{align*}
Next, recalling \eqref{E0'':sqr} we see that 
\begin{align*}
J_2 e_u^{n+1} & \leq |e_u^{n+1}| \left | \int_{t_n}^{t_{n+1}} (s - t_n) \frac{d^2 E_0}{dt^2}(\Phi^{n+1}) \, ds \right | \\
& \leq C \tau |e_u^{n+1}|^2 + \frac{C}{\tau} \Big ( \int_{t_n}^{t_{n+1}} (s-t_n) \frac{d^2 E_0}{dt^2}(\Phi^{n+1}) \, ds \Big )^2 \\
& \leq C \tau |e_u^{n+1}|^2 + C \tau^2 \int_{t_n}^{t_{n+1}} \| \Phi_t(s) \|_{H^1(\Omega)}^2 + \| \Phi_{tt}(s) \|_{H^1(\Omega)^*}^2 \, ds.
\end{align*}
Making use of the error equation \eqref{CH:err:1}, we find that 
\begin{align*}
J_3e_u^{n+1} & \leq |e_u^{n+1}||u^n| \left | \int_\Omega - \tau \hat{F}''(\phi^n) \nabla \phi^n \cdot \nabla e_\mu^{n+1} + T_1^n \hat{F}'(\phi^n) \, dx \right | \\
& \leq C  |e_u^{n+1}| \Big ( \tau \| \nabla e_\mu^{n+1} \|_{L^2(\Omega)} + \int_{t_n}^{t_{n+1}} (s - t_n) \| \Phi_{tt}(s) \|_{H^1(\Omega)^*} \,ds \Big ) \\
& \leq \frac{\tau}{12} \| \nabla e_\mu^{n+1} \|_{L^2(\Omega)}^2 + C \tau |e_u^{n+1}|^2 + C \tau^2 \int_{t_n}^{t_{n+1}} \| \Phi_{tt}(s) \|_{H^1(\Omega)^*}^2 \, ds.
\end{align*}
Meanwhile, by the uniform estimates \eqref{CH:H1:est}, the regularity $\Phi_t \in L^\infty(0,T;L^2(\Omega))$ and the fact that $|1-u^n| \leq e_u^{n}$ for the S-CSAV scheme,
\begin{align*}
J_4 e_u^{n+1} & \leq C|1-u^n||e_u^{n+1}| \left | \int_\Omega \hat{F}'(\phi^n) \int_{t_n}^{t_{n+1}} \Phi_t(s) \, ds \, dx \right | \\
& \leq C \tau |e_u^n| |e_u^{n+1}| \leq C \tau \big (|e_u^{n+1}|^2 + |e_u^n|^2 \big ).
\end{align*}
Similarly, by the regularity $\Phi_t \in L^\infty(0,T;L^2(\Omega))$ and the uniform bounds \eqref{F''F''':bdd},
\begin{align*}
J_5 e_u^{n+1} & \leq |e_u^{n+1}| \left | \int_\Omega e_\phi^n \int_0^1 \hat{F}''(s\phi^n + (1-s) \Phi^n) \, ds \int_{t_n}^{t_{n+1}} \Phi_t(r) \, dr \, dx \right | \\
& \leq C \tau |e_u^{n+1}| \| e_\phi^n \|_{L^2(\Omega)} \leq C \tau \big (|e_u^{n+1}|^2 + \| e_\phi^{n} \|_{L^2(\Omega)}^2 \big ), \\
J_7  e_u^{n+1} & \leq \tau |e_u^{n+1}| \left | \int_\Omega \int_{t_n}^{t_{n+1}} \hat{F}''(\Phi(s)) \Phi_t(s) \, ds \Phi_t(t_{n+1}) \, dx \right |  \\
& \leq C\tau |e_u^{n+1}| \int_{t_n}^{t_{n+1}} \| \Phi_t(s) \|_{L^2(\Omega)} \, ds \leq C \tau |e_u^{n+1}|^2 + C \tau^2 \int_{t_n}^{t_{n+1}} \| \Phi_t(s) \|_{L^2(\Omega)}^2 \, ds.
\end{align*}
Lastly, with the relation \eqref{defn:T1n}, we infer that 
\begin{align*}
    J_6 e_u^{n+1} & \leq |e_u^{n+1}| \left | \int_\Omega \int_{t_n}^{t_{n+1}} (s - t_n) \hat{F}'(\Phi^n) \Phi_{tt}(s) \, ds \, dx \right | \\
    & \leq C|e_u^{n+1}| \int_{t_n}^{t_{n+1}} (s - t_n) \| \hat{F}'(\Phi^n) \|_{H^1(\Omega)} \| \Phi_{tt}(s) \|_{H^1(\Omega)^*} \, ds \\
    & \leq C \tau |e_u^{n+1}|^2 + C \tau^2 \int_{t_n}^{t_{n+1}} \| \Phi_{tt}(s) \|_{H^1(\Omega)^*}^2 \, ds.
\end{align*}
Thus, collecting the above estimates we arrive at
\begin{equation}\label{CH:err:main:3}
\begin{aligned}
& \frac{1}{2\alpha} \Big ( |e_u^{n+1}|^2 - |e_u^n|^2 + |e_u^{n+1} - e_u^n|^2 \Big ) = e_u^{n+1} \sum_{i=1}^7 J_i \\
& \quad \leq C \tau \big (|e_u^{n+1}|^2 + |e_u^n|^2 + \| e_\phi^n \|_{L^2(\Omega)}^2 \big ) + \frac{\tau}{6} \| \nabla e_\mu^{n+1} \|_{L^2(\Omega)}^2 \\
& \qquad + C \tau^2 \int_{t_n}^{t_{n+1}} \| \Phi_{tt}(s) \|_{H^1(\Omega)^*}^2 + \| \Phi_t(s) \|_{H^1(\Omega)}^2 \, ds.
\end{aligned}
\end{equation}
Combining \eqref{CH:err:main:2} and \eqref{CH:err:main:3} and then summing from $n = 0$ to $n = k$ where $k = 1, \dots, N-1$, dropping some non-negative terms, we deduce that 
\begin{align}\label{CH:err:main:4}
\notag & \Big ( \| \nabla e_\phi^{k} \|_{L^2(\Omega)}^2 + s\| e_\phi^k \|_{L^2(\Omega)}^2 + \big (\frac{1}{\alpha} - C \tau \big ) |e_u^{n+1}|^2 \Big ) + \sum_{n=0}^{k} \tau \| \nabla e_\mu^{n+1} \|_{L^2(\Omega)}^2 \\
\notag & \quad \leq  C \tau \sum_{n=0}^{k} \Big (\| e_\phi^n \|_{H^1(\Omega)}^2 + |e_u^n|^2 \Big ) + C \tau^2 \int_0^T \| \Phi_{tt}(s) \|_{H^1(\Omega)^*}^2 + \| \Phi_t(s) \|_{H^1(\Omega)}^2 \, ds \\
& \qquad + C \Big ( \| \nabla e_\phi^0 \|_{L^2(\Omega)}^2 + s \| e_\phi^0 \|_{L^2(\Omega)}^2 + \frac{1}{\alpha} |e_u^0|^2 \Big ).
\end{align}
Since $\phi^0 = \Phi^0$ and $u^0 = 1$, it holds that $e_\phi^0 = 0$ and $e_u^0 = 0$. Moreover, we can find a $\tau_0 \in (0,1)$ such that $\frac{1}{\alpha} - C \tau \geq \frac{1}{2 \alpha}$ for all $\tau \in (0,\tau_0)$. Then, by the discrete Gr\"onwall inequality applied to \eqref{CH:err:main:4}, we infer 
\begin{align*}
& \Big ( \| \nabla e_\phi^{k} \|_{L^2(\Omega)}^2 + s\| e_\phi^k \|_{L^2(\Omega)}^2 + \frac{1}{\alpha} |e_u^{n+1}|^2 \Big ) + \sum_{n=0}^{k} \tau \| \nabla e_\mu^{n+1} \|_{L^2(\Omega)}^2  \\
& \quad \leq C \tau^2 \int_0^T \| \Phi_{tt}(s) \|_{H^1(\Omega)^*}^2 + \| \Phi_t(s) \|_{H^1(\Omega)}^2 \, ds
\end{align*}
for all $k = 1, \dots, N$, which is the desired error estimate for the Cahn--Hilliard equation.

\subsection{Error estimates for the Allen--Cahn equation}
For the Allen--Cahn equation, the errors $e_\phi^n$, $e_\mu^n$ and $e_u^n$ satisfy
\begin{subequations}
\begin{alignat}{2}
\label{AC:err:1} e_\phi^{n+1} - e_\phi^n & = \tau e_\mu^{n+1} + T_1^n, \\
\label{AC:err:2} e_\mu^{n+1} & = - \Delta e_\phi^{n+1} + s e_\phi^{n+1} + \big (u^n \hat{F}'(\phi^n) - \hat{F}'(\Phi^{n+1}) \big ), \\
\label{AC:err:3} e_u^{n+1} - e_u^n & \leq \alpha (J_1 + \cdots + J_7),
\end{alignat}    
\end{subequations}
where $J_1, \dots, J_7$ are the same as in the previous section for the Cahn--Hilliard equation. Testing \eqref{AC:err:1} with $e_\mu^{n+1}$ and \eqref{AC:err:2} with $e_\phi^{n+1} - e_\phi^n$, respectively provides after summing 
\begin{align}\label{AC:err:main}
\notag & \frac{1}{2} \Big ( \| \nabla e_\phi^{n+1} \|_{L^2(\Omega)}^2 - \| \nabla e_\phi^n \|_{L^2(\Omega)}^2 + \| \nabla (e_\phi^{n+1} - e_\phi^n) \|_{L^2(\Omega)}^2 \Big ) \\
\notag & \qquad +  \frac{s}{2} \Big ( \| e_\phi^{n+1} \|_{L^2(\Omega)}^2 - \|  e_\phi^n \|_{L^2(\Omega)}^2 + \| e_\phi^{n+1} - e_\phi^n \|_{L^2(\Omega)}^2 \Big ) + \tau \|  e_\mu^{n+1} \|_{L^2(\Omega)}^2 \\
\notag & \quad = \int_\Omega T_1^n e_\mu^{n+1} \, dx - \int_\Omega (u^n \hat{F}'(\phi^n) - \hat{F}'(\phi^{n+1})) (e_\phi^{n+1} - e_\phi^n) \, dx \\
\notag & \quad = \int_\Omega T_1^n e_\mu^{n+1} \, dx + \int_\Omega (1-u^n) \hat{F}'(\phi^n)(e_\phi^{n+1} - e_\phi^n) \, dx \\
\notag & \qquad - \int_\Omega (\hat{F}'(\phi^n) - \hat{F}'(\Phi^n))(e_\phi^{n+1} - e_\phi^n) \, dx + \int_\Omega (\hat{F}'(\Phi^{n+1}) - \hat{F}'(\Phi^n))(e_\phi^{n+1} - e_\phi^n) \, dx \\
& \quad =: I_1 + I_2 + I_3 + I_4,
\end{align}
where the main difference with \eqref{CH:err:main} is the appearance of the $L^2$-norm of $e_\mu^{n+1}$. Then, a short calculation mimicking the derivation of \eqref{err:I1}, \eqref{err:I3}, \eqref{err:I4} and \eqref{err:I2} leads to in the Allen--Cahn setting: 
\begin{align*}
I_1 & \leq \| T_1^n \|_{L^2(\Omega)} \| e_\mu^{n+1} \|_{L^2(\Omega)} \leq \frac{\tau}{6} \| e_\mu^{n+1} \|_{L^2(\Omega)}^2 + C \tau^2 \int_{t_n}^{t_{n+1}} \| \Phi_{tt}(s) \|_{L^2(\Omega)}^2 \, ds, \\
I_3 & = \int_\Omega \hat{F}'(\phi^n) - \hat{F}'(\Phi^n))(\tau e_\mu^{n+1} + T_1^n) \, dx \\
& \leq \frac{\tau}{6} \|e_\mu^{n+1} \|_{L^2(\Omega)}^2 + C \tau \| e_\phi^n \|_{L^2(\Omega)}^2 + C \tau^2 \int_{t_n}^{t_{n+1}} \| \Phi_{tt}(s) \|_{L^2(\Omega)}^2 \, ds, \\
I_4 & = \int_\Omega \hat{F}'(\Phi^{n+1}) - \hat{F}'(\Phi^n))(\tau e_\mu^{n+1} + T_1^n) \, dx   \\
& \leq \frac{\tau}{6} \| e_\mu^{n+1} \|_{L^2(\Omega)}^2 + C \tau^2 \int_{t_n}^{t_{n+1}} \| \Phi_{tt}(s) \|_{L^2(\Omega)}^2 + \| \Phi_t(s) \|_{L^2(\Omega)}^2 \, ds, \\
I_2 & = \int_\Omega (1-u^n) \hat{F}'(\phi^n) (\tau e_\mu^{n+1} + T_1^n) \, dx \\
& \leq \frac{\tau}{6} \| e_\mu^{n+1} \|_{L^2(\Omega)}^2 + C \tau |e_u^{n}|^2 + C \tau^2 \int_{t_n}^{t_{n+1}} \| \Phi_{tt}(s) \|_{L^2(\Omega)}^2 \,ds.
\end{align*}
In contrast to \eqref{E0'':sqr}, in the Allen--Cahn setting we have
\begin{align*}
\left | \frac{d^2}{dt^2} E_0(\Phi) \right |^2 \leq C \Big (\| \Phi_t \|_{L^2(\Omega)}^2 + \| \Phi_{tt} \|_{L^2(\Omega)}^2 \Big ).
\end{align*}
Then, following the previous section we infer that
\begin{align*}
e_u^{n+1} \sum_{i=1}^7 J_i & \leq \frac{\tau}{6} \| e_\mu^{n+1} \|_{L^2(\Omega)}^2 + C \tau \Big ( |e_u^{n+1}|^2 + |e_u^n|^2 + \| e_\phi^{n} \|_{L^2(\Omega)}^2 \Big ) \\
& \quad + C \tau^2 \int_{t_n}^{t_{n+1}} \| \Phi_{tt}(s) \|_{L^2(\Omega)}^2 + \| \Phi_t(s) \|_{L^2(\Omega)}^2 \, ds.
\end{align*}
Hence, upon testing \eqref{AC:err:3} with $\frac{1}{\alpha}e_u^{n+1}$ and adding to \eqref{AC:err:main}, then using the above for the resulting right-hand sides, we derive after summing from $n = 0$ to $n = k$ for $k = 1, \dots, N-1$,
\begin{align}\label{AC:err:main:2}
\notag & \Big ( \| \nabla e_\phi^{k} \|_{L^2(\Omega)}^2 + s\| e_\phi^k \|_{L^2(\Omega)}^2 + \big (\frac{1}{\alpha} - C \tau \big ) |e_u^{n+1}|^2 \Big ) + \sum_{n=0}^{k} \tau \| e_\mu^{n+1} \|_{L^2(\Omega)}^2 \\ & \quad \leq  C \tau \sum_{n=0}^{k} \Big (\| e_\phi^n \|_{H^1(\Omega)}^2 + |e_u^n|^2 \Big ) + C \tau^2 \int_0^T \| \Phi_{tt}(s) \|_{L^2(\Omega)}^2 + \| \Phi_t(s) \|_{L^2(\Omega)}^2 \, ds.
\end{align}
Fix $\tau_0 > 0$ such that $\frac{1}{\alpha} - C \tau \geq \frac{1}{2 \alpha}$ for all $\tau \in (0,\tau_0)$, then by the discrete Gr\"onwall inequality applied to \eqref{AC:err:main:2} we infer the desired error estimate for the Allen--Cahn equation.

\section{Numerical experiments}\label{sec:num}
In this section, we present a series of  numerical experiments to support our theoretical findings and demonstrate the proposed variants of the CSAV scheme can reproduce well-known behaviors of solutions to the Allen--Cahn equation and the Cahn--Hilliard equation. For the spatial discretization we use a Fourier-spectral method \cite{FS Kim, DCT Kim}. Unless stated otherwise, we solve the equations in the domain $\Omega = (0,1)^2$ with the interfacial parameter $\eps = 0.05$. The spatial discretization consists of $N_x = 250$ points in the $x$-direction and $N_y = 250$ points in the $y$-direction, with $\Delta x = \Delta y = \frac{1}{250}$ as the spatial mesh size. The time interval $[0,T]$ over which the equations are simulated is chosen as $[0,1]$. The values of $\alpha$ and the stabilizing constant $s$ are reported separately. We use the shorthand $e-$0$k$ to denote $10^{-k}$. The boundary conditions are taken to be periodic boundary conditions.

\subsection{Convergence in time}
Let $\Phi$ denote the exact solution to the Allen--Cahn or the Cahn--Hilliard equation, and for a time step $\tau$, mesh sizes $\Delta x$ and $\Delta y$, we denote by $\phi_{\tau, \Delta x, \Delta y}$ the corresponding numerical solution. The discrete $L^2$ norm at the terminal time $T$ is defined as
\begin{align*}
    L_2(\tau,\Delta x,\Delta y) = \Big (\sum_{i=0}^{N_x}\sum_{j=0}^{N_y}\Delta x \Delta y |\phi_{\tau,\Delta x,\Delta y}(x_i,y_j,T)-\Phi(x_i,y_j,T)|^2\Big )^{1/2}.
\end{align*}
To obtain the experimental order of convergence we compute the quantity
\begin{align*}
     \text{E.O.C.} = \frac{\log\big(\frac{L_2(2\tau,\Delta x,\Delta y)}{L_2(\tau,\Delta x,\Delta y)}\big)}{\log{2}}.
\end{align*}
In general, as the exact solution is unknown, we choose $\Phi$ as $\phi_{6.25e-04,
\Delta x,\Delta y}$ for the Allen--Cahn equation, and $\phi_{7.8125e-05,
\Delta x,\Delta y}$ for the Cahn--Hilliard equation. 

In Table~\ref{tab:Error_time AC S-CSAV and Abs-CSAV BDF1} we display the errors and experimental order of convergence for the Allen--Cahn equation, where in \eqref{sys:SquareCSAV:BDF1} and \eqref{sys:AbsCSAV:BDF1} we set the stabilization constant $s = 0$, $\alpha = 1e-$05, with initial condition $\phi_0(x,y) = 0.01\cos(4\pi xy)$. We observe the numerical convergence of errors in both schemes with the expected order of convergence.

\begin{table}[h!]
    \centering
    \begin{tabular}{|| c c c c c c ||}
    \hline
    $\tau$ & 0.02 & 0.01 & 0.005 & 0.0025 & 0.00125 \\
    \hline
    S-CSAV $\|e_\phi^N\|_{L^2(\Omega)}$ & 1.3161e-01 & 7.5762e-02 & 3.8997e-02 & 1.7624e-02 & 6.0405e-03 \\
    \hline
    E.O.C. & - & 0.7968 & 0.9581 & 1.1458 & 1.5448 \\
    \hline
    S-CSAV $|e_u^N|$ & 1.3184e-06 & 7.9657e-07 & 4.3902e-07 & 2.3104e-07 & 1.1866e-07 \\
    \hline
    E.O.C. & - & 0.7270 & 0.8595 & 0.9261 & 0.9613 \\
    \hline
    A-CSAV $\|e_\phi^N\|_{L^2(\Omega)}$ & 1.3161e-01 & 7.5762e-02 & 3.8997e-02 & 1.7624e-02 & 6.0405e-03 \\
    \hline
    E.O.C. & - & 0.7968 & 0.9581 & 1.1458 & 1.5448 \\
    \hline
    A-CSAV $|e_u^N|$ & 1.3184e-06 & 7.9656e-07 & 4.3901e-07 & 2.3104e-07 & 1.1866e-07 \\
    \hline
    E.O.C. & - & 0.7270 & 0.8595 & 0.9261 & 0.9613 \\
    \hline
    \end{tabular}
    \caption{Errors and experimental orders of converges for the Allen--Cahn equation with the BDF1 schemes \eqref{sys:SquareCSAV:BDF1} and \eqref{sys:AbsCSAV:BDF1}.}
    \label{tab:Error_time AC S-CSAV and Abs-CSAV BDF1}
\end{table}

In Table~\ref{tab:Error_time CH S-CSAV and Abs-CSAV BDF1} we display the errors and experimental order of convergence for the Cahn--Hilliard equation, where we set the stabilization constant $s = \frac{2}{\eps} = 40$, $\alpha = 1e-$12, with  initial condition $\phi_0(x,y) = 0.2\cos(2\pi xy)$. The numerical convergences of the errors in both schemes are observed.

\begin{table}[h!]
    \centering
    \begin{tabular}{|| c c c c c ||}
    \hline
    $\tau$ & 1.25e-03 & 6.25e-04 & 3.125e-04 & 1.5625e-04 \\
    \hline
    S-CSAV $\|e_\phi^N\|_{L^2(\Omega)}$ & 3.9346e-03 & 2.7919e-03 & 1.5222e-03 & 4.5930e-04 \\
    \hline
    E.O.C. & - & 0.4950 & 0.8751 & 1.7286 \\
    \hline
    S-CSAV $|e_u^N|$ & 9.5524e-13 & 7.7449e-13 & 5.7820e-13 & 3.9346e-13 \\
    \hline
    E.O.C. & - & 0.3026 & 0.4217 & 0.5554 \\
    \hline
    A-CSAV $\|e_\phi^N\|_{L^2(\Omega)}$ & 3.9346e-03 & 2.7919e-03 & 1.5222e-03 & 4.5930e-04 \\
    \hline
    E.O.C. & - & 0.4950 & 0.8751 & 1.7286 \\
    \hline
    A-CSAV $|e_u^N|$ & 9.6589e-13 & 7.8804e-13 & 5.9308e-13 & 4.1389e-13 \\
    \hline
    E.O.C. & - & 0.2936 & 0.4100 & 0.5190 \\
    \hline
    \end{tabular}
    \caption{Errors and experimental orders of converges for the Cahn--Hilliard equation with the BDF1 schemes \eqref{sys:SquareCSAV:BDF1} and \eqref{sys:AbsCSAV:BDF1}.}
    \label{tab:Error_time CH S-CSAV and Abs-CSAV BDF1}
\end{table}

\subsection{Influence of the parameter $\alpha$}
We now consider the influence of the parameter $\alpha$, specifically on the maximum of the error $|e_u^k|$ for $k =1, \dots, N$, which measures the deviation of $|u^n|^2$ from $1$ (in the S-CSAV scheme) or the deivation of $u^n$ from $1$ (in the A-CSAV scheme). Besides fixing the time step $\tau = 0.00125$ and varying the values of $\alpha$ as reported below, the other parameters, computational domain, spatial mesh size and initial conditions are taken to the be the same as the previous experiments.

\begin{figure}[h!]
    \centering
    \begin{subfigure}[b]{0.5\textwidth}
        \centering
    \includegraphics[width=\linewidth]{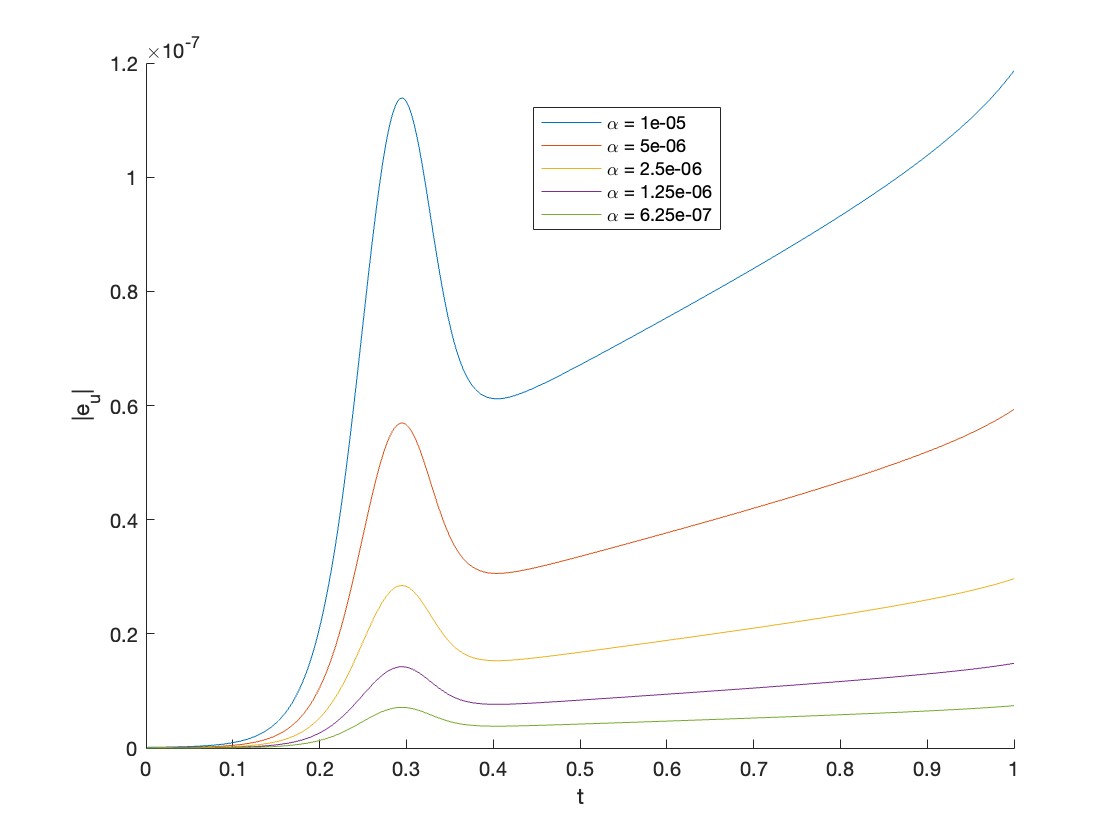}
        \caption{S-CSAV (Allen--Cahn)}
    \end{subfigure}%
    \hfill
    \begin{subfigure}[b]{0.5\textwidth}
        \centering
    \includegraphics[width=\linewidth]{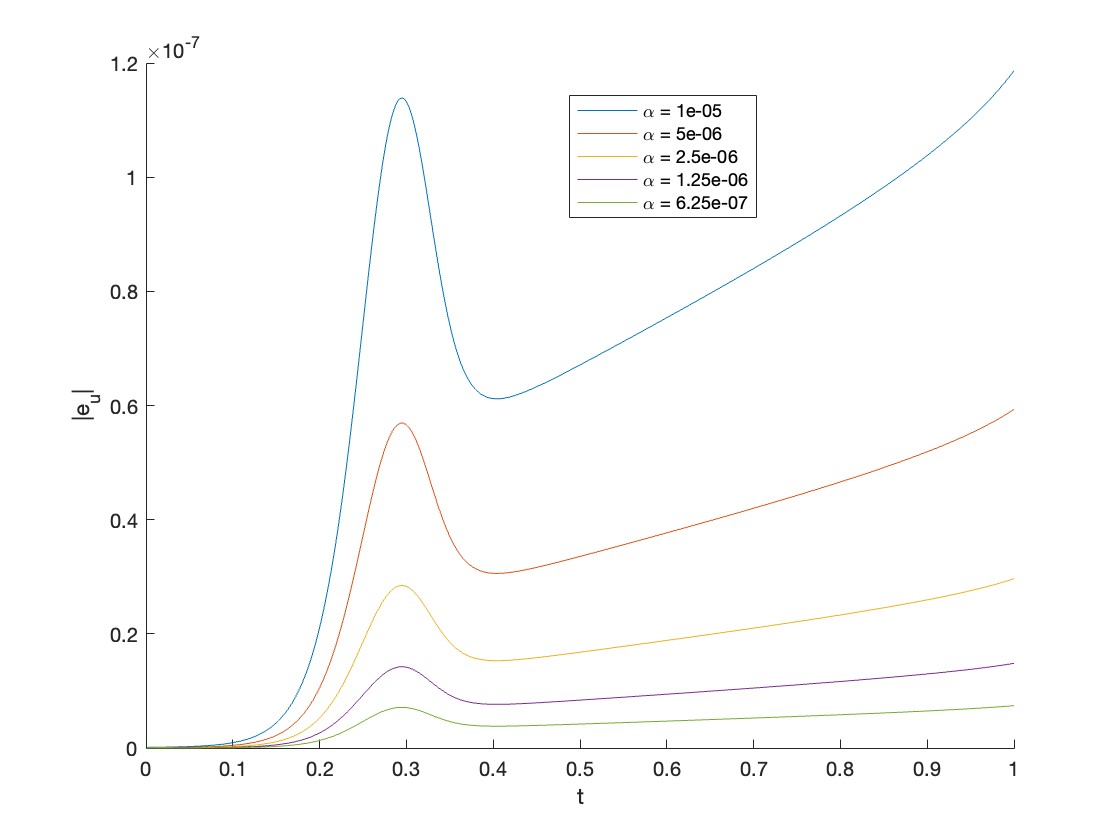}
        \caption{A-CSAV (Allen--Cahn)}
    \end{subfigure}
        \begin{subfigure}[b]{0.5\textwidth}
        \centering
   \includegraphics[width=\linewidth]{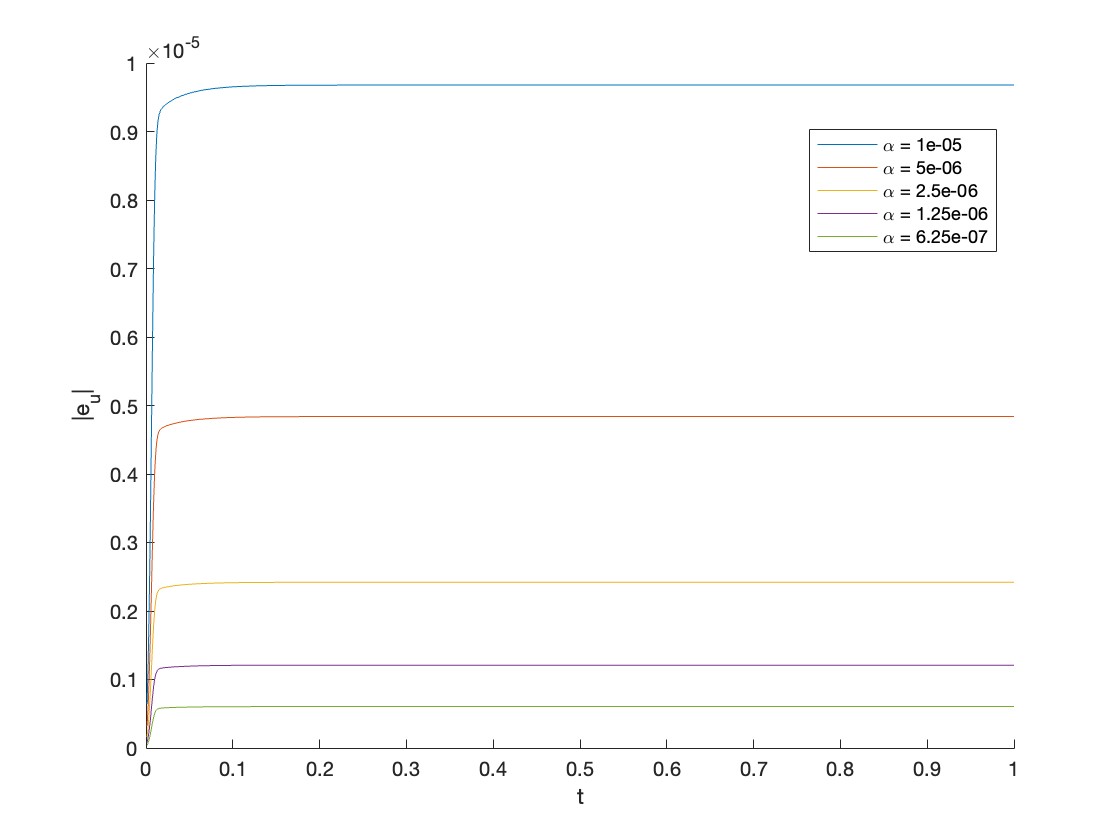}
        \caption{S-CSAV (Cahn--Hilliard)}
    \end{subfigure}%
    \hfill
    \begin{subfigure}[b]{0.5\textwidth}
        \centering
\includegraphics[width=\linewidth]{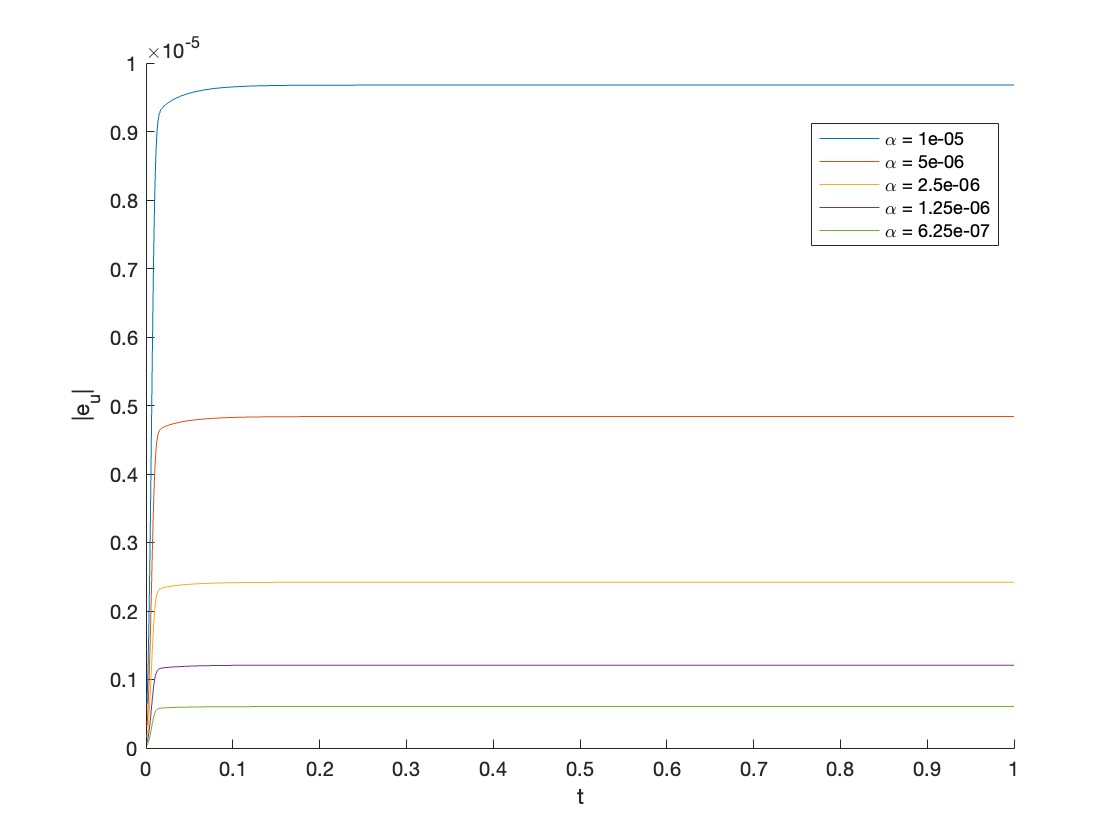}
        \caption{A-CSAV (Cahn--Hilliard)}
    \end{subfigure}
    \caption{Plots of the error $|e_u|$ over time for the S-CSAV and A-CSAV BDF1 schemes for various values of $\alpha$.}
    \label{S-CSAV and Abs-CSAV BDF1 ErrAlp}
\end{figure}

In Table~\ref{tab:Error_time S-CSAV and Abs-CSAV BDF1 for alpha} we display the maximum of the errors $|e_u^k|$ for the S-CSAV and A-CSAV schemes for decreasing values of $\alpha$. It is interesting to note that both scheme produces the same magnitude of $\max_k |e_u^k|$ at least to 5 significant values, with linear order of convergence (see \eqref{err:est:SCSAV} and \eqref{err:est:ACSAV}). This numerical convergence is supported by Figure~\ref{S-CSAV and Abs-CSAV BDF1 ErrAlp} where we display the values of $|e_u|$ over time for both schemes and both equations. Interestingly, we observe a bump for the Allen--Cahn equation, which is unlike the steady profile in the Cahn--Hilliard equation. This resembles \cite[Fig.~3(a)]{ZhangWangCSAV} in which the deviation of the auxiliary variable from the ideal value $1$ increases, most notably around the occurance of topological changes that are typical in Allen--Cahn and Cahn--Hilliard systems. For our case we postulate that the bump might be attributed to a similar Allen--Cahn dynamics.

\begin{table}[h!]
    \centering
    \begin{tabular}{|| c c c c c c ||}
    \hline
    $\alpha$ & 1e-05 & 1e-05/2 & 1e-05/4 & 1e-05/8 &  1e-05/16 \\
    \hline
    S-CSAV $\max_{k}|e_u^k|$ & 1.1866e-07 & 5.9329e-08 & 2.9665e-08 & 1.4832e-08 & 7.4162e-09 \\
    \hline
    A-CSAV $\max_{k}|e_u^k|$ & 1.1866e-07 & 5.9329e-08 & 2.9665e-08 & 1.4832e-08 & 7.4162e-09 \\
    \hline
    E.O.C. & - & 1.00002 & 0.99998 & 1.00005 & 0.99996 \\
    \hline    
    \hline
    $\alpha$ & 1e-05 & 1e-05/2 & 1e-05/4 & 1e-05/8 &  1e-05/16 \\
    \hline
    S-CSAV $\max_k|e_u^k|$ & 9.6777e-06 & 4.8389e-06 & 2.4195e-06 & 1.2097e-06 & 6.0487e-07 \\
    \hline
    A-CSAV $\max_k|e_u^k|$ & 9.6774e-06 & 4.8388e-06 & 2.4195e-06 & 1.2097e-06 & 6.0487e-07 \\
    \hline
    E.O.C. & - & 0.99997 & 0.99994 & 1.00005 & 0.99995\\
    \hline
    \end{tabular}
    \caption{Convergence of the maximum of $|e_u^k|$ for decreasing values of $\alpha$. (Top) Allen--Cahn equation. (Bottom) Cahn--Hilliard equation.}
    \label{tab:Error_time S-CSAV and Abs-CSAV BDF1 for alpha}
\end{table}

\subsection{Benchmark test 1}
In the first benchmark test, we fix the time step $\tau = 0.00125$ and $\alpha = 1e-$05, and set the stabilization constant $s = 0$ in the Allen--Cahn equation and $s = \frac{4}{\varepsilon} = 80$ in the Cahn-Hilliard equation. We consider an initial condition of the form
\begin{align*}
    \phi_0(x,y) = 
    \begin{cases}
        1 &  \text{ if } \sqrt{(x-0.5)^2+(y-0.5)^2} \leq 0.25, \\
        -1 & \text{ otherwise}.
    \end{cases}
\end{align*}

\begin{figure}[h]
    \centering
    \begin{subfigure}[b]{\textwidth}
        \centering
        \includegraphics[width=\linewidth]{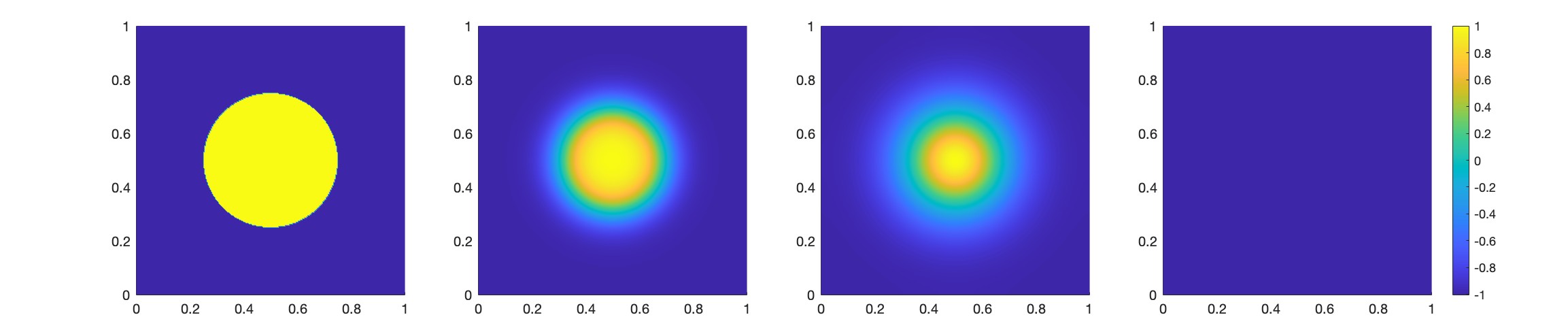}
        \caption{S-CSAV}
    \end{subfigure}%
    \vspace{0.1mm}
    \begin{subfigure}[b]{\textwidth}
        \centering
        \includegraphics[width=\linewidth]{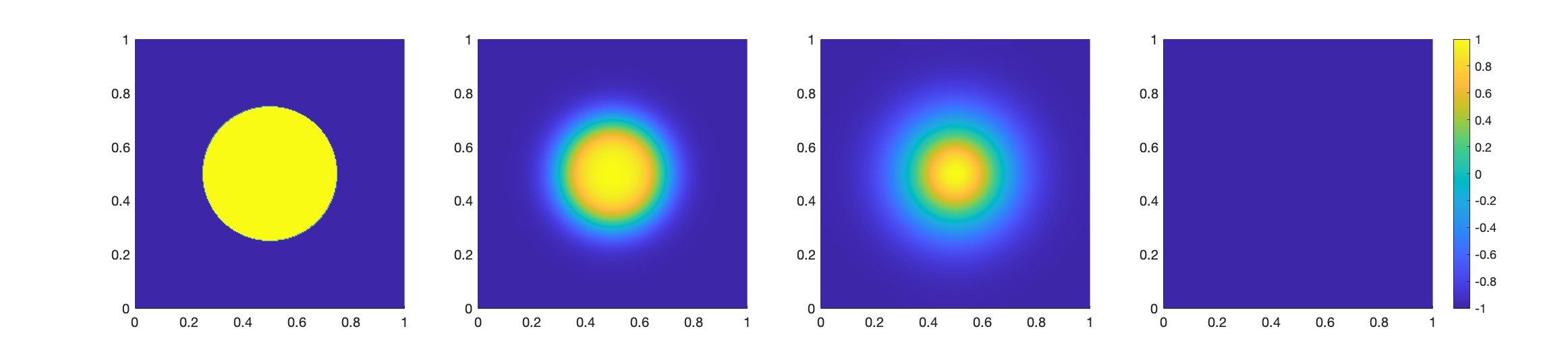}
        \caption{A-CSAV}
    \end{subfigure}
    \caption{Benchmark test 1 for the Allen--Cahn equation. The snapshots of the phase field variable $\phi$ are taken at time instances $t = 0, 0.25, 0.75, 1$.}
    \label{AC S-CSAV and Abs-CSAV BDF1 Sim}
\end{figure}

\begin{figure}[h!]
    \centering
    \begin{subfigure}[b]{\textwidth}
        \centering
        \includegraphics[width=\linewidth]{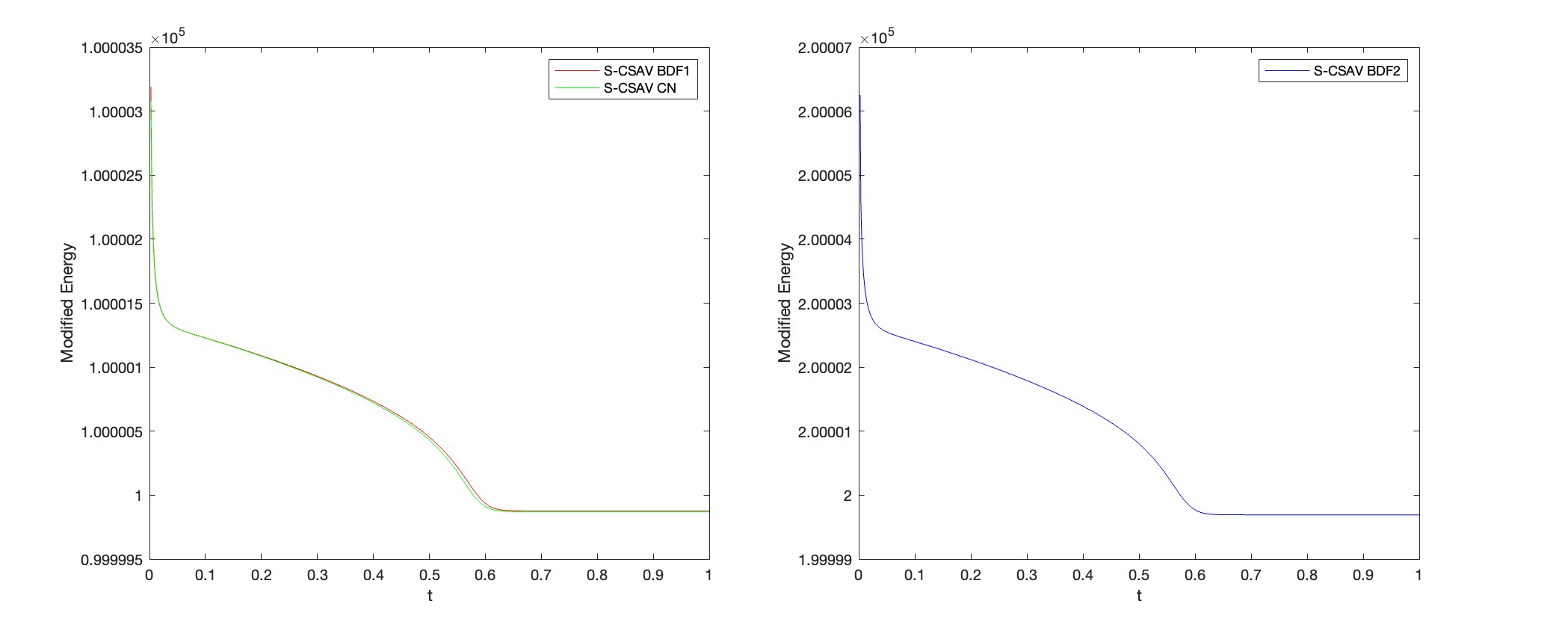}
        \caption{Time evolution of the corresponding modified energies $E_{\mathrm{S}}$ and $E_{\mathrm{S}2}$.}
    \end{subfigure}\\
    \vspace{0.1mm}
    \begin{subfigure}[b]{0.45\textwidth}
        \centering
        \includegraphics[width=\linewidth]{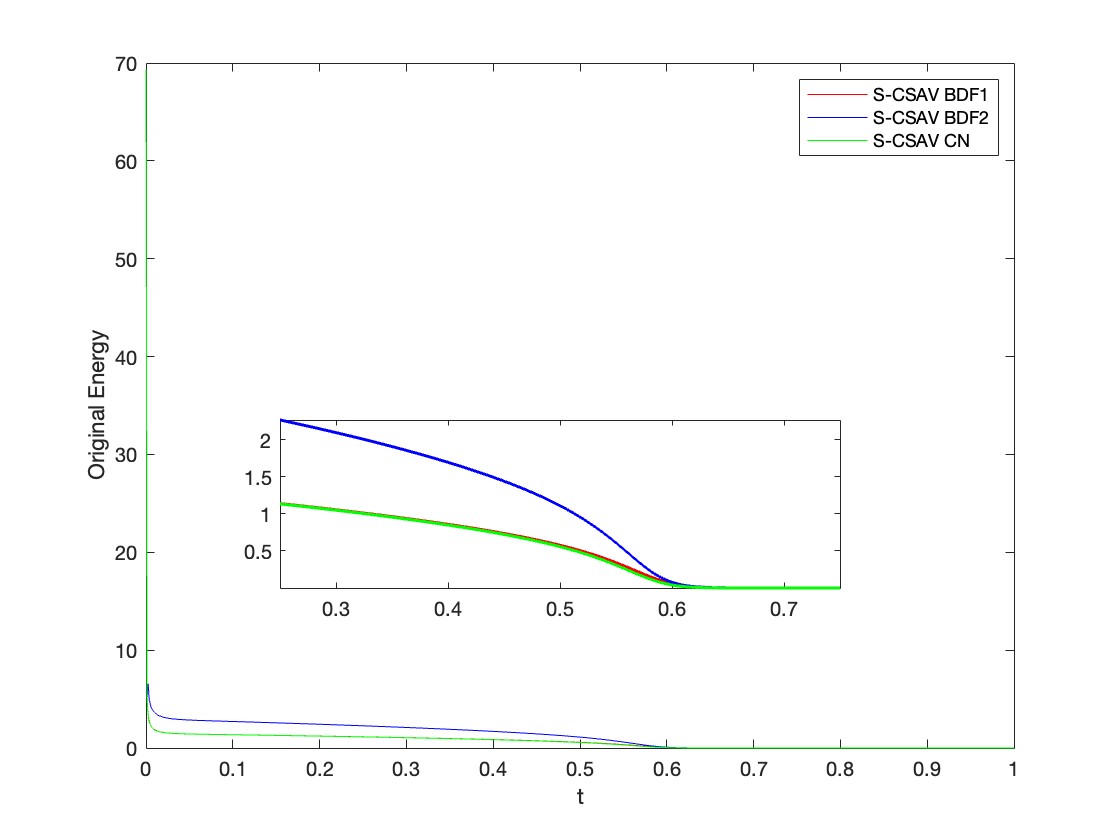}
        \caption{Time evolution of the corresponding original energy $\int_\Omega \frac{\eps}{2}|\nabla \phi|^2 + \frac{1}{\eps} F(\phi) \, dx$.}
    \end{subfigure}
    \hspace{0.1mm}
    \begin{subfigure}[b]{0.45\textwidth}
        \centering
        \includegraphics[width=\linewidth]{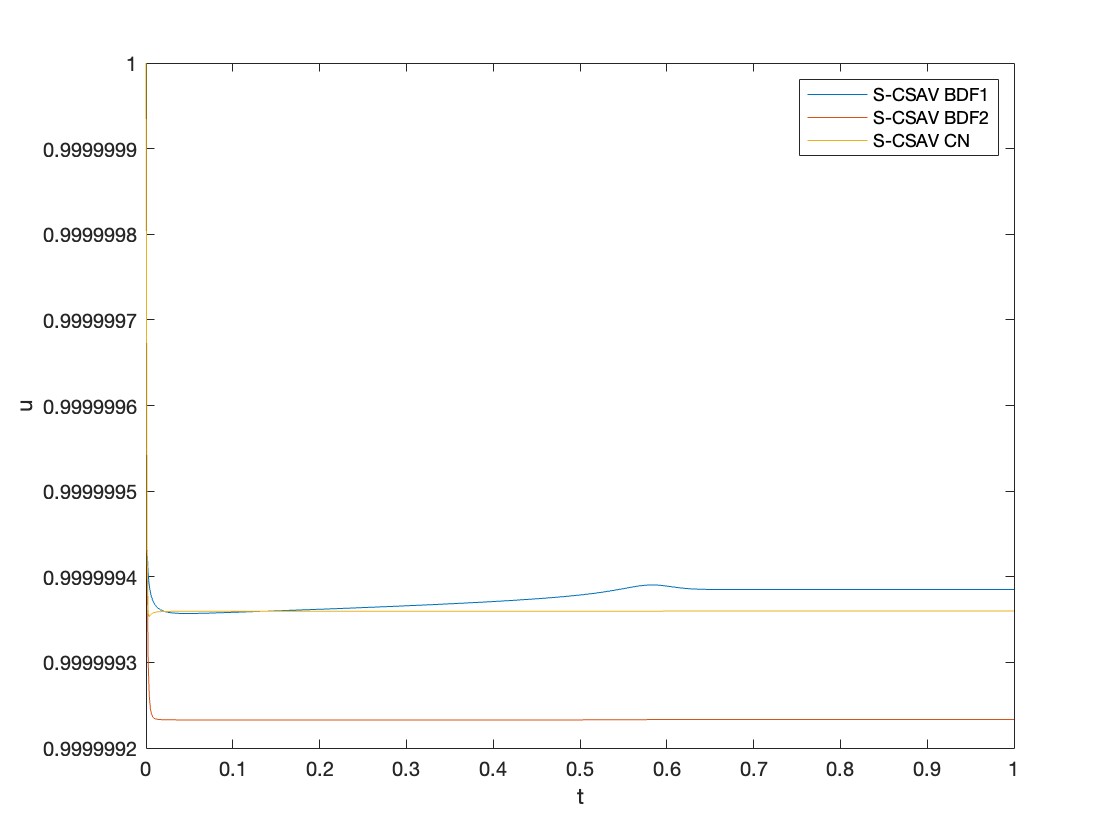}
        \caption{Time evolution of the auxiliary variable $u$.}
    \end{subfigure}
    \caption{Time evolution of the modified and original energies, and the auxiliary variable $u$ for the S-CSAV BDF1, BDF2 and CN schemes on the Allen--Cahn equation for benchmark test 1.}
    \label{AC S-CSAV Benchmark 1}
\end{figure}

Figure~\ref{AC S-CSAV and Abs-CSAV BDF1 Sim} displays the well-known Allen--Cahn dynamics that closely approximates the geometric evolution of mean curvature flow for sufficiently small $\eps$ \cite{Chen,DeMottoni}, namely the yellow circular region (termed ``droplet'' in later discussion) will shrink in a radially symmetric fashion until it vanishes completely. Both S-CSAV and A-CSAV BDF1 schemes capture the expected behavior precisely. 
In Figure~\ref{AC S-CSAV Benchmark 1} we perform a comparison between the S-CSAV BDF1, BDF2 and Crank--Nicholson schemes for the above Allen--Cahn benchmark setting, focusing on the time evolution of the modified and original energies. Since both BDF1 and Crank--Nicholson schemes are associated to the same modified energy $E_{\mathrm{S}}$ defined in \eqref{Energy:SCSAV}, it is expected they display the same time evolution in the left of Figure~\ref{AC S-CSAV Benchmark 1}(a). On the other hand, in the right of Figure~\ref{AC S-CSAV Benchmark 1}(a) we observe the time evolution of the modified energy $E_{\mathrm{S}2}$ defined in \eqref{Energy:SCSAV:BDF2} associated to the BDF2 scheme closely resembles $E_{\mathrm{S}}$, but the magnitude is approximately twice as large.

In Figure~\ref{AC S-CSAV Benchmark 1}(b) we show the time evolution of the original Ginzburg--Landau energy for the three schemes. Noticeably the magnitude of the original energy is about three orders of magnitude smaller than the modified energy, as it is being dominated by the energetic component $\frac{u^2}{\alpha}$ in  $E_{\mathrm{S}}$ that is associated to the auxiliary variable $u$ with $\alpha = 1e-$05. Without this component, we observe good agreement of the evolution profile for the BDF1 and Crank--Nicholson schemes, with the BDF2 scheme exhibiting a similar profile to the other two schemes.

In Figure~\ref{AC S-CSAV Benchmark 1}(c) we plot the time evolution of the auxiliary variable $u$ for the three schemes. The main observation is that the values of $u$ remain close to the ideal value of $1$ over time. The BDF2 scheme has a larger deviation compared to the BDF1 and Crank--Nicholson schemes, but within a magnitude of $1e-$07. This is similar to the observations in \cite[Fig.~3 and 4]{ZhangWangCSAV}.

\begin{figure}
    \centering
    \begin{subfigure}[b]{0.48\textwidth}
        \centering
        \includegraphics[width=\linewidth]{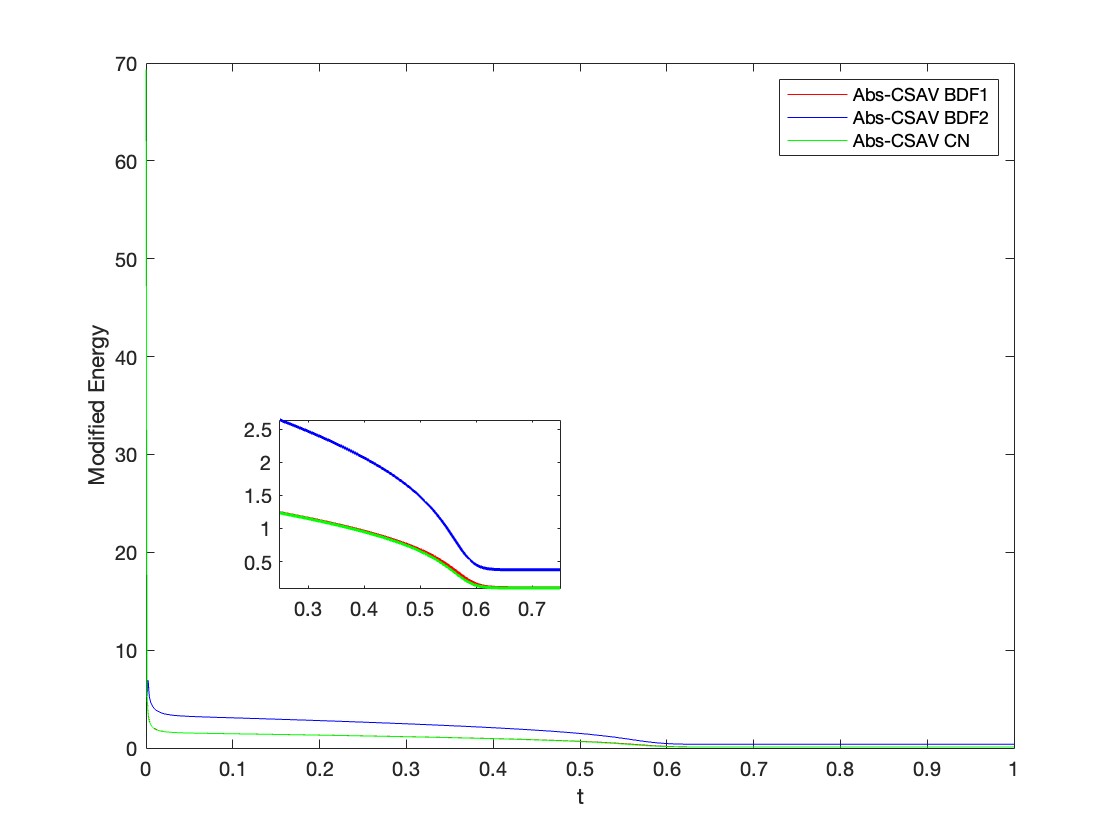}
        \caption{Time evolution of the corresponding modified energies $E_{\mathrm{A}}$ and $E_{\mathrm{A}2}$.}
    \end{subfigure}
    \hspace{0.1mm}
    \begin{subfigure}[b]{0.48\textwidth}
        \centering
        \includegraphics[width=\linewidth]{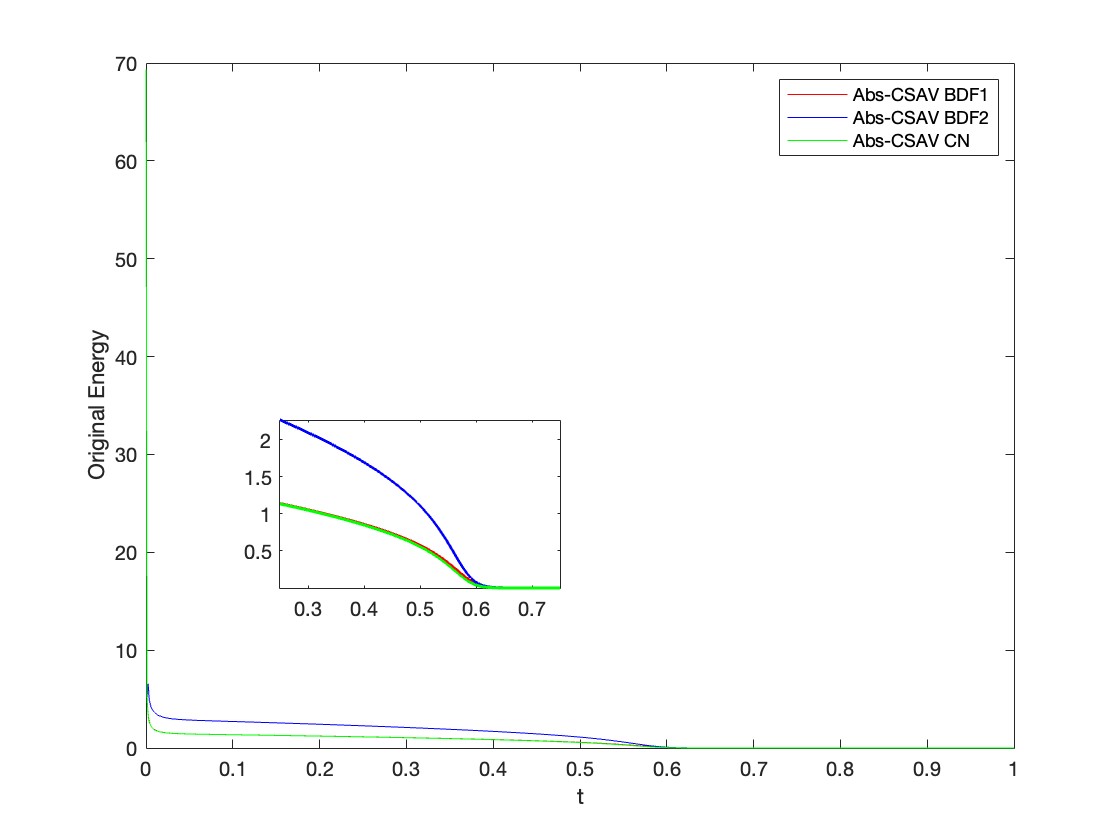}
        \caption{Time evolution of the corresponding original energy $\int_\Omega \frac{\eps}{2}|\nabla \phi|^2 + \frac{1}{\eps} F(\phi) \, dx$.}
    \end{subfigure}
    \hspace{0.1mm}
    \begin{subfigure}[b]{0.48\textwidth}
        \centering
        \includegraphics[width=\linewidth]{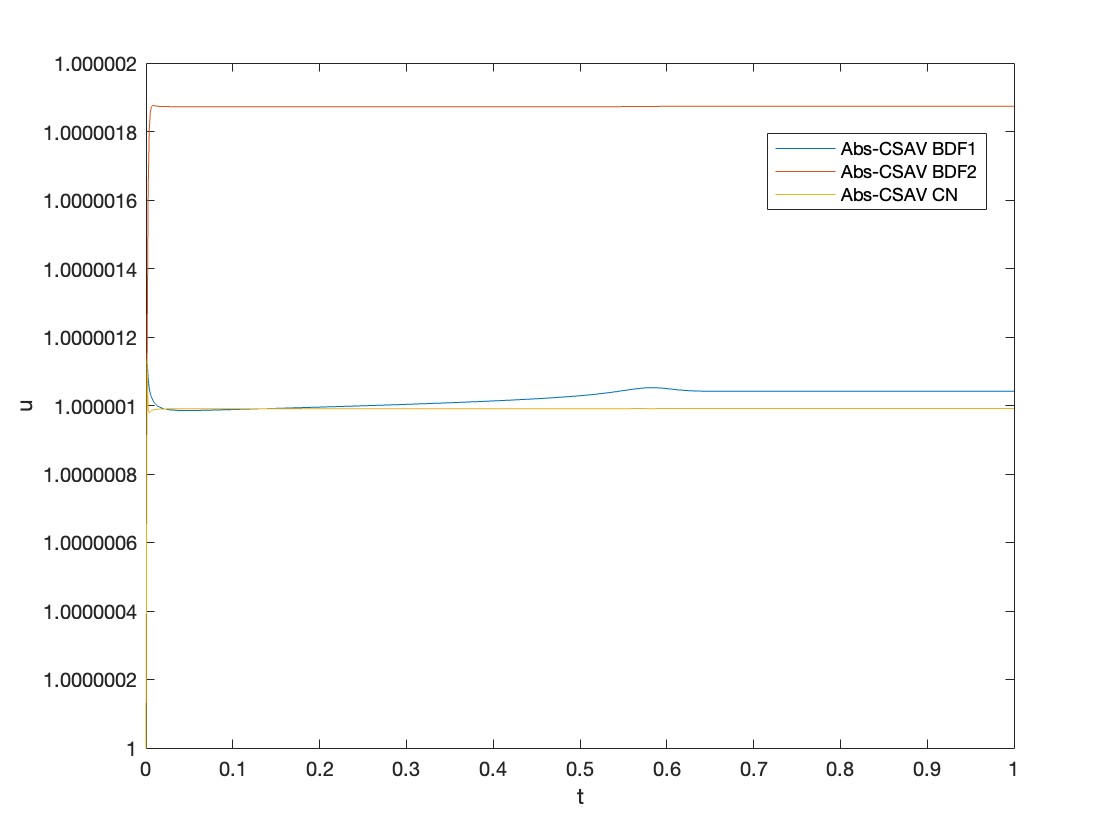}
        \caption{Time evolution of th auxiliary variable $u$.}
    \end{subfigure}
    \caption{Time evolution of the modified and original energies, and the auxiliary variable $u$ for the A-CSAV BDF1, BDF2 and CN schemes on the Allen--Cahn equation for benchmark test 1.}
    \label{AC Abs-CSAV Benchmark 1}
\end{figure}

In Figure~\ref{AC Abs-CSAV Benchmark 1}(a) we provide the time evolution of the modified energy $E_{\mathrm{A}}$ defined in \eqref{Energy:ACSAV} for the A-CSAV BDF1 and Crank--Nicolson schemes, as well as of the modified energy $E_{\mathrm{A}2}$ defined in \eqref{Energy:ACSAV:BDF2} for the A-CSAV BDF2 scheme. In contrast to the S-CSAV schemes (see Figure~\ref{AC S-CSAV Benchmark 1}), the magnitudes of the modified energies for the A-CSAV schemes are similar to the original Ginzburg--Landau energy shown in Figure~\ref{AC Abs-CSAV Benchmark 1}(b). Hence, the corresponding energetic component $\frac{|u-1|}{\alpha}$ in $E_{\mathrm{A}}$ that is associated to the auxiliary variable $u$ does not dominate the original system energy. This is also supported by the time evolution plot of $u$ for the three schemes in Figure~\ref{AC Abs-CSAV Benchmark 1}(c), where we observe the deviation of $u$ from the ideal value of $1$ is of order $1e-$07.

\begin{figure}[h!]
    \centering
    \begin{subfigure}[b]{\textwidth}
        \centering
        \includegraphics[width=1\linewidth]{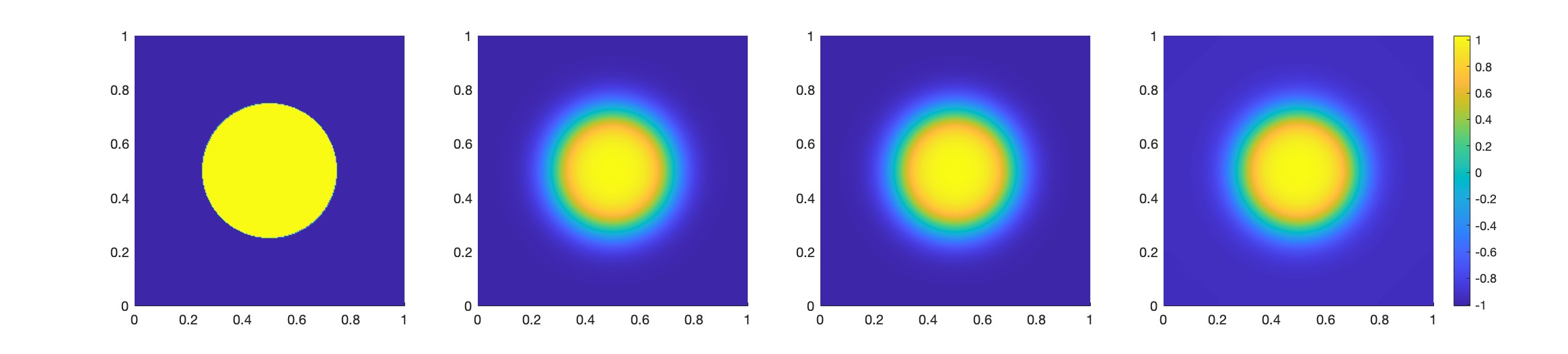}
        \caption{S-CSAV}
    \end{subfigure}%
    \vspace{0.1mm}
    \begin{subfigure}[b]{\textwidth}
        \centering
        \includegraphics[width=1\linewidth]{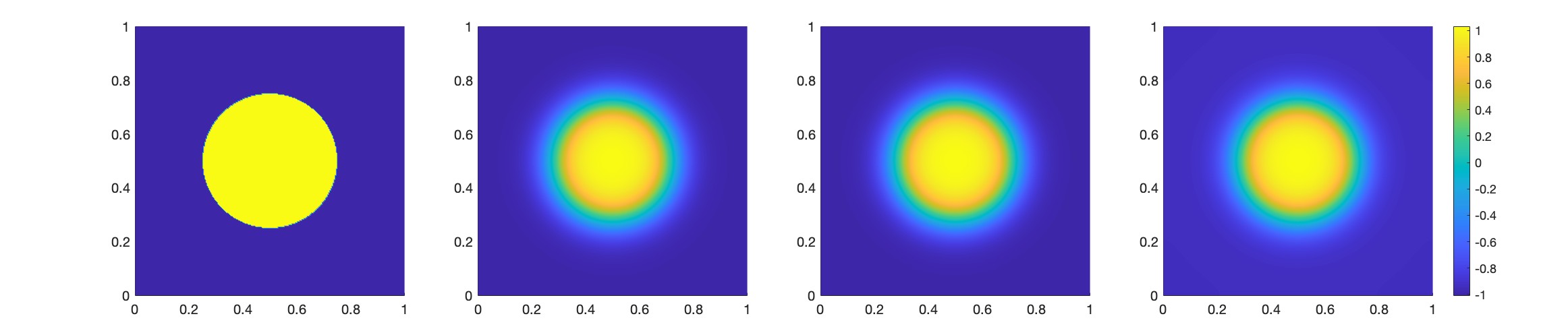}
        \caption{A-CSAV}
    \end{subfigure}
    \caption{Benchmark test 1 for the Cahn--Hilliard equation. The snapshots of the phase field variable $\phi$ are taken at time instances $t = 0, 0.25, 0.75, 1$.}
    \label{CH S-CSAV and Abs-CSAV BDF1 Sim}
\end{figure}

Figure~\ref{CH S-CSAV and Abs-CSAV BDF1 Sim} displays the well-known Cahn--Hilliard dynamics (with constant mobility) that closely approximates the geometric evolution of Mullins--Sekerka flow for sufficiently small $\eps$ \cite{Alikakos}, namely the droplet will reduce its perimeter while preserving its enclosed area. Unlike the Allen--Cahn dynamics observed in Figure~\ref{AC S-CSAV and Abs-CSAV BDF1 Sim}, the droplet neither shrinks nor grows, but maintains a steady state close to a circular region as time evolves. 

\begin{figure}[h!]
    \centering
    \begin{subfigure}[b]{\textwidth}
        \centering
        \includegraphics[width=\linewidth]{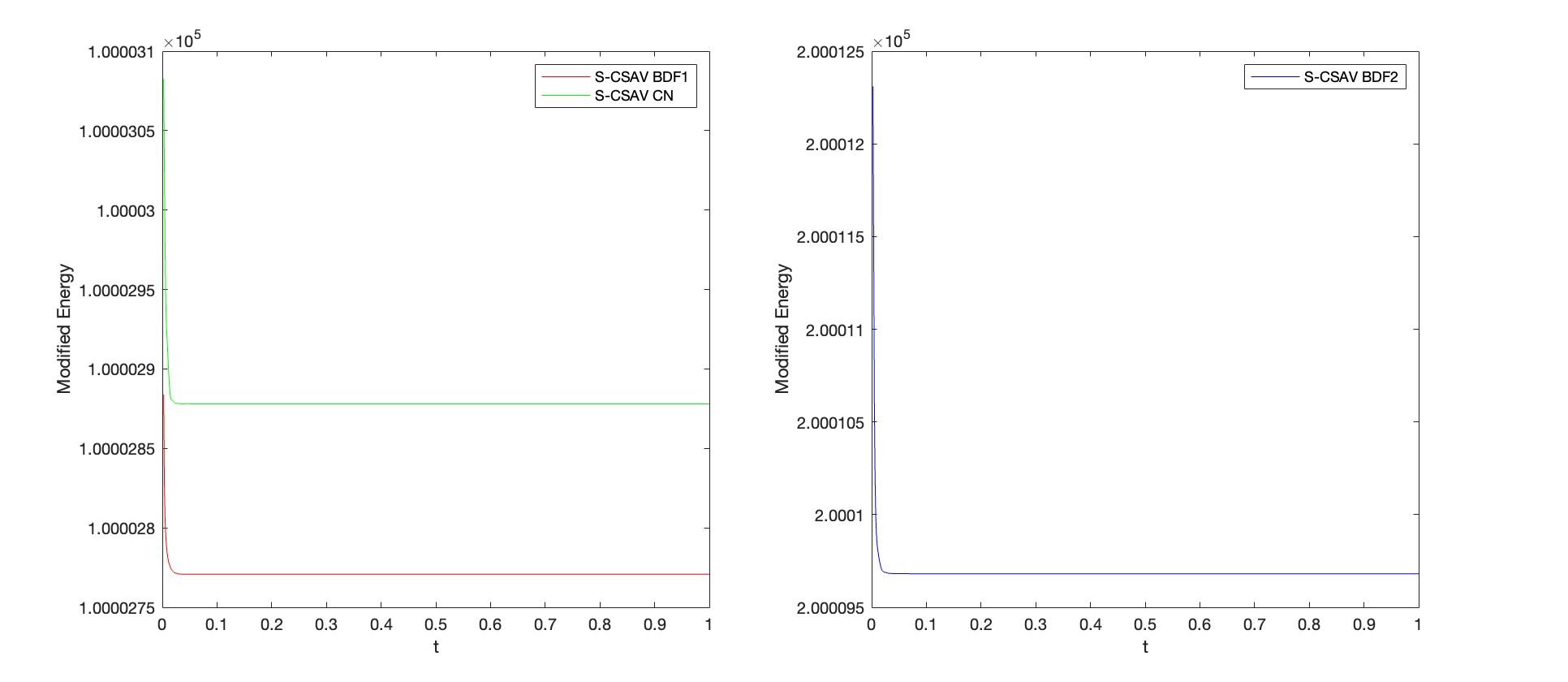}
        \caption{Time evolution of the corresponding modified energies $E_{\mathrm{S}}$ and $E_{\mathrm{S}2}$.}
    \end{subfigure}\\
    \vspace{0.1mm}
    \begin{subfigure}[b]{0.45\textwidth}
        \centering
        \includegraphics[width=\linewidth]{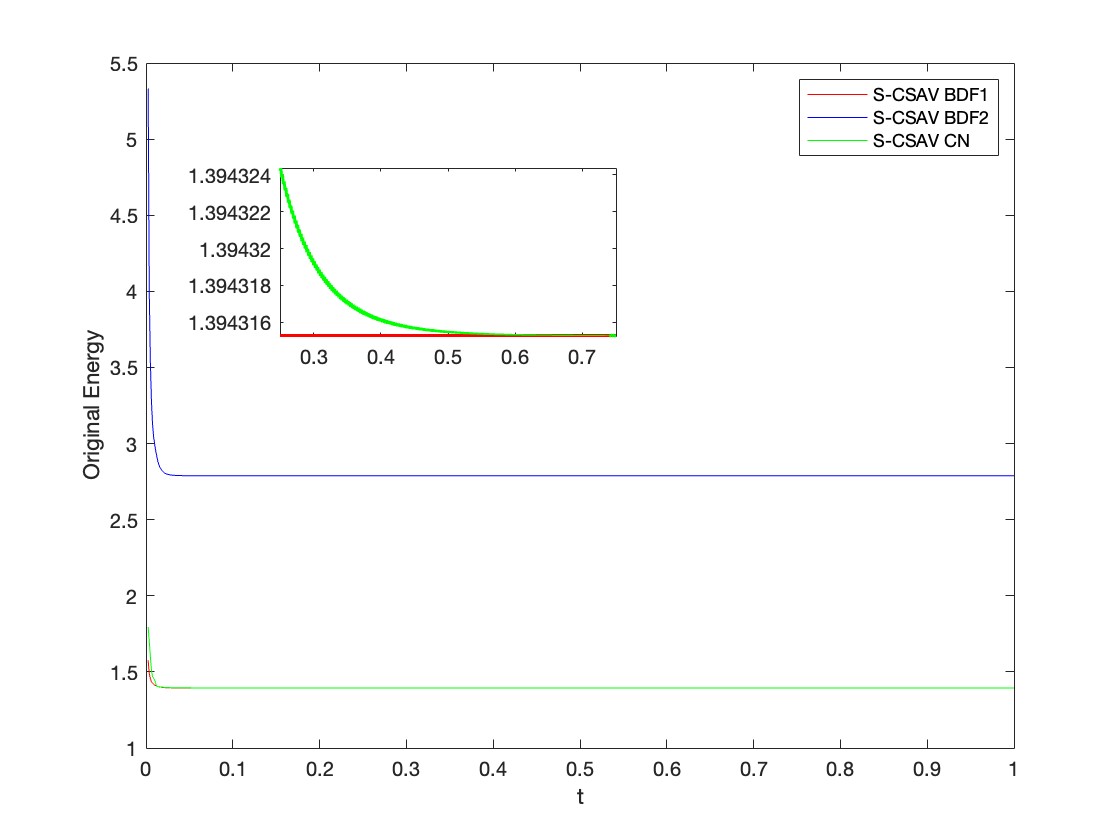}
        \caption{Time evolution of the corresponding original energy $\int_\Omega \frac{\eps}{2}|\nabla \phi|^2 + \frac{1}{\eps} F(\phi) \, dx$.}
    \end{subfigure}
    \hspace{0.1mm}
    \begin{subfigure}[b]{0.45\textwidth}
        \centering
        \includegraphics[width=\linewidth]{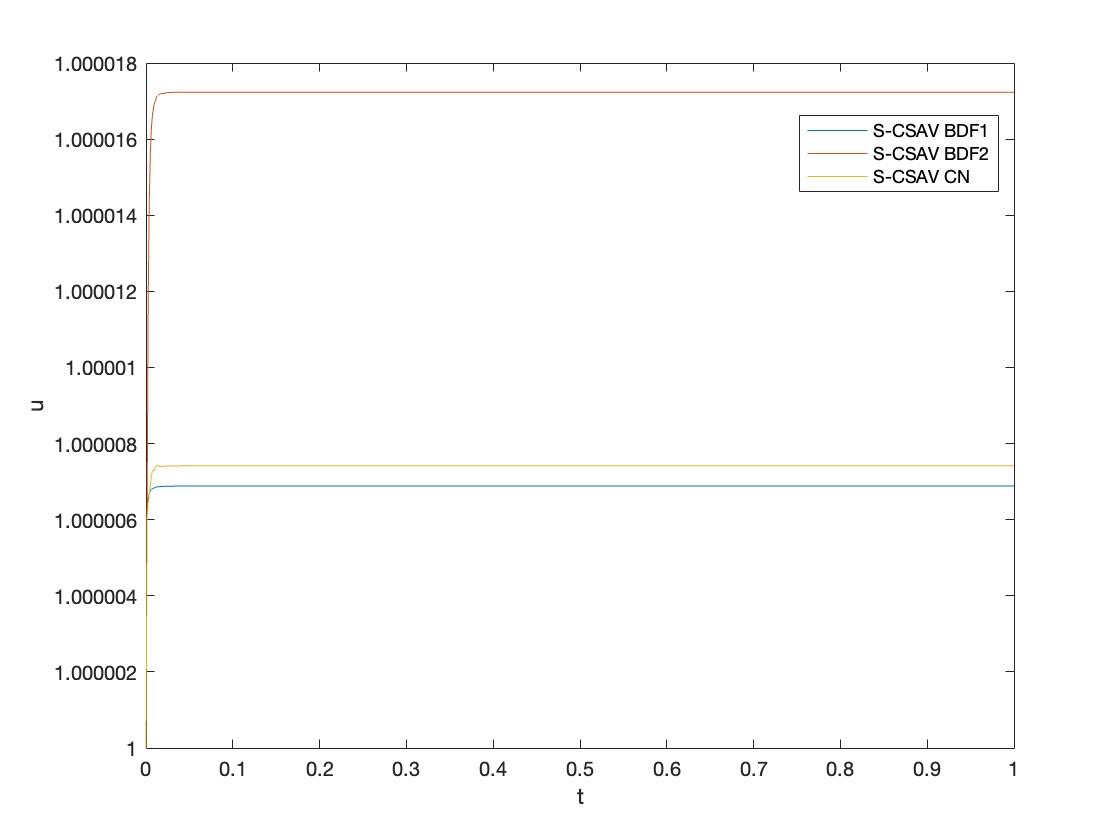}
        \caption{Time evolution of th auxiliary variable $u$.}
    \end{subfigure}
    \caption{Time evolution of the modified and original energies, and the auxiliary variable $u$ for the S-CSAV BDF1, BDF2 and CN schemes on the Cahn--Hilliard equation for benchmark test 1.}
    \label{CH S-CSAV Benchmark 1}
\end{figure}

\begin{figure}[h!]
    \centering
    \begin{subfigure}[b]{0.48\textwidth}
        \centering
        \includegraphics[width=\linewidth]{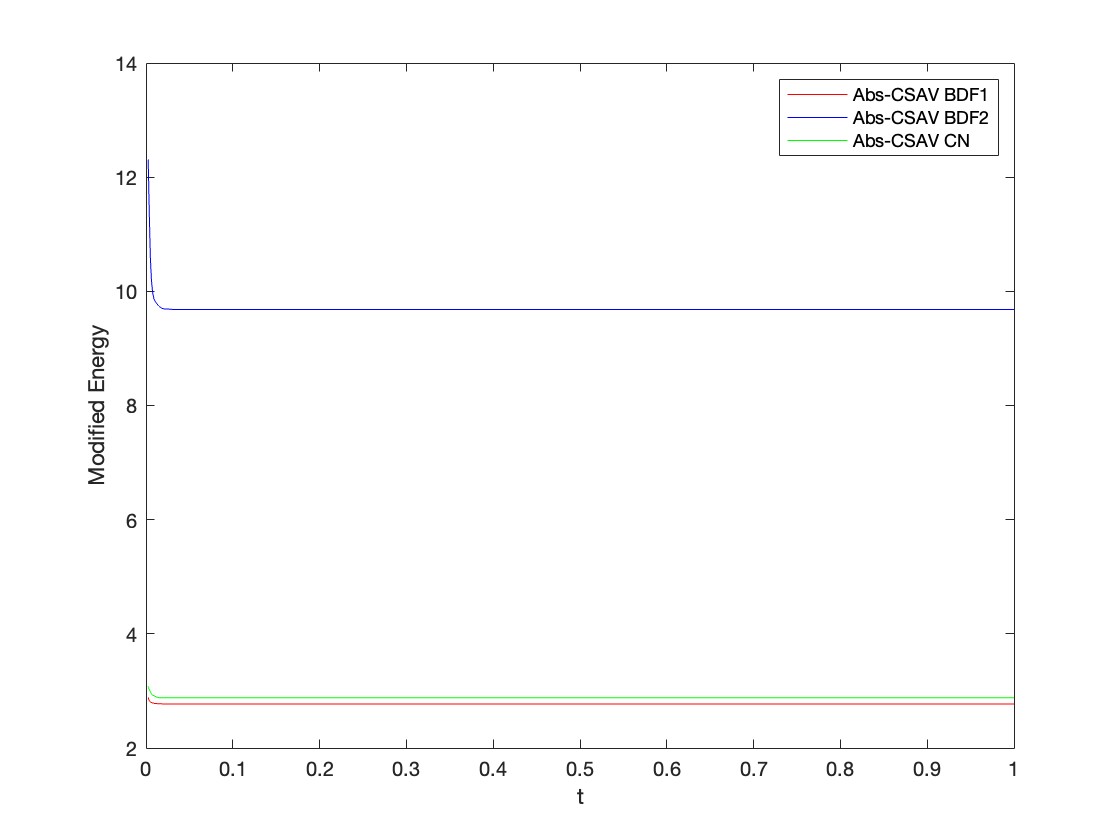}
        \caption{Time evolution of the corresponding modified energies $E_{\mathrm{A}}$ and $E_{\mathrm{A}2}$.}
    \end{subfigure}
    \hspace{0.1mm}
    \begin{subfigure}[b]{0.48\textwidth}
        \centering
        \includegraphics[width=\linewidth]{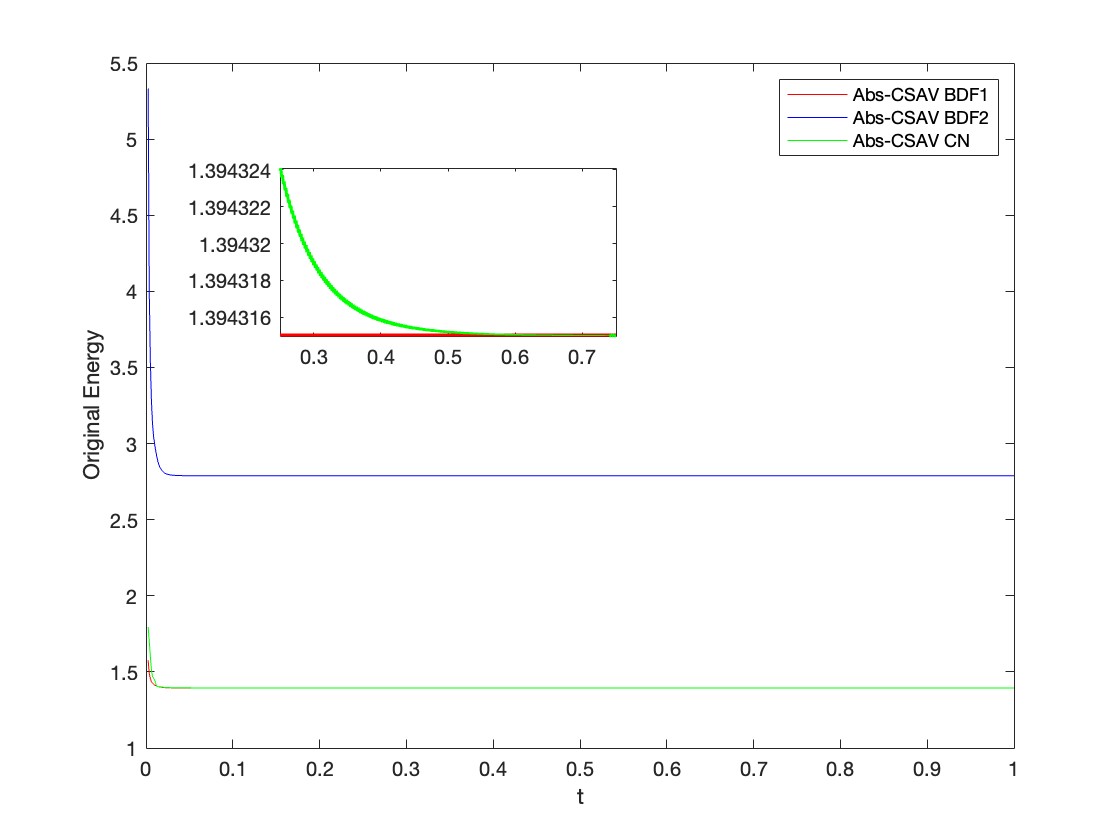}
        \caption{Time evolution of the corresponding original energy $\int_\Omega \frac{\eps}{2}|\nabla \phi|^2 + \frac{1}{\eps} F(\phi) \, dx$.}
    \end{subfigure}
    \hspace{0.1mm}
    \begin{subfigure}[b]{0.48\textwidth}
        \centering
        \includegraphics[width=\linewidth]{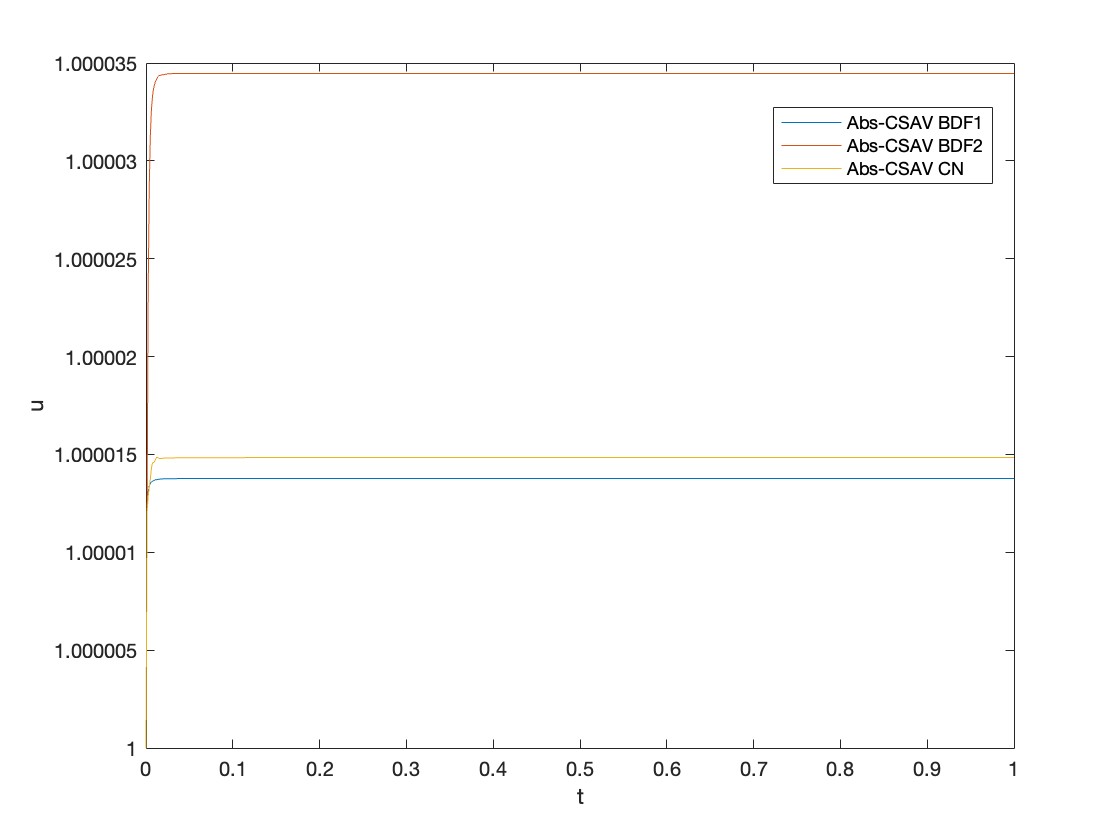}
        \caption{Time evolution of the auxiliary variable $u$.}
    \end{subfigure}
    \caption{Time evolution of the modified and original energies, and the auxiliary variable $u$ for the A-CSAV BDF1, BDF2 and CN schemes on the Cahn--Hilliard equation for benchmark test 1.}
    \label{CH Abs-CSAV Benchmark 1}
\end{figure}

Analogous to Figures~\ref{AC S-CSAV Benchmark 1} and \ref{AC Abs-CSAV Benchmark 1}, we plot the time evolution of the modified energies, the original Ginzburg--Landau energy and the auxiliary variable $u$ for the S-CSAV and A-CSAV schemes in Figures~\ref{CH S-CSAV Benchmark 1} and \ref{CH Abs-CSAV Benchmark 1}, respectively. The behavior of the energy profiles and the time evolution of the auxiliary variable $u$ are similar to the Allen--Cahn setting, albeit the deviation of $u$ from the ideal value of $1$ is slightly larger but within a magnitude of $1e-$05. 


\subsection{Benchmark test 2}
In the second benchmark test, we set the interfacial parameter $\eps = 0.05$, the domain $\Omega = (0,2\pi)\times(0,2\pi)$ and the terminal time $T = 10$. The initial condition is chosen as
\begin{align*}
    \phi_0(x,y) = \sum_{i=1}^2 \tanh\bigg(\frac{\sqrt{(x-x_i)^2+(y-y_i)^2}-R_i}{\sqrt{2}\varepsilon}\bigg) - 1,
\end{align*}
where $R_1 = 0.8$ for the Allen--Cahn equation and $R_1 = 1.4$ for the Cahn--Hilliard equation, $R_2 = 0.5$, $(x_1,y_1) = (\pi-0.8,\pi)$, and $(x_2,y_2) = (\pi+1.7,\pi)$. This represents two droplets; one centered at $(x_1, y_1)$ with radius $R_1$ and another centered at $(x_2, y_2)$ with radius $R_2$.

\begin{figure}[h!]
    \centering
    \begin{subfigure}[b]{\textwidth}
        \centering
        \includegraphics[width=0.8\linewidth]{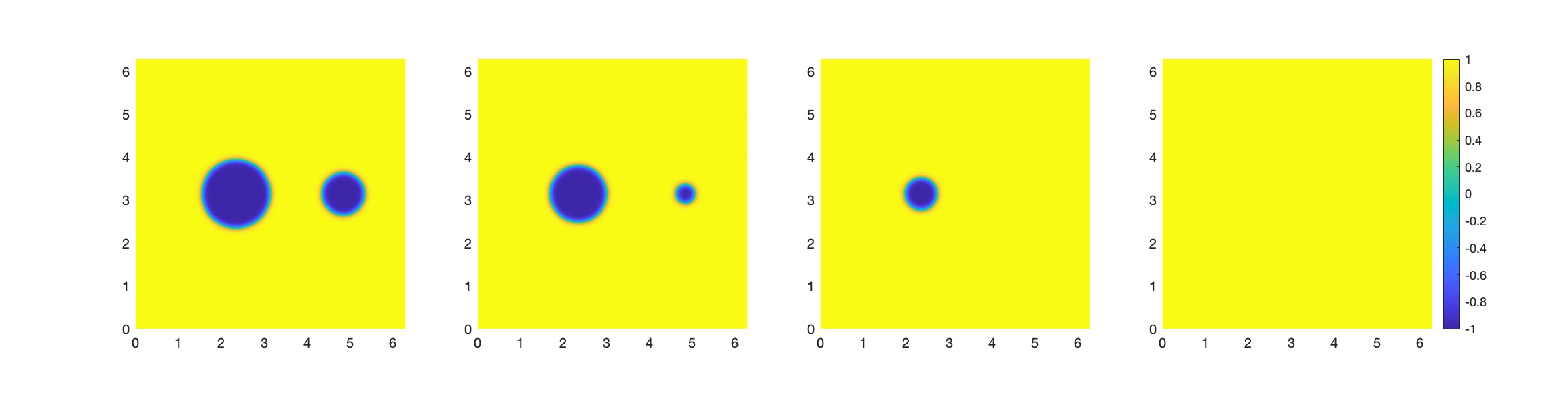}
        \caption{S-CSAV}
    \end{subfigure}%
    \vspace{0.1mm}
    \begin{subfigure}[b]{\textwidth}
        \centering
        \includegraphics[width=0.8\linewidth]{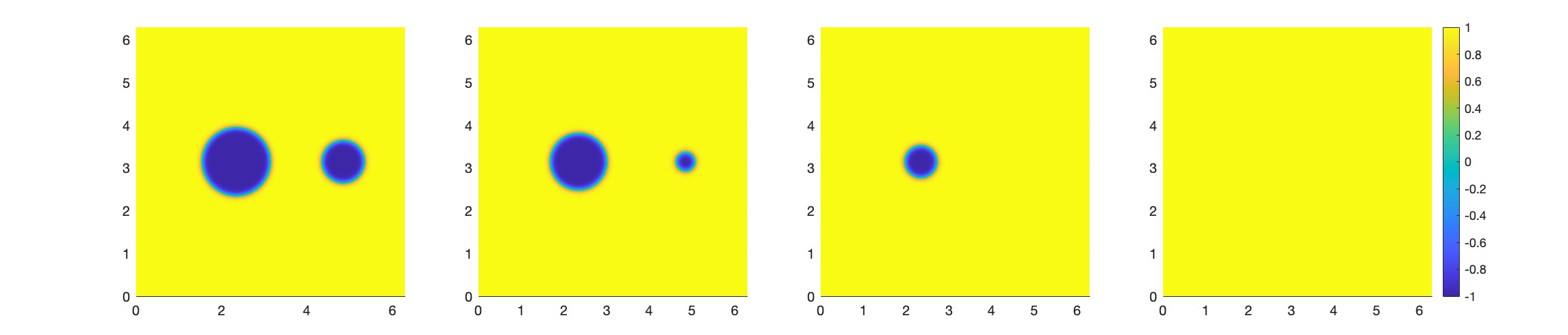}
        \caption{A-CSAV}
    \end{subfigure}
    \caption{Benchmark test 2 for the Allen--Cahn equation. The snapshots of the phase field variable $\phi$ are taken at time instances $t = 0, 2, 5, 10$.}
    \label{AC S-CSAV and Abs-CSAV BDF1 Sim B2}
\end{figure}

\begin{figure}[h!]
    \centering
    \begin{subfigure}[b]{\textwidth}
        \centering
        \includegraphics[width=\linewidth]{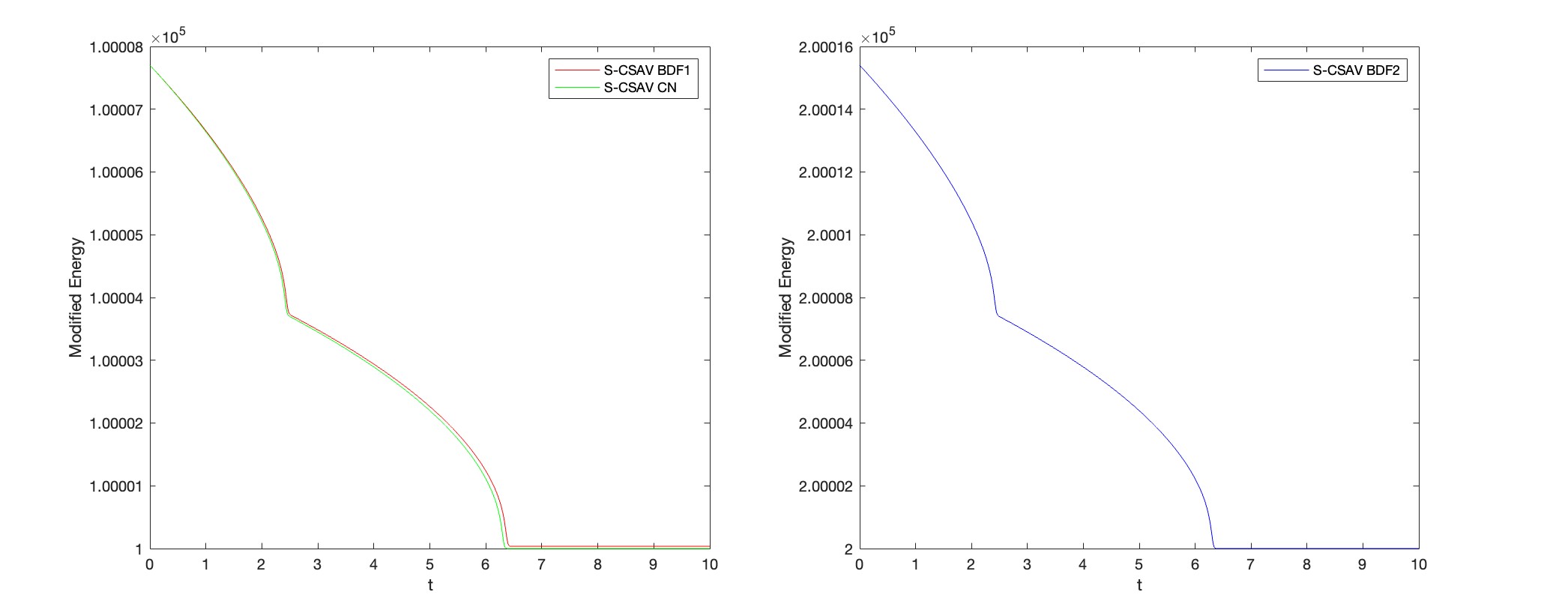}
        \caption{Time evolution of the corresponding modified energies $E_{\mathrm{S}}$ and $E_{\mathrm{S}2}$.}
    \end{subfigure}\\
    \vspace{0.1mm}
    \begin{subfigure}[b]{0.45\textwidth}
        \centering
        \includegraphics[width=\linewidth]{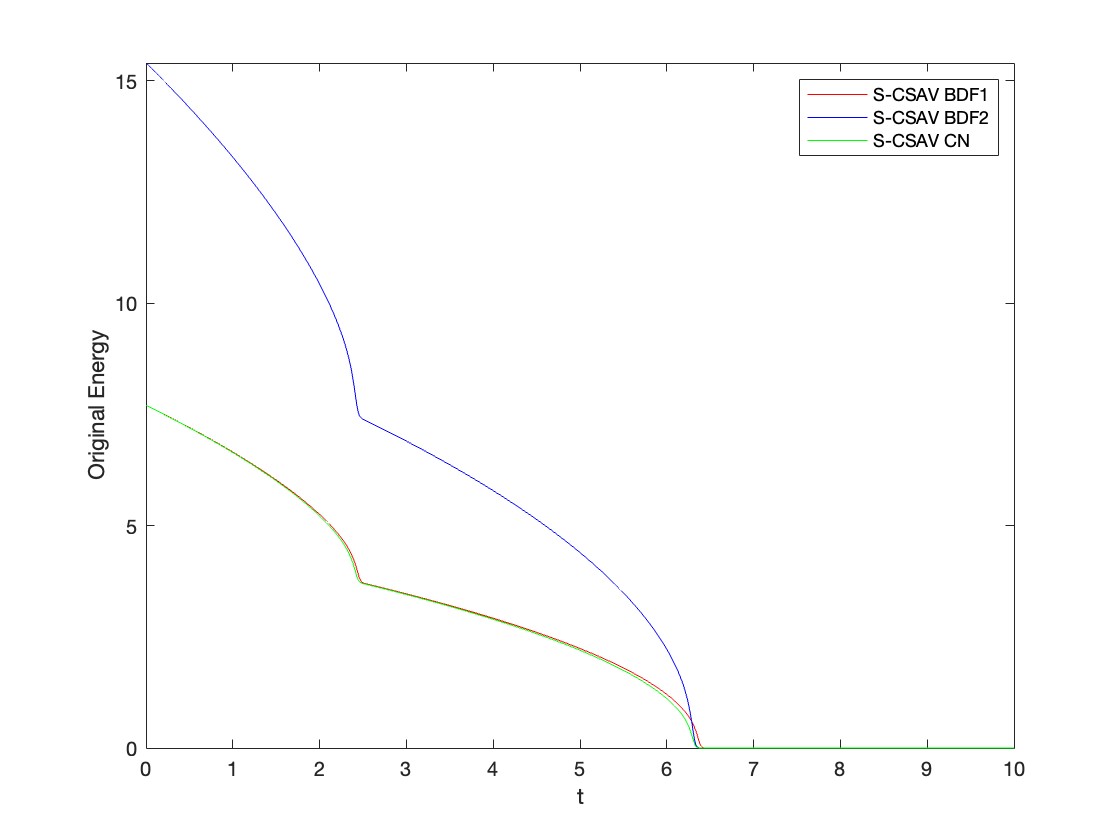}
        \caption{Time evolution of the corresponding original energy $\int_\Omega \frac{\eps}{2}|\nabla \phi|^2 + \frac{1}{\eps} F(\phi) \, dx$.}
    \end{subfigure}
    \hspace{0.1mm}
    \begin{subfigure}[b]{0.45\textwidth}
        \centering
        \includegraphics[width=\linewidth]{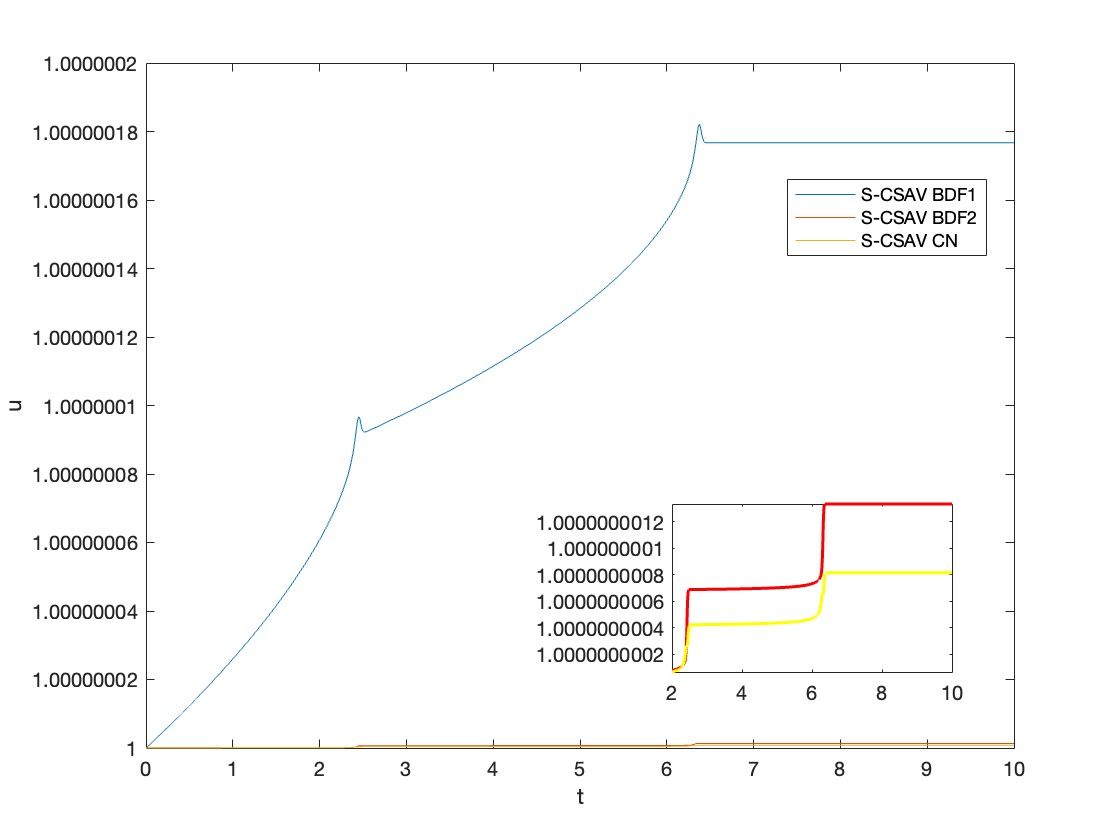}
        \caption{Time evolution of the auxiliary variable $u$.}
    \end{subfigure}
    \caption{Time evolution of the modified and original energies, and the auxiliary variable $u$ for the S-CSAV BDF1, BDF2 and CN schemes on the Allen--Cahn equation for benchmark test 2.}
    \label{AC S-CSAV Benchmark 2}
\end{figure}

\begin{figure}[h!]
    \centering
    \begin{subfigure}[b]{0.48\textwidth}
        \centering
        \includegraphics[width=\linewidth]{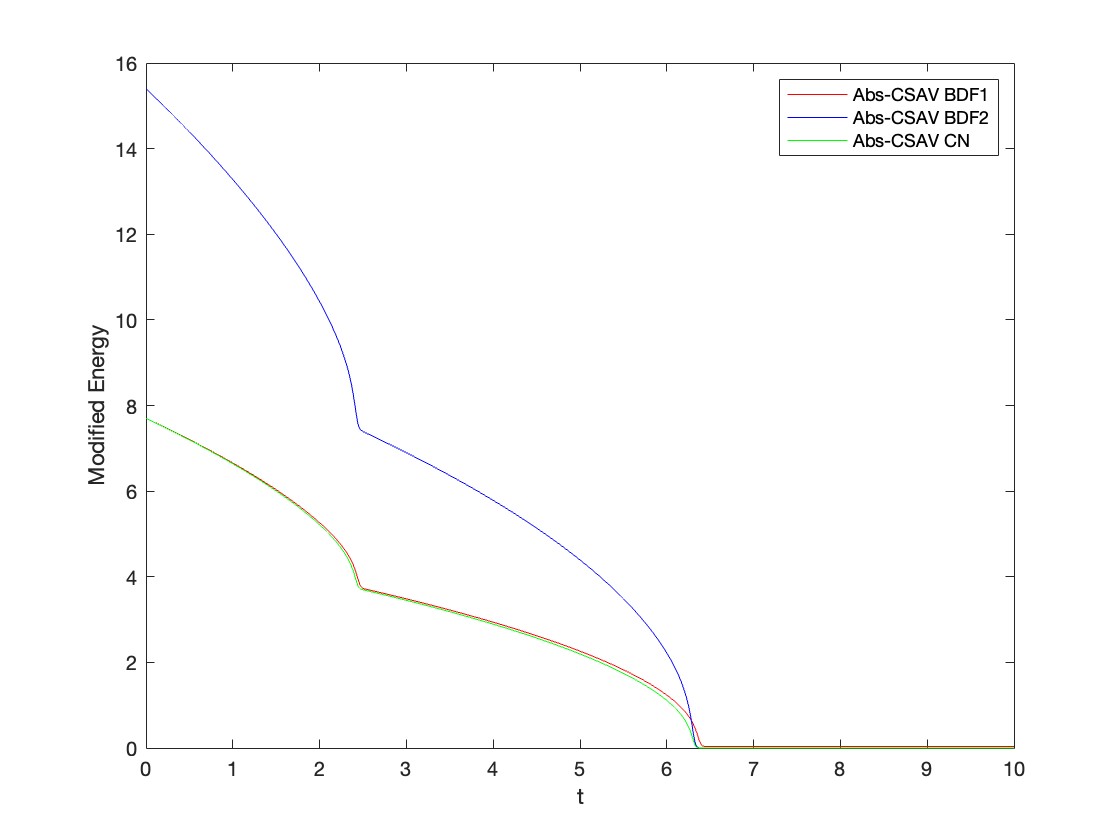}
        \caption{Time evolution of the corresponding modified energies $E_{\mathrm{A}}$ and $E_{\mathrm{A}2}$.}
    \end{subfigure}
    \hspace{0.1mm}
    \begin{subfigure}[b]{0.48\textwidth}
        \centering
        \includegraphics[width=\linewidth]{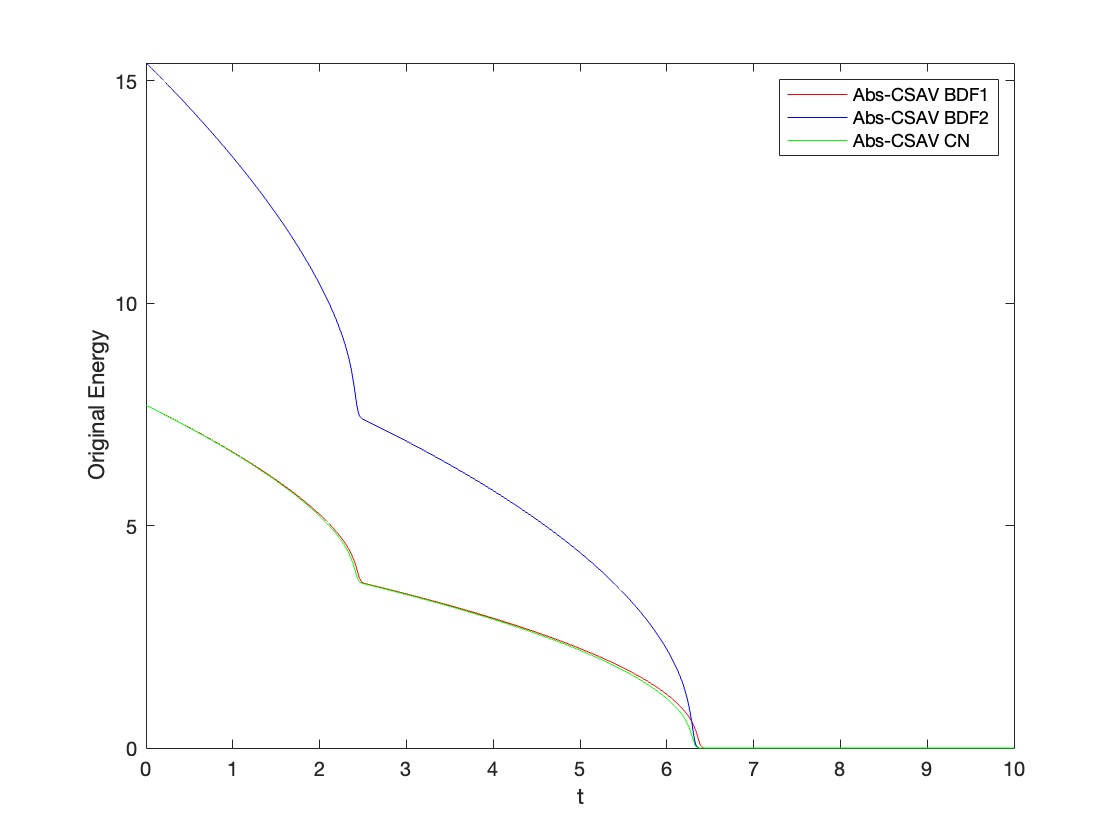}
        \caption{Time evolution of the corresponding original energy $\int_\Omega \frac{\eps}{2}|\nabla \phi|^2 + \frac{1}{\eps} F(\phi) \, dx$.}
    \end{subfigure}
    \hspace{0.1mm}
    \begin{subfigure}[b]{0.48\textwidth}
        \centering
        \includegraphics[width=\linewidth]{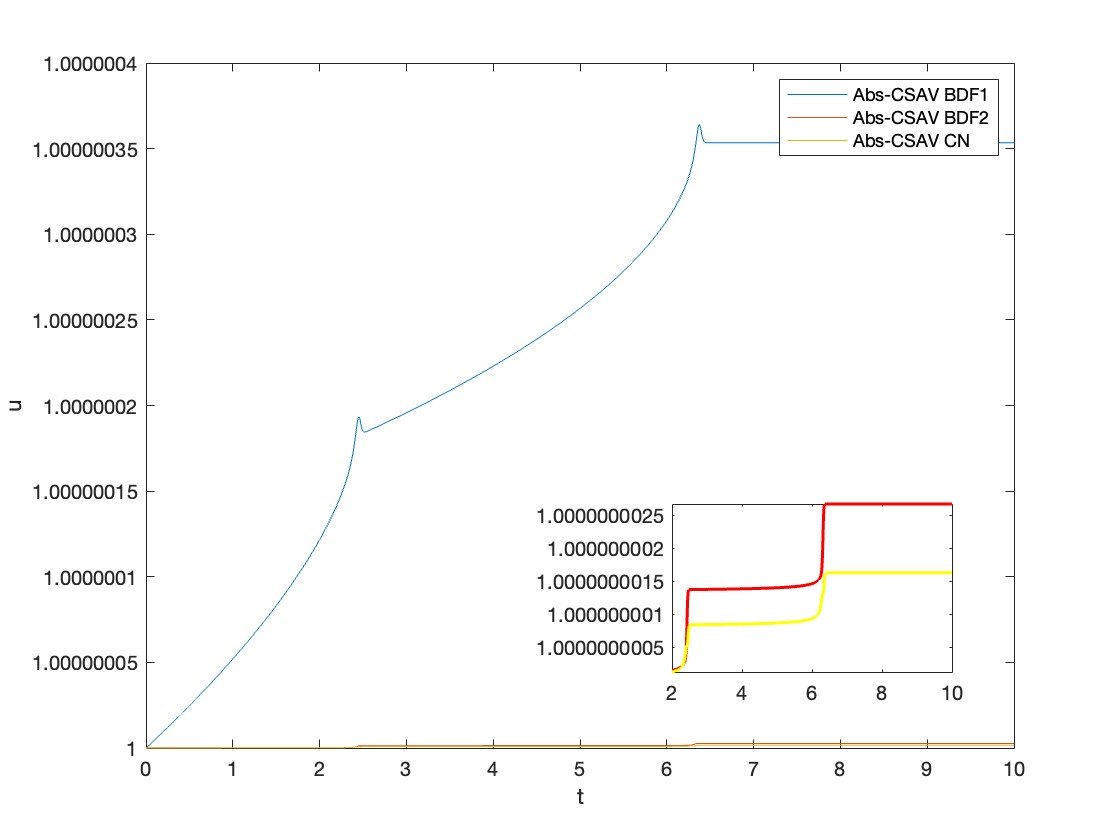}
        \caption{Time evolution of the auxiliary variable $u$.}
    \end{subfigure}
    \caption{Time evolution of the modified and original energies, and the auxiliary variable $u$ for the A-CSAV BDF1, BDF2 and CN schemes on the Allen--Cahn equation for benchmark test 2.}
    \label{AC Abs-CSAV Benchmark 2}
\end{figure}

With the Allen--Cahn dynamics, it is expected that the smaller droplet shrinks faster compared to the larger droplet. But in the long time both droplets will vanish into the surroundings. This behavior is captured in Figure~\ref{AC S-CSAV and Abs-CSAV BDF1 Sim B2}. The time evolution of the modified and original energies, as well as the auxiliary variable $u$ are displayed in Figure~\ref{AC S-CSAV Benchmark 2} for the S-CSAV scheme and in Figure~\ref{AC Abs-CSAV Benchmark 2} for the A-CSAV scheme, respectively.

\begin{figure}[h!]
    \centering
    \begin{subfigure}[b]{\textwidth}
        \centering
        \includegraphics[width=0.8\linewidth]{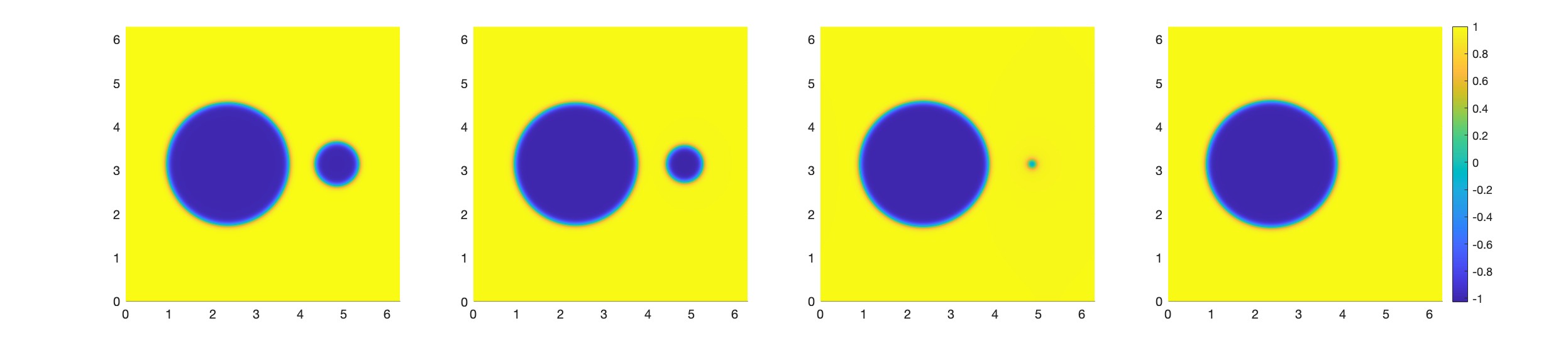}
        \caption{S-CSAV}
    \end{subfigure}%
    \vspace{0.1mm}
    \begin{subfigure}[b]{\textwidth}
        \centering
        \includegraphics[width=0.8\linewidth]{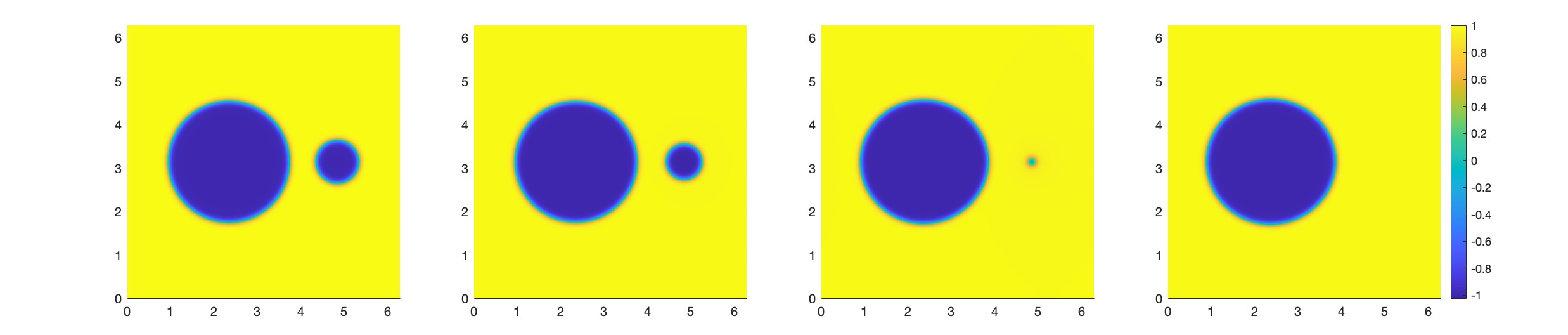}
        \caption{A-CSAV}
    \end{subfigure}
    \caption{Benchmark test 2 for the Cahn--Hilliard equation. The snapshots of the phase field variable $\phi$ are taken at time instances $t = 0, 0.25, 0.75, 1$}
    \label{CH S-CSAV and Abs-CSAV BDF1 Sim B2}
\end{figure}

\begin{figure}[h!]
    \centering
    \begin{subfigure}[b]{\textwidth}
        \centering
        \includegraphics[width=\linewidth]{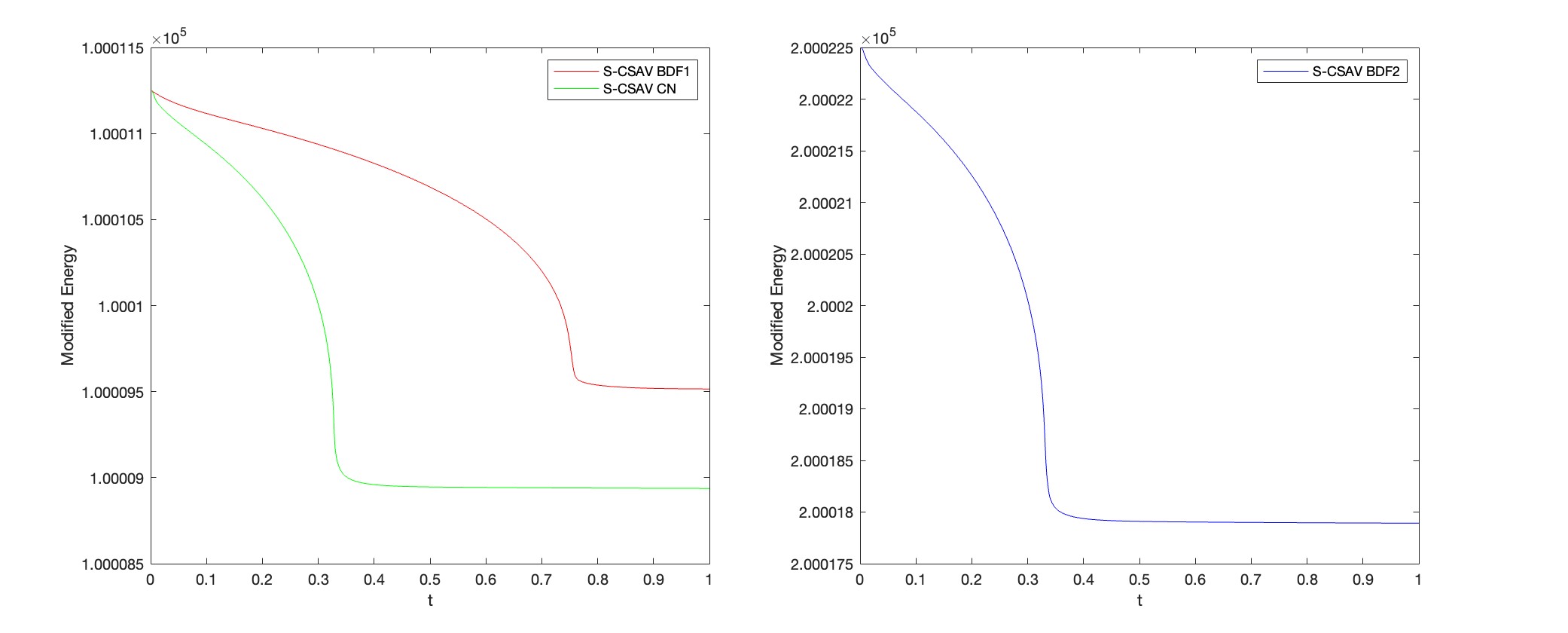}
        \caption{Time evolution of the corresponding modified energies $E_{\mathrm{S}}$ and $E_{\mathrm{S}2}$.}
    \end{subfigure}\\
    \vspace{0.1mm}
    \begin{subfigure}[b]{0.45\textwidth}
        \centering
        \includegraphics[width=\linewidth]{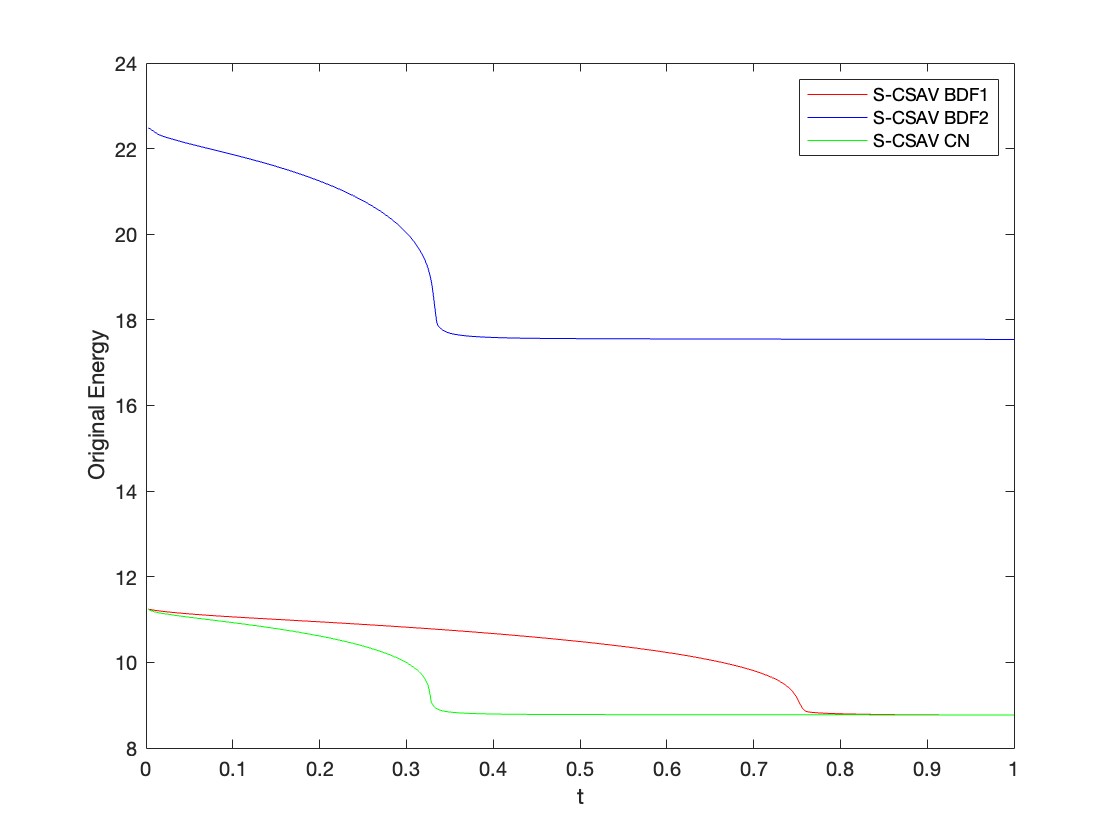}
        \caption{Time evolution of the corresponding original energy $\int_\Omega \frac{\eps}{2}|\nabla \phi|^2 + \frac{1}{\eps} F(\phi) \, dx$.}
    \end{subfigure}
    \hspace{0.1mm}
    \begin{subfigure}[b]{0.45\textwidth}
        \centering
        \includegraphics[width=\linewidth]{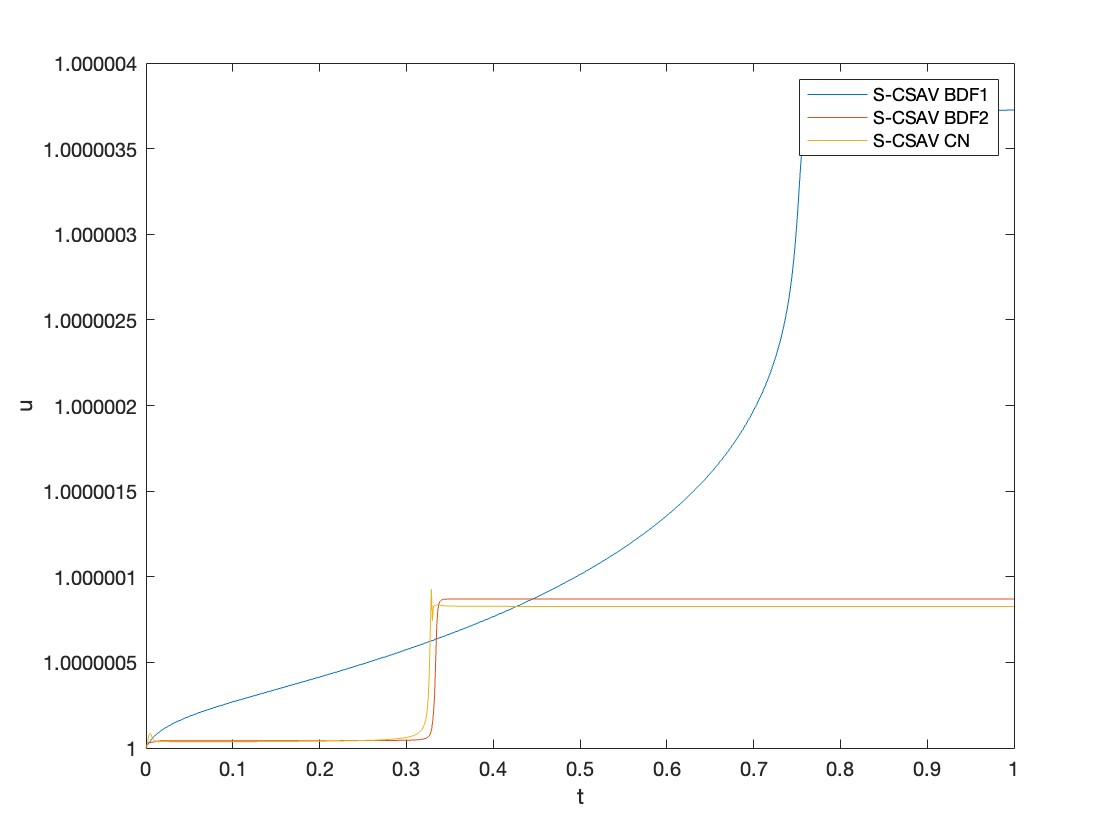}
        \caption{Time evolution of the auxiliary variable $u$.}
    \end{subfigure}
    \caption{Time evolution of the modified and original energies, and the auxiliary variable $u$ for the S-CSAV BDF1, BDF2 and CN schemes on the Cahn--Hilliard equation for benchmark test 2.}
    \label{CH S-CSAV Benchmark 2}
\end{figure}

\begin{figure}[h!]
    \centering
    \begin{subfigure}[b]{0.48\textwidth}
        \centering
        \includegraphics[width=\linewidth]{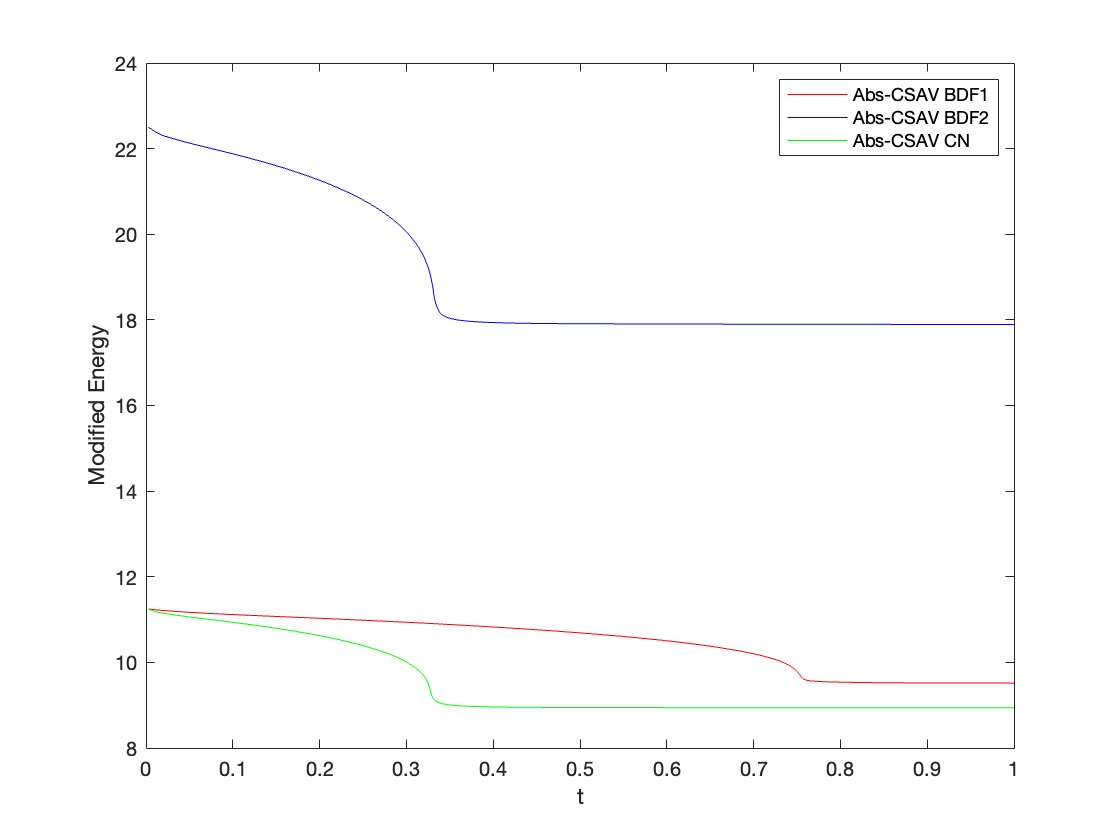}
        \caption{Time evolution of the corresponding modified energies $E_{\mathrm{S}}$ and $E_{\mathrm{S}2}$.}
    \end{subfigure}
    \hspace{0.1mm}
    \begin{subfigure}[b]{0.48\textwidth}
        \centering
        \includegraphics[width=\linewidth]{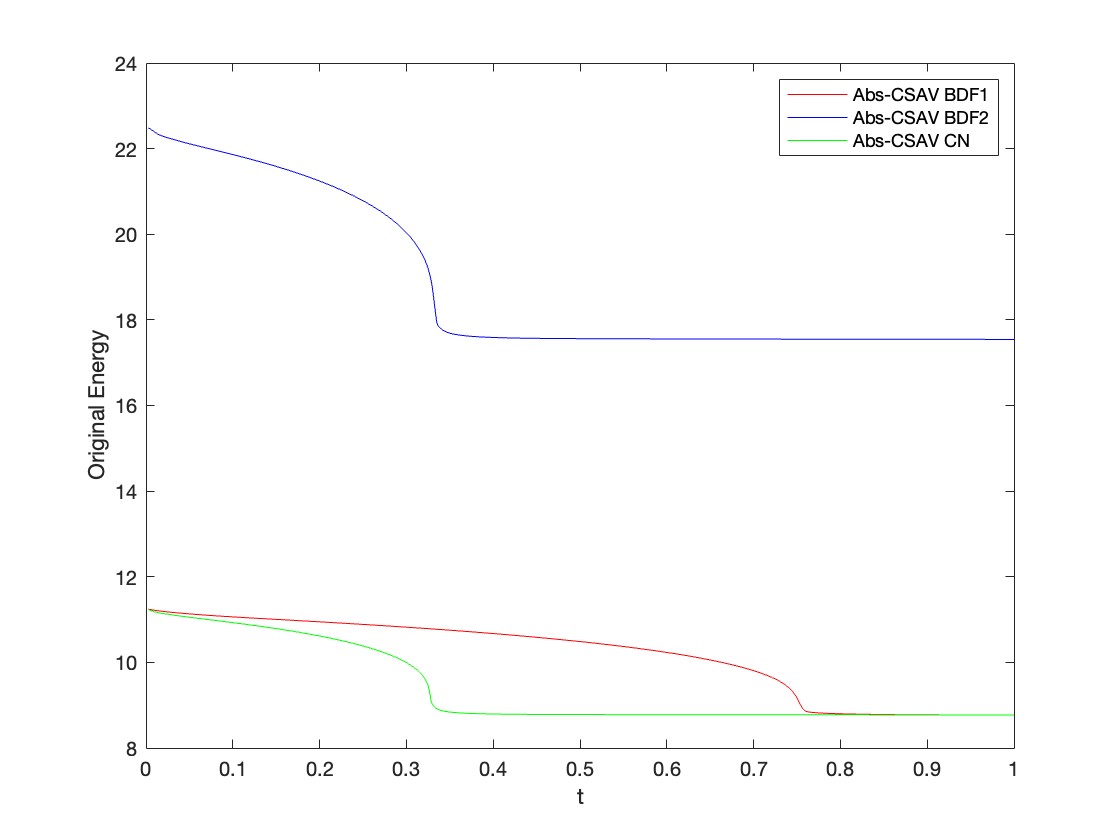}
        \caption{Time evolution of the corresponding original energy $\int_\Omega \frac{\eps}{2}|\nabla \phi|^2 + \frac{1}{\eps} F(\phi) \, dx$.}
    \end{subfigure}
    \hspace{0.1mm}
    \begin{subfigure}[b]{0.48\textwidth}
        \centering
        \includegraphics[width=\linewidth]{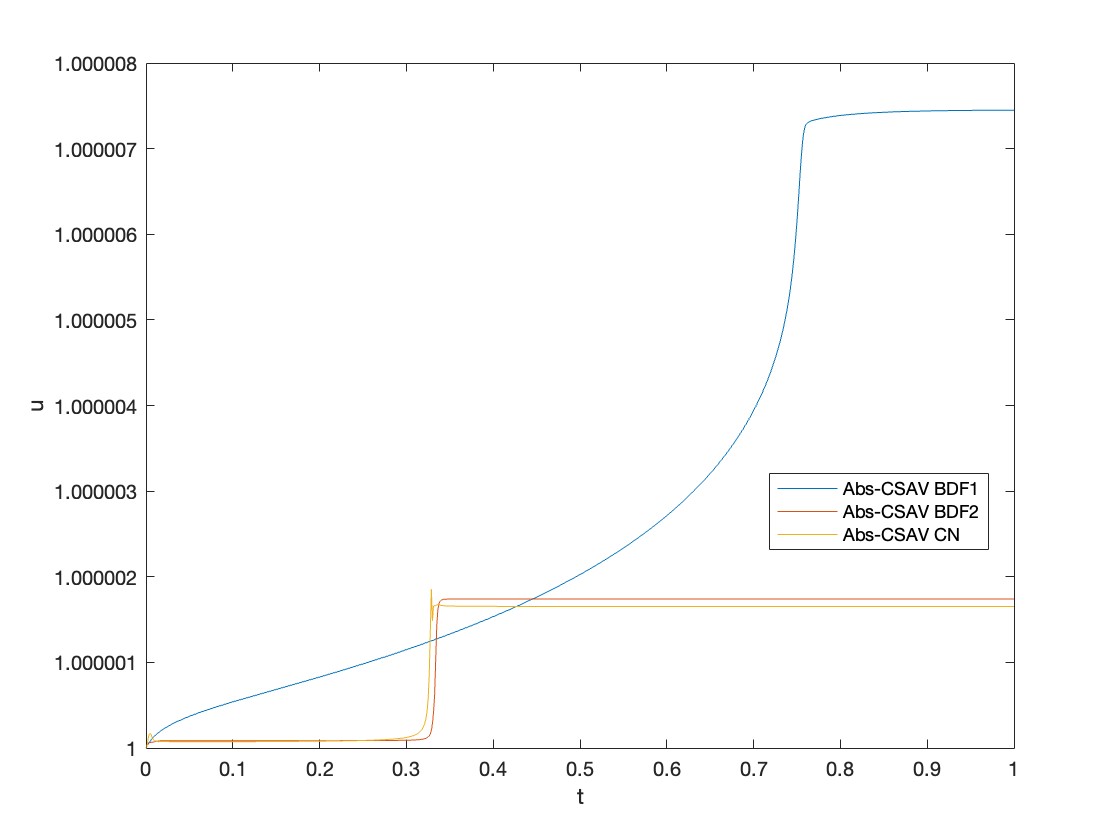}
        \caption{Time evolution of the auxiliary variable $u$.}
    \end{subfigure}
    \caption{Time evolution of the modified and original energies, and the auxiliary variable $u$ for the A-CSAV BDF1, BDF2 and CN schemes on the Cahn--Hilliard equation for benchmark test 2.}
    \label{CH Abs-CSAV Benchmark 2}
\end{figure}

On the other hand, in the Cahn--Hilliard dynamics we see in Figure~\ref{CH S-CSAV and Abs-CSAV BDF1 Sim B2} the Ostwald ripening phenomena in which the smaller droplet dissolves into the surrounding and diffuse to the larger droplet.  The larger droplet grows in size (albeit slightly) to reach a new steady state whose enclosed area is equal to the total area of the initial two droplets. This is consistent with \cite[Fig.~3(b)]{ZhangWangCSAV}. The time evolution of the modified and original energies, as well as the auxiliary variable $u$ are displayed in Figure~\ref{CH S-CSAV Benchmark 2} for the S-CSAV scheme, and in Figure~\ref{CH Abs-CSAV Benchmark 2} for the A-CSAV scheme.


\subsection{Benchmark test 3}
In this third benchmark test, we set the interfacial parameter $\eps = 0.01$, the domain $\Omega = (0,1)\times(0,1)$ and the terminal time $T = 5$. The initial condition is chosen as
\begin{align*}
    \phi_0(x,y) = \begin{cases}
        \tanh\frac{1.5 + 1.2\cos(6\theta) - 2\pi r}{\sqrt{2}\varepsilon}, & \text{ for } x \neq 0.5 \text{ and } y \neq 0.5, \\
        1, & \text{ for } x = 0.5 \text{ and } y = 0.5,
    \end{cases}
\end{align*}
where 
\begin{align*}
    \theta = \arctan\frac{y-0.5}{x-0.5}, \quad r = \sqrt{(x-0.5)^2 + (y-0.5)^2}.
\end{align*}
This initial condition draws out a floral pattern with six petals. 

\begin{figure}[h!]
    \centering
    \begin{subfigure}[b]{\textwidth}
        \centering
        \includegraphics[width=1\linewidth]{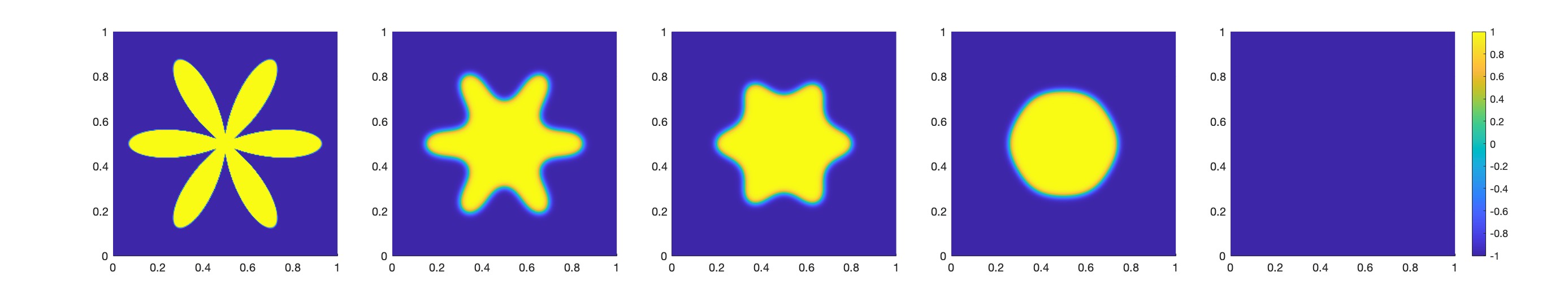}
        \caption{S-CSAV}
    \end{subfigure}%
    \vspace{0.1mm}
    \begin{subfigure}[b]{\textwidth}
        \centering
        \includegraphics[width=1\linewidth]{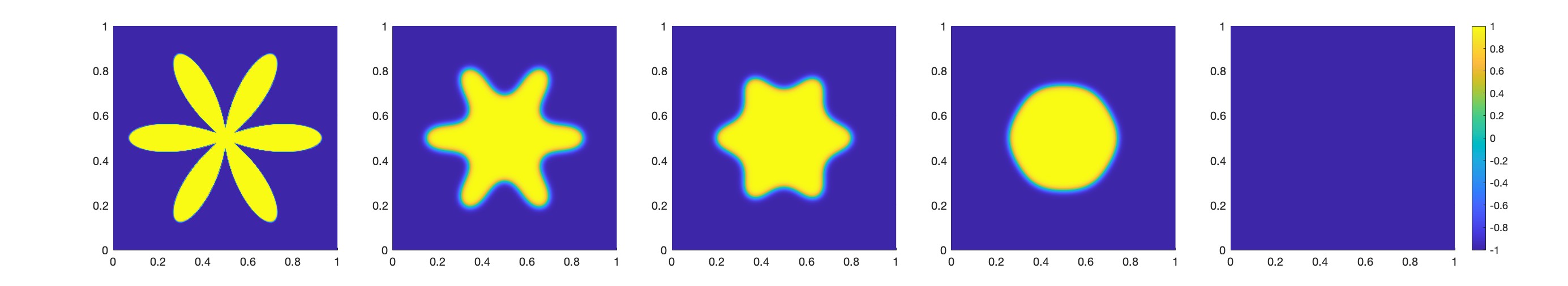}
        \caption{A-CSAV}
    \end{subfigure}
    \caption{Benchmark test 3 for the Allen--Cahn equation. The snapshots of the phase field variable $\phi$ are taken at time instances $t = 0, 0.3, 0.5, 1, 5$.}
    \label{AC S-CSAV and Abs-CSAV BDF1 Sim B3}
\end{figure}

\begin{figure}[h!]
    \centering
    \begin{subfigure}[b]{\textwidth}
        \centering
        \includegraphics[width=\linewidth]{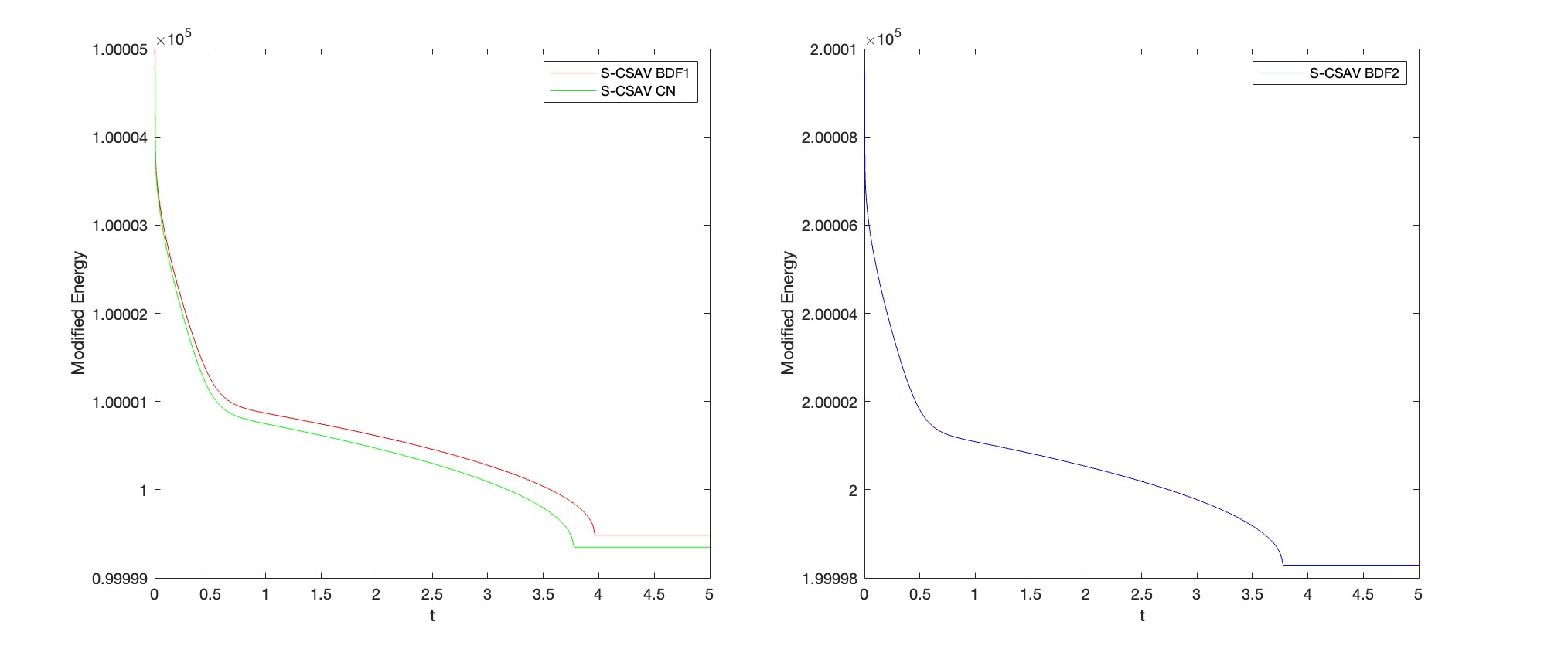}
        \caption{Time evolution of the corresponding modified energies $E_{\mathrm{S}}$ and $E_{\mathrm{S}2}$.}
    \end{subfigure}\\
    \vspace{0.1mm}
    \begin{subfigure}[b]{0.45\textwidth}
        \centering
        \includegraphics[width=\linewidth]{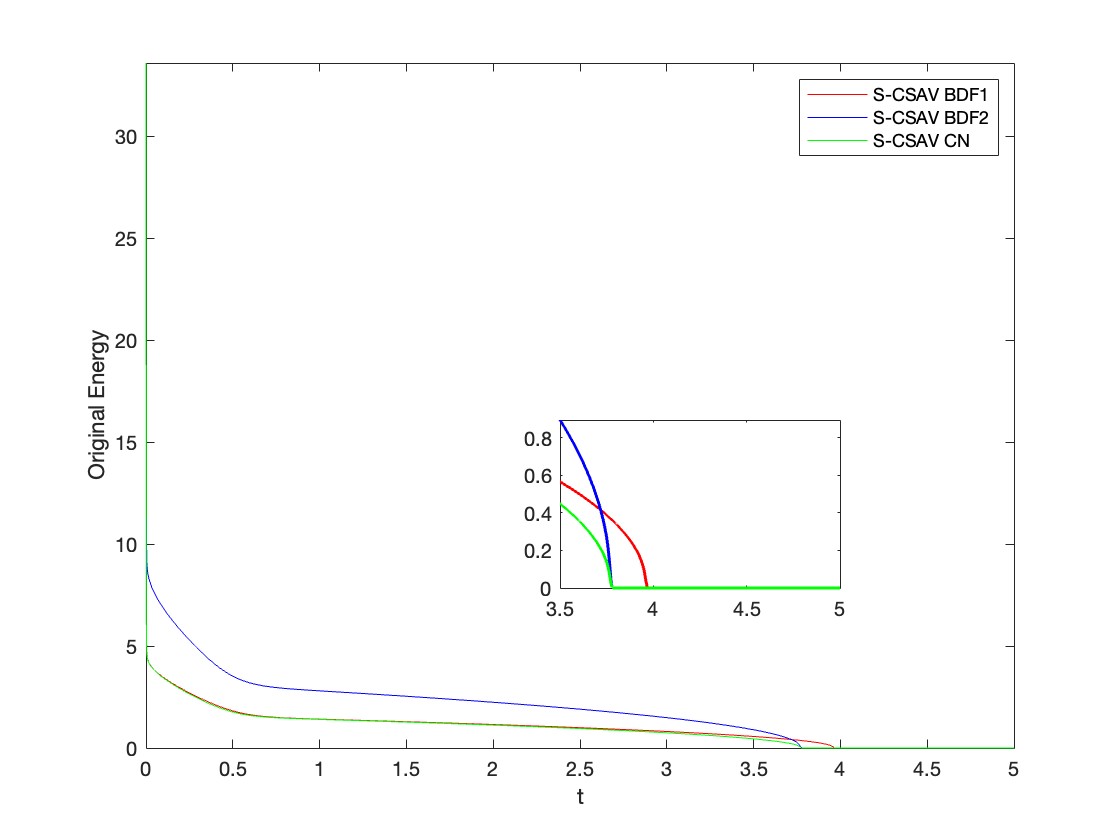}
        \caption{Time evolution of the corresponding original energy $\int_\Omega \frac{\eps}{2}|\nabla \phi|^2 + \frac{1}{\eps} F(\phi) \, dx$.}
    \end{subfigure}
    \hspace{0.1mm}
    \begin{subfigure}[b]{0.45\textwidth}
        \centering
        \includegraphics[width=\linewidth]{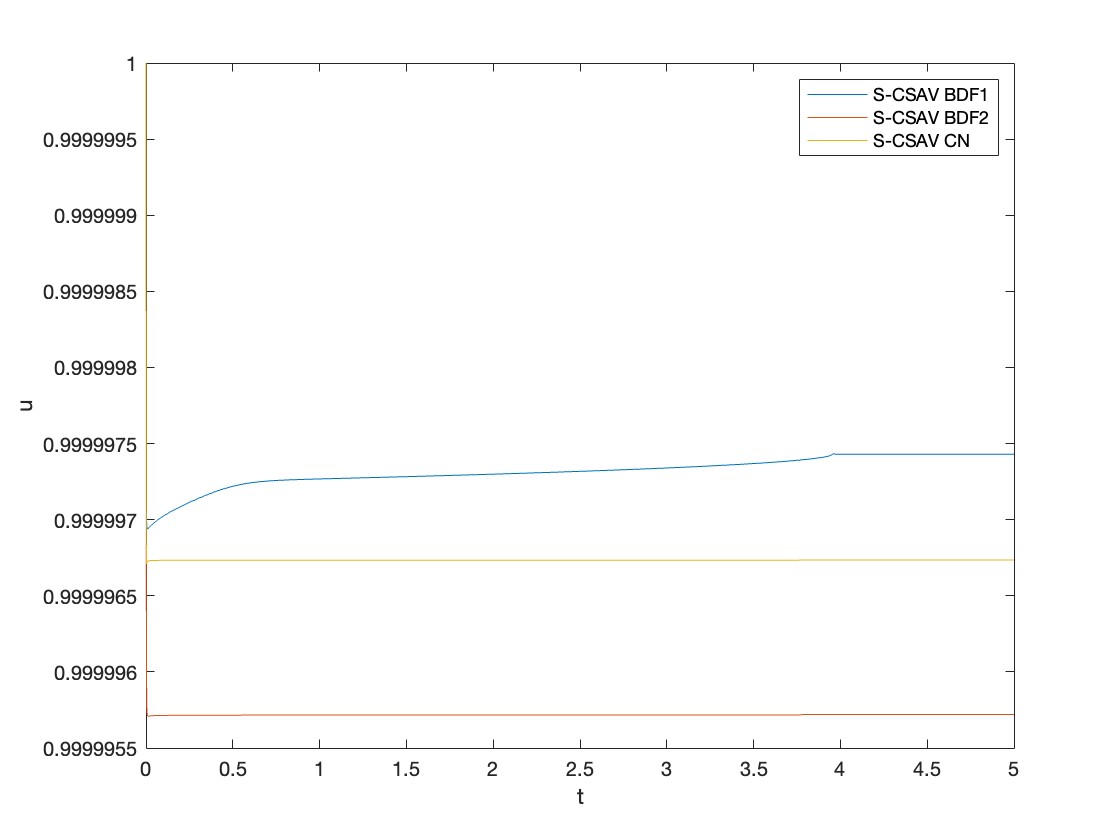}
        \caption{Time evolution of the auxiliary variable $u$.}
    \end{subfigure}
    \caption{Time evolution of the modified and original energies, and the auxiliary variable $u$ for the S-CSAV BDF1, BDF2 and CN schemes on the Allen--Cahn equation for benchmark test 3.}
    \label{AC S-CSAV Benchmark 3}
\end{figure}

\begin{figure}[h!]
    \centering
    \begin{subfigure}[b]{0.45\textwidth}
        \centering
        \includegraphics[width=\linewidth]{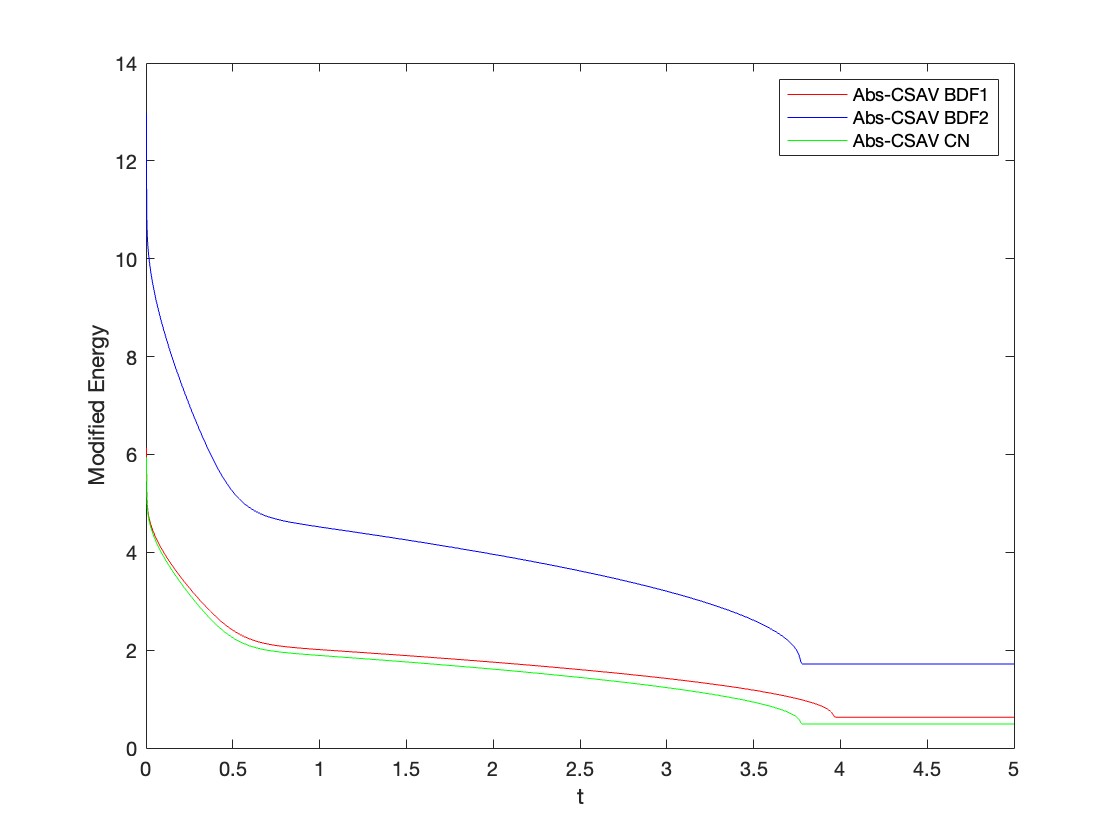}
        \caption{Time evolution of the corresponding modified energies $E_{\mathrm{A}}$ and $E_{\mathrm{A}2}$.}
    \end{subfigure}
    \hspace{0.1mm}
    \begin{subfigure}[b]{0.45\textwidth}
        \centering
        \includegraphics[width=\linewidth]{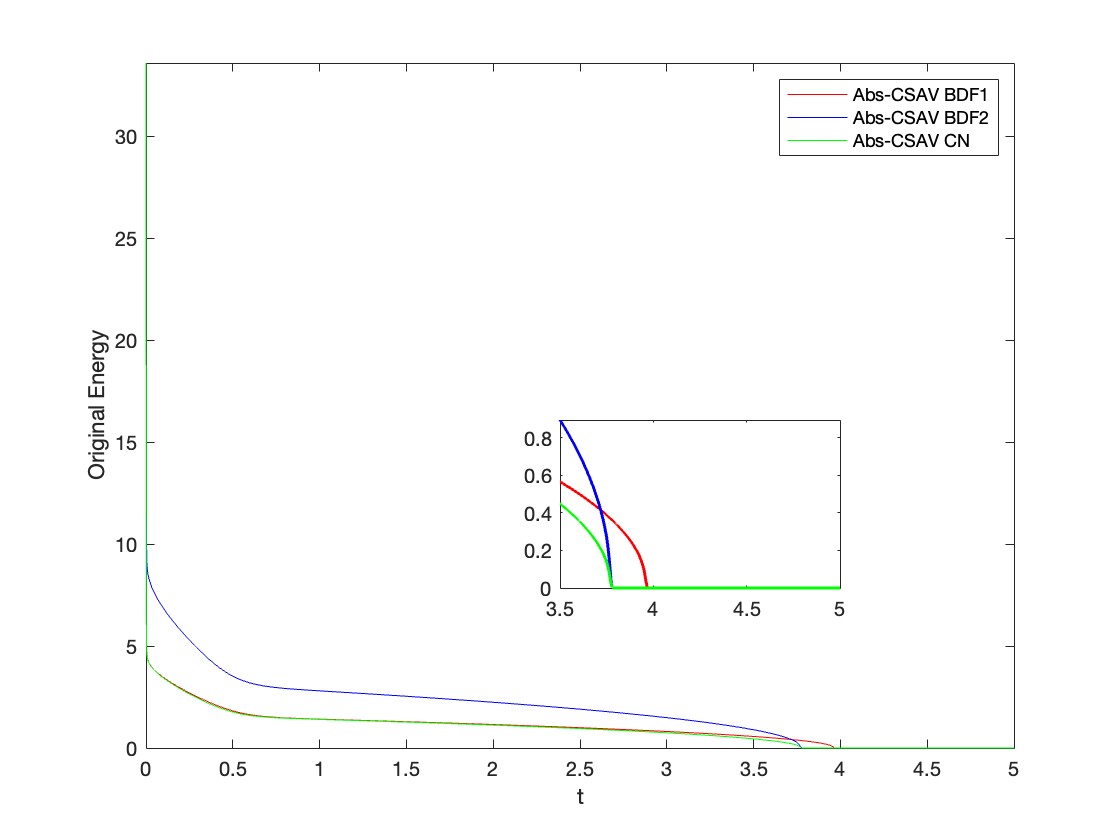}
        \caption{Time evolution of the corresponding original energy $\int_\Omega \frac{\eps}{2}|\nabla \phi|^2 + \frac{1}{\eps} F(\phi) \, dx$.}
    \end{subfigure}
    \hspace{0.1mm}
    \begin{subfigure}[b]{0.45\textwidth}
        \centering
        \includegraphics[width=\linewidth]{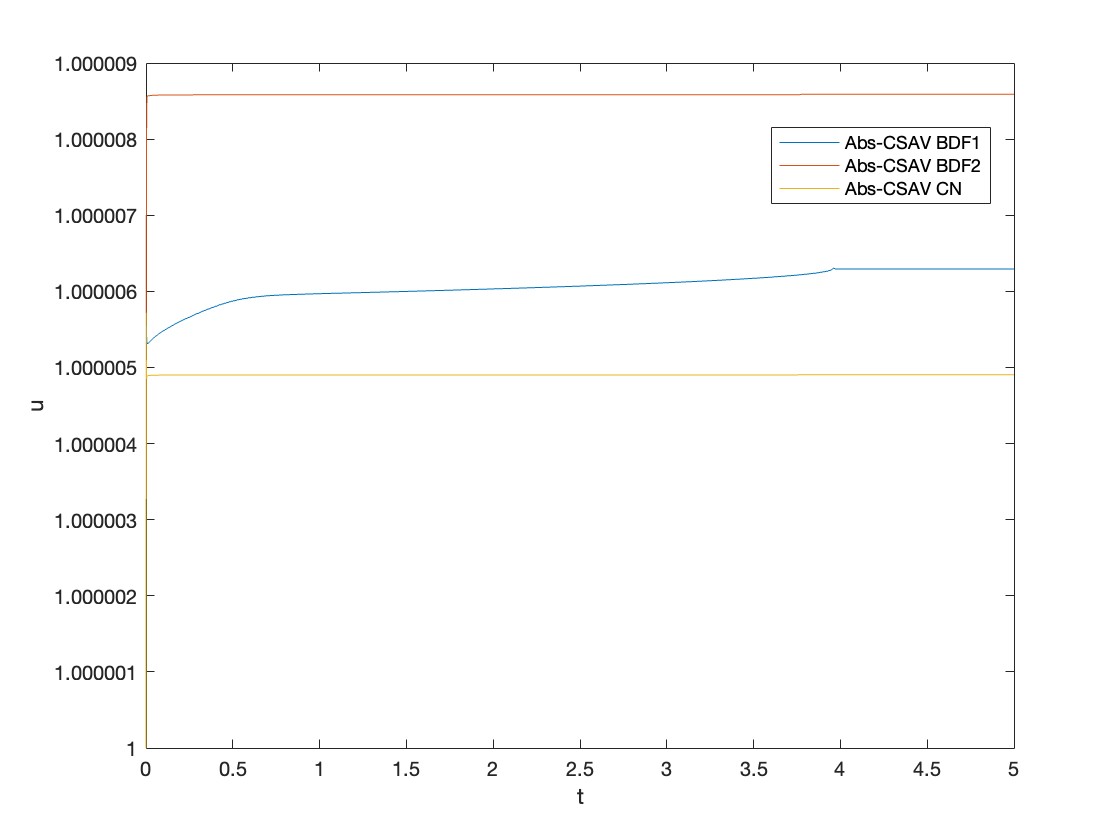}
        \caption{Time evolution of the auxiliary variable $u$.}
    \end{subfigure}
    \caption{Time evolution of the modified and original energies, and the auxiliary variable $u$ for the A-CSAV BDF1, BDF2 and CN schemes on the Allen--Cahn equation for benchmark test 3.}
    \label{AC Abs-CSAV Benchmark 3}
\end{figure}

\begin{figure*}
    \centering
    \begin{subfigure}[b]{\textwidth}
        \centering
        \includegraphics[width=1\linewidth]{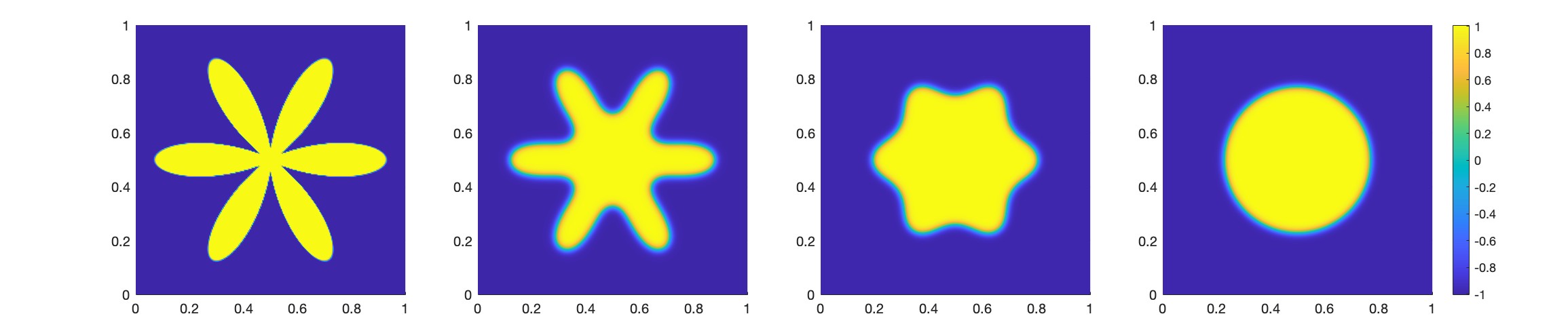}
        \caption{S-CSAV}
    \end{subfigure}%
    \vspace{0.1mm}
    \begin{subfigure}[b]{\textwidth}
        \centering
        \includegraphics[width=1\linewidth]{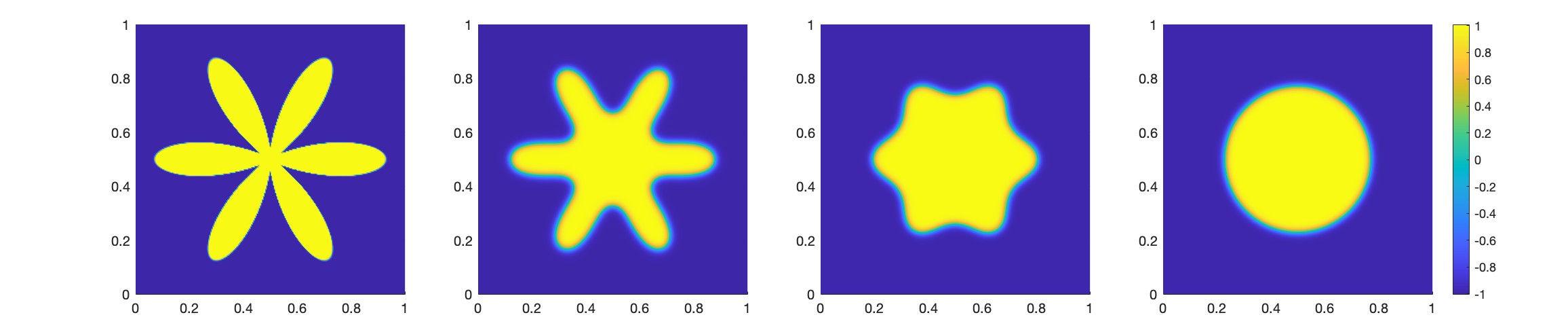}
        \caption{A-CSAV}
    \end{subfigure}
    \caption{Benchmark test 3 for the Cahn--Hilliard equation. The snapshots of the phase field variable $\phi$ are taken at time instances $t = 0, 0.1, 0.3, 5$.}
    \label{CH S-CSAV and Abs-CSAV BDF1 Sim B3}
\end{figure*}

\begin{figure}[h!]
    \centering
    \begin{subfigure}[b]{\textwidth}
        \centering
        \includegraphics[width=\linewidth]{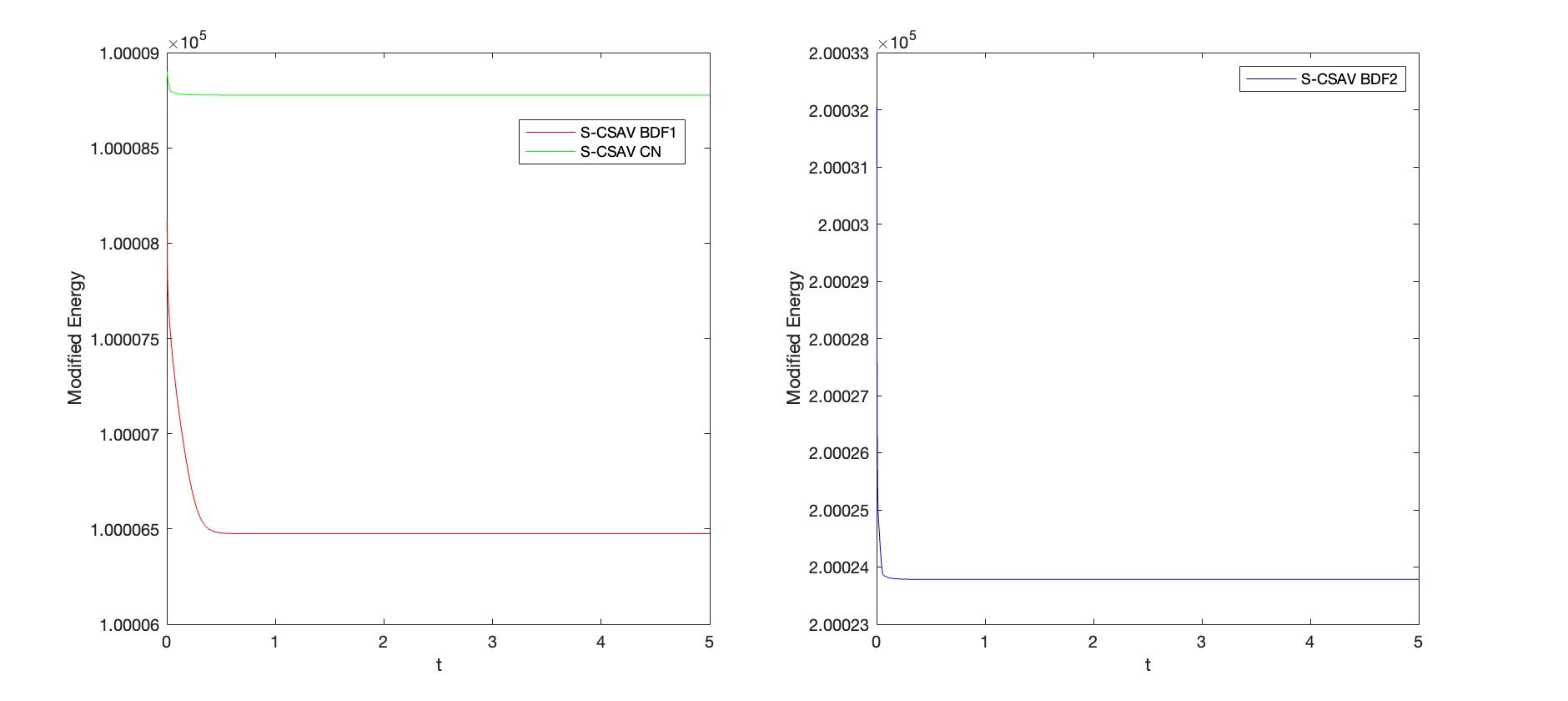}
        \caption{Time evolution of the corresponding modified energies $E_{\mathrm{S}}$ and $E_{\mathrm{S}2}$.}
    \end{subfigure}\\
    \vspace{0.1mm}
    \begin{subfigure}[b]{0.45\textwidth}
        \centering
        \includegraphics[width=\linewidth]{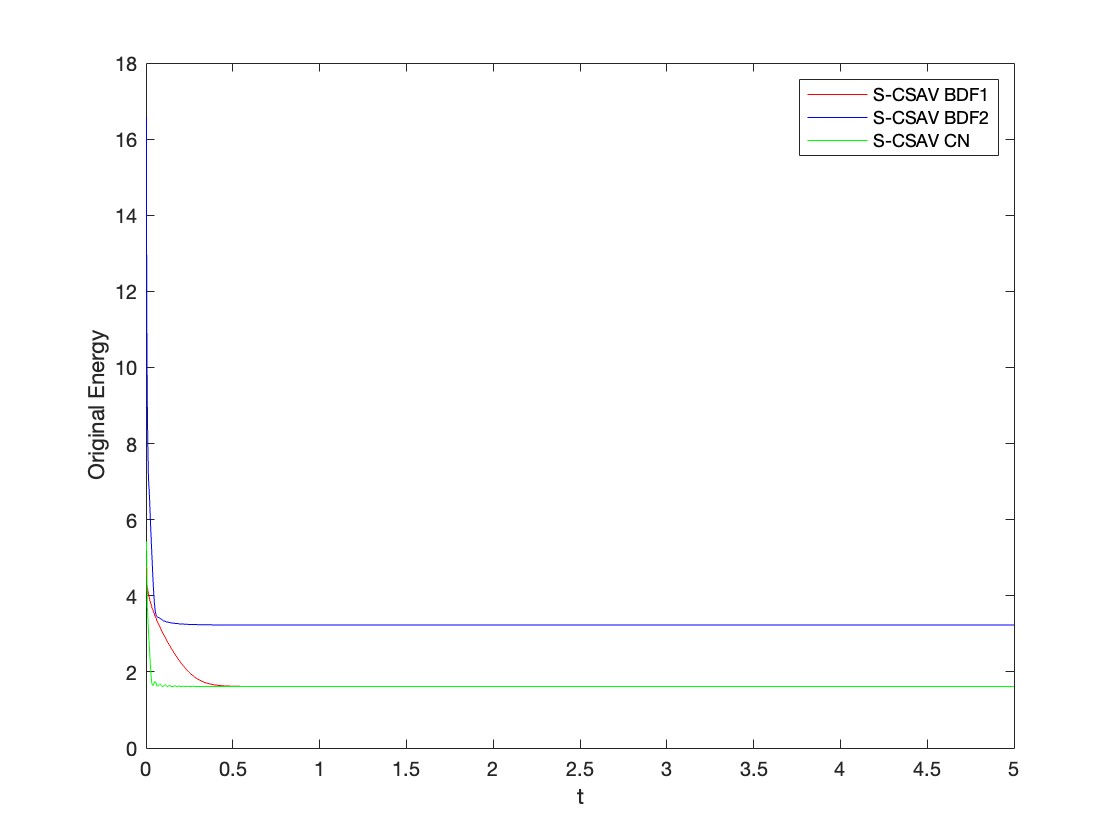}
        \caption{Time evolution of the corresponding original energy $\int_\Omega \frac{\eps}{2}|\nabla \phi|^2 + \frac{1}{\eps} F(\phi) \, dx$.}
    \end{subfigure}
    \hspace{0.1mm}
    \begin{subfigure}[b]{0.45\textwidth}
        \centering
        \includegraphics[width=\linewidth]{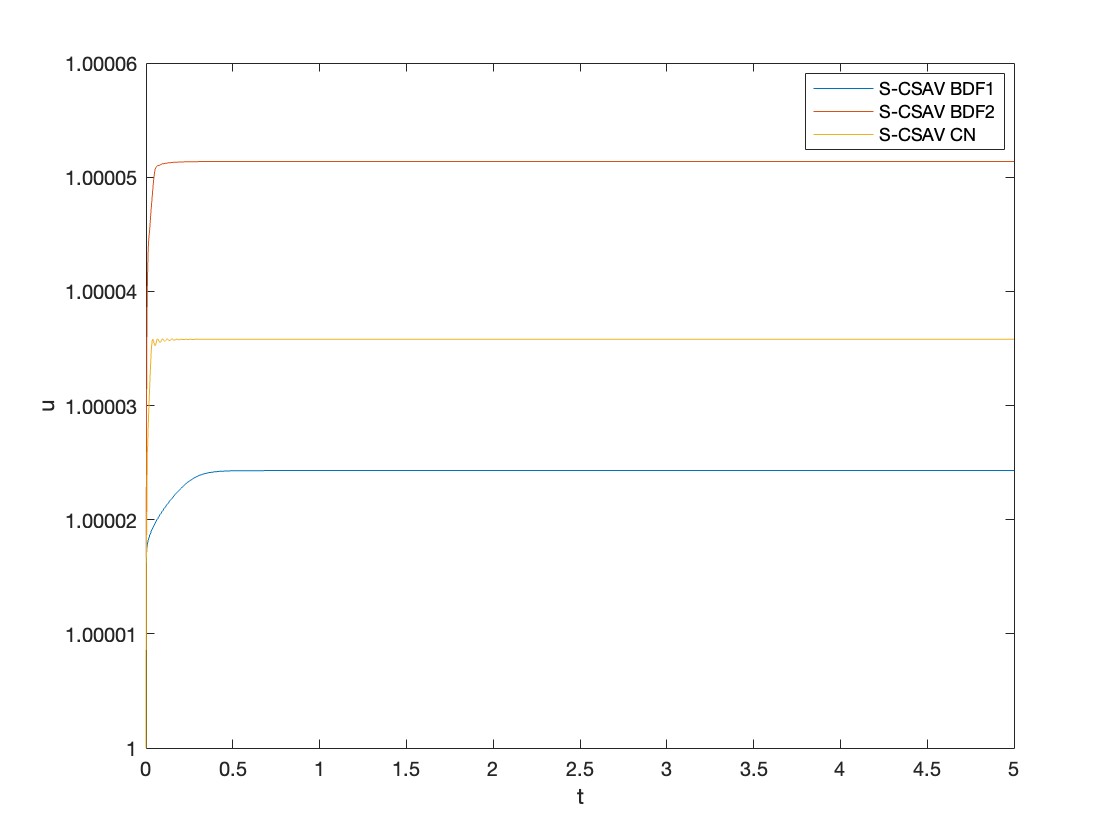}
        \caption{Time evolution of the auxiliary variable $u$.}
    \end{subfigure}
    \caption{Time evolution of the modified and original energies, and the auxiliary variable $u$ for the S-CSAV BDF1, BDF2 and CN schemes on the Cahn--Hilliard equation for benchmark test 3.}
    \label{CH S-CSAV Benchmark 3}
\end{figure}

\begin{figure}[h!]
    \centering
    \begin{subfigure}[b]{\textwidth}
        \centering
        \includegraphics[width=\linewidth]{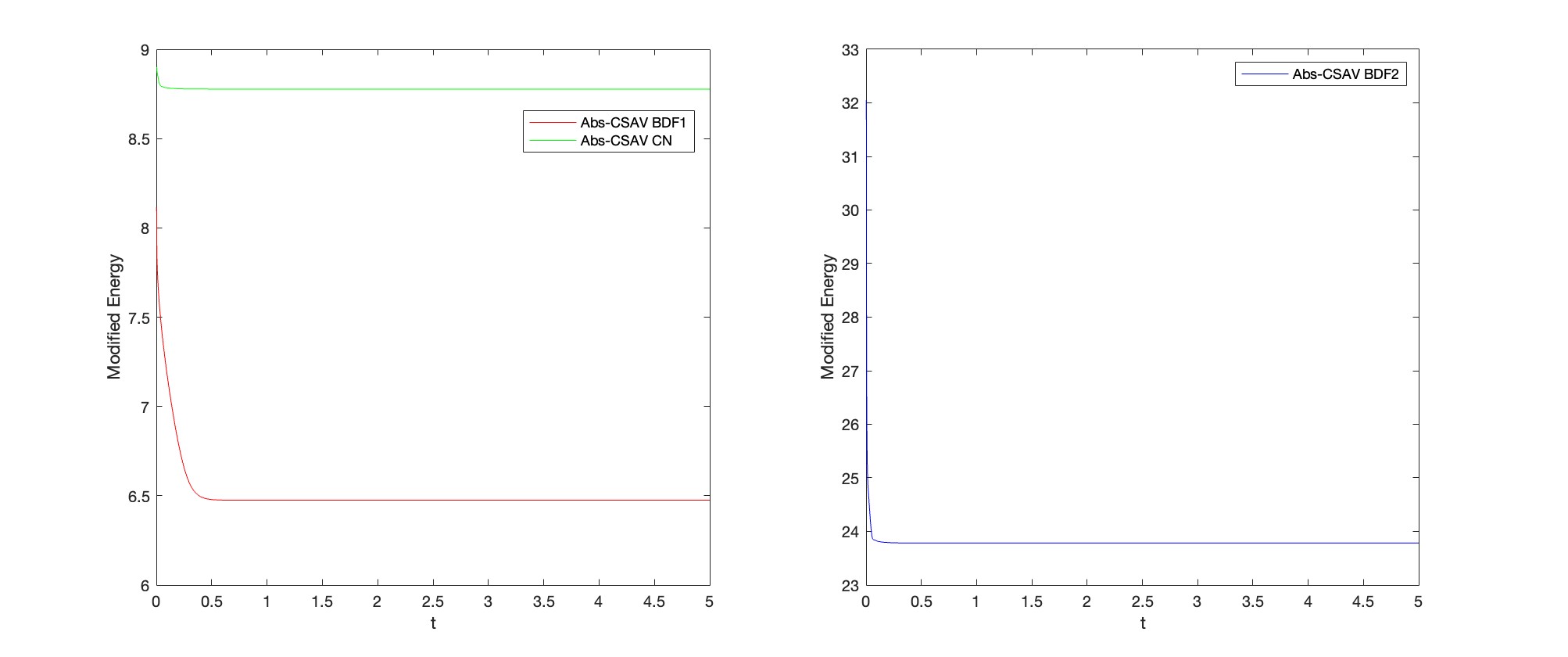}
        \caption{Time evolution of the corresponding modified energies $E_{\mathrm{A}}$ and $E_{\mathrm{A}2}$.}
    \end{subfigure}\\
    \vspace{0.1mm}
    \begin{subfigure}[b]{0.45\textwidth}
        \centering
        \includegraphics[width=\linewidth]{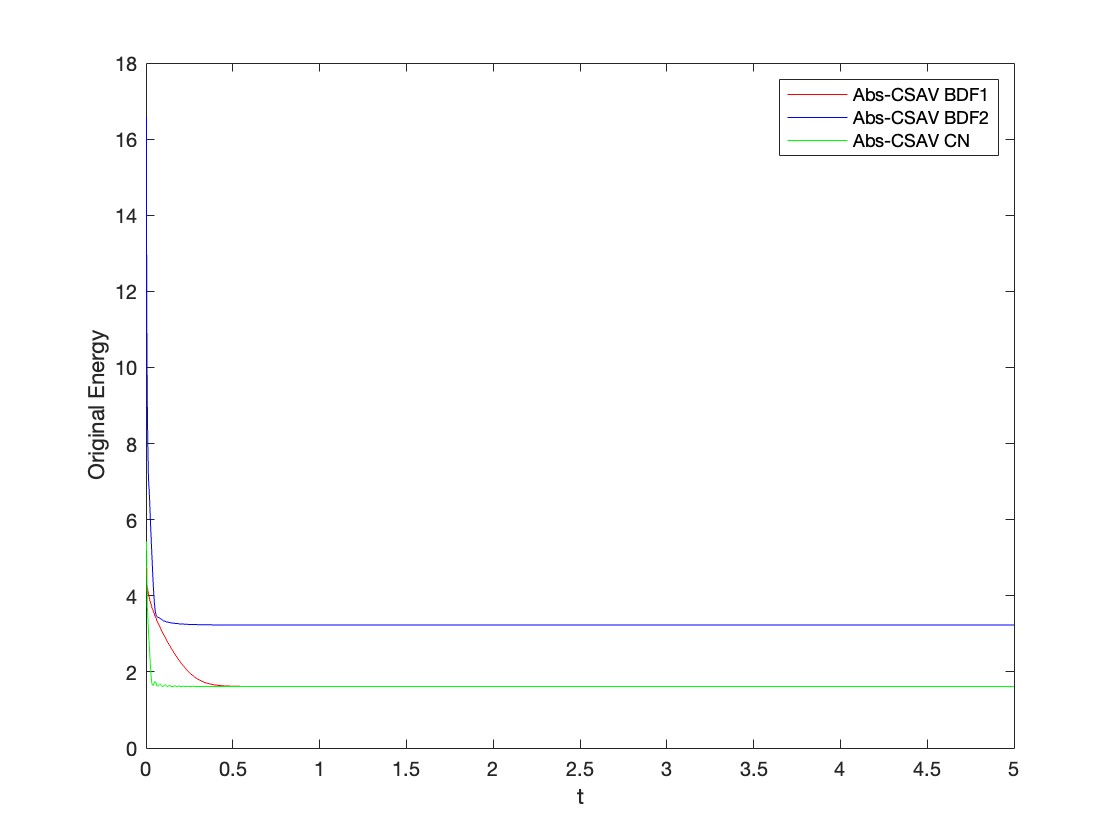}
        \caption{Time evolution of the corresponding original energy $\int_\Omega \frac{\eps}{2}|\nabla \phi|^2 + \frac{1}{\eps} F(\phi) \, dx$.}
    \end{subfigure}
    \hspace{0.1mm}
    \begin{subfigure}[b]{0.45\textwidth}
        \centering
        \includegraphics[width=\linewidth]{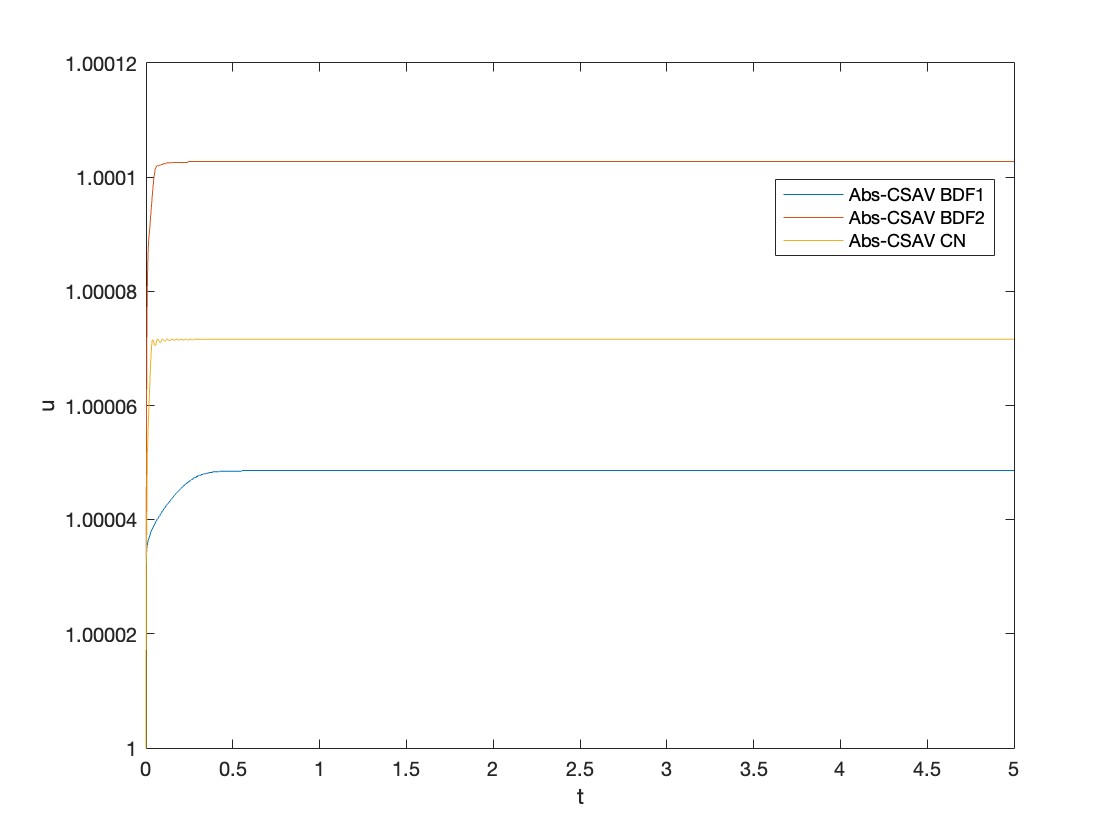}
        \caption{Time evolution of the auxiliary variable $u$.}
    \end{subfigure}
    \caption{Time evolution of the modified and original energies, and the auxiliary variable $u$ for the A-CSAV BDF1, BDF2 and CN schemes on the Cahn--Hilliard equation for benchmark test 3.}
    \label{CH Abs-CSAV Benchmark 3}
\end{figure}

With the Allen--Cahn dynamics, it is expected that the yellow non-convex region first transitions to a convex shape, followed by the same dynamics seen in the first benchmark test. This is captured precisely in Figure~\ref{AC S-CSAV and Abs-CSAV BDF1 Sim B3}, and resembles \cite[Fig.~7]{ZhangWangCSAV}. On the other hand, with the Cahn--Hilliard dynamics, it is expected that the yellow non-convex region transitions to a circular shape with an equilibrium radius determined through the conservation of enclosed area through the time evolution. Namely, the resulting droplet in the long time dynamics neither shrinks nor grows, similar to the first benchmark test. This is demonstrated in Figure~\ref{CH S-CSAV and Abs-CSAV BDF1 Sim B3}. The corresponding time evolutions of the modified and original energies, and of the auxiliary variable $u$ are found in Figures~\ref{AC S-CSAV Benchmark 3} and \ref{CH S-CSAV Benchmark 3} for the S-CSAV scheme, and in Figures~\ref{AC Abs-CSAV Benchmark 3} and \ref{CH Abs-CSAV Benchmark 3} for the A-CSAV scheme, respectively.



\subsection{Comparison with the original CSAV approach}
\begin{figure}[h!]
    \centering
    \begin{subfigure}[b]{0.48\textwidth}
        \centering
        \includegraphics[width=1\linewidth]{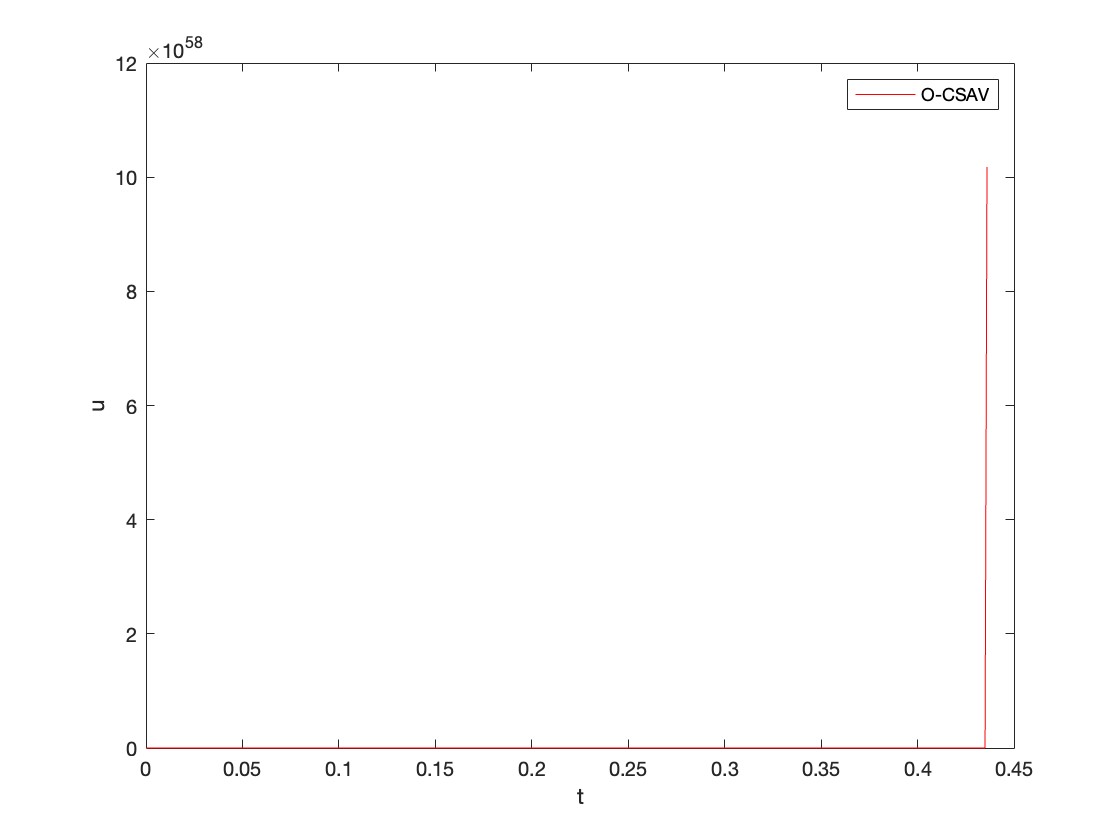}
        \caption{Blow-up of $u$ for the CSAV scheme}
    \end{subfigure}\\
    \vspace{0.1mm}
    \begin{subfigure}[b]{0.48\textwidth}
        \centering
        \includegraphics[width=1\linewidth]{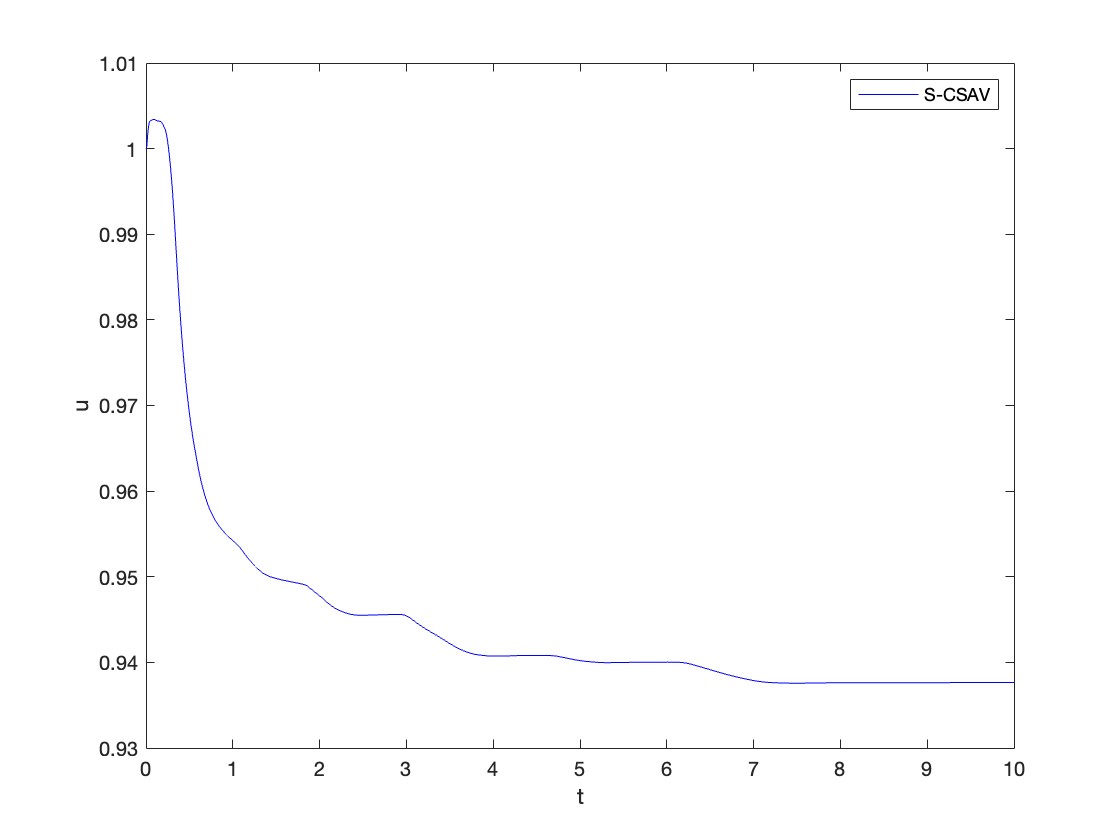}
        \caption{Time evolution of $u$ for the S-CSAV scheme}
    \end{subfigure}
    \vspace{0.1mm}
    \begin{subfigure}[b]{0.48\textwidth}
        \centering
        \includegraphics[width=1\linewidth]{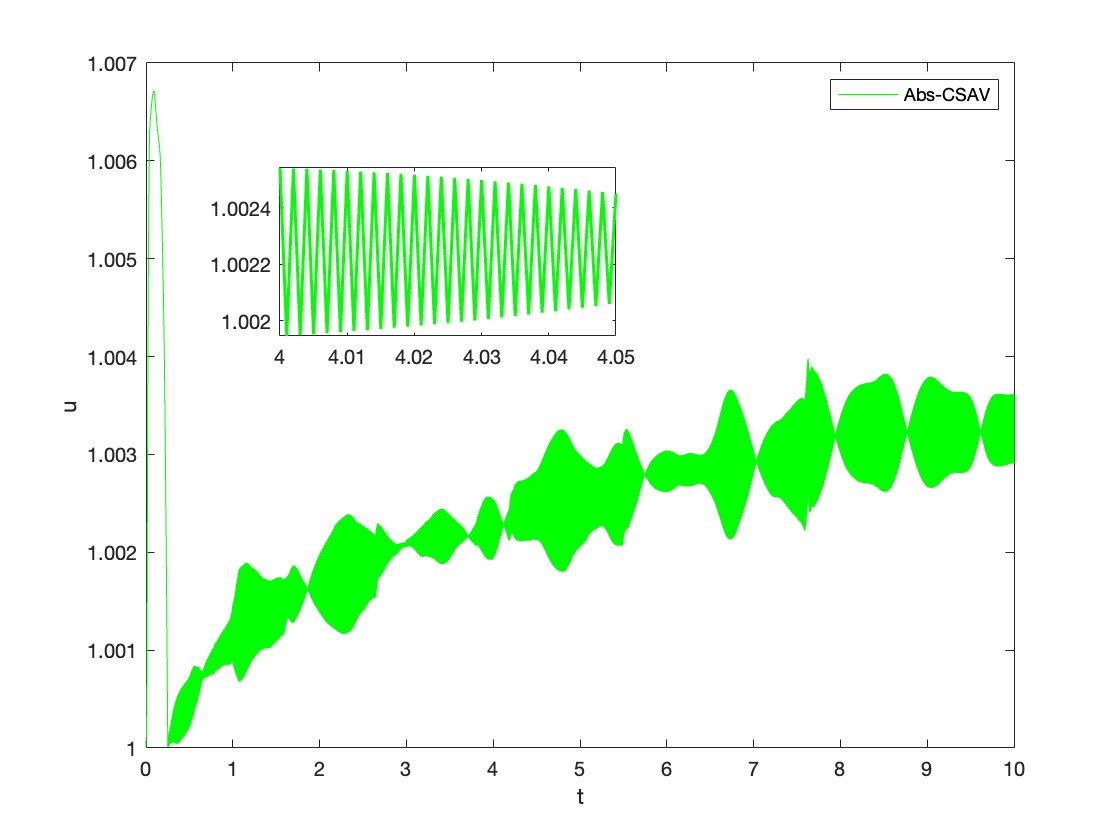}
        \caption{Time evolution of $u$ for the A-CSAV scheme}
    \end{subfigure}
    \caption{A comparison between the original CSAV scheme and the proposed S-CSAV and A-CSAV schemes. The auxiliary variable computed from the original CSAV scheme blows up near $t \approx 0.45$, while the computations from the S-CSAV and A-CSAV remain close to the ideal value of $1$.}
    \label{CH Counter example}
\end{figure}

We consider the Cahn--Hilliard equation with interfacial parameter $\eps = 0.05$, the domain $\Omega = (0,10) \times (0,10)$ and the terminal time $T = 10$. We choose the time step $\tau = 1e-$03 and spatial discretization with $N_x = 250$ and $N_y = 250$ points. We set the stabilization constant $s = 8.5$ and $\alpha = 1e-$04, with the initial condition chosen as
\[
\phi_0(x,y) = 0.04\cos(2\pi xy).
\]
In Figure~\ref{CH Counter example} we display the time evolution of the auxiliary variable $u$ computed from the original CSAV proposed in \cite{ZhangWangCSAV} and our proposed variants S-CSAV and A-CSAV schemes. Notably, at around time instance $t \approx 0.45$, the numerical values for the auxiliary variable $u$ computed from the CSAV scheme blows up, while the corresponding numerical values from the S-CSAV and A-CSAV schemes remain close to the ideal value of $1$. We postulate that the blow-up phenomenon may be attributed to the possibility that, during the computation of $u^{n+1}$ from \eqref{sys:CSAV:BDF1} the right-hand side may be sufficiently negative to cause $u^{n+1}$ to be negative, which disrupts the energy stability \eqref{CSAV:BDF1:stab} of the time-discrete system. Our proposed S-CSAV and A-CSAV approaches do not exhibit this behavior in this particular setting.

\section{Conclusion}\label{Conclusion}
In this contribution, we propose two variants of Constant Scalar Auxiliary Variable (CSAV) scheme developed in \cite{ZhangWangCSAV}, which are termed the Square-CSAV and Absolute-CSAV approaches. We construct time-discrete schemes based on the BDF1, BDF2 and Crank-Nicolson time discretizations, which naturally extends to higher order discretizations such as BDFk schemes. For each of these three schemes, we establish their unconditional energy stability. Specifically for the BDF1 scheme we first establish uniform $H^2$ bounds for the time-discrete solution, thus removing the  assumption imposed in the analysis of \cite{ZhangWangCSAV}, and then we derived the optimal error estimates for the S-CSAV BDF1 and A-CSAV BDF1 schemes. Numerical simulations with the Allen--Cahn equation and the Cahn--Hilliard equation support the theoretical findings, where we investigated the influence of the parameter $\alpha$ and the reproduction of expected solution dynamics in three benchmark tests. Both the S-CSAV and A-CSAV approaches ensure the auxiliary variable $u$ is close to the ideal value of $1$ in these numerical experiments. We also demonstrated one experimental setting where the original CSAV scheme breaks down due to the blow-up of the numerical computations of the auxiliary variable. But in the same setting the S-CSAV and A-CSAV schemes do not exhibit the same problem. Among the two proposed schemes we find that in A-CSAV approach the modified energy and the original energy are of the same magnitude, whereas the modified energy in the S-CSAV approach is dominated by the energetic contribution stemming from the auxiliary variable when $\alpha$ is small. From this viewpoint, the A-CSAV approach would be a better choice than the S-CSAV approach.

\section*{Acknowledgments}
The authors gratefully acknowledge the support by the Research Grants Council of the
Hong Kong Special Administrative Region, China [Project No.: HKBU 22300522] and the Guangdong and Hong Kong Universities ``1+1+1'' Joint Research Collaboration Scheme (project no. 2025A0505000014).

\end{document}